\documentclass[11pt]{article}
\usepackage{fullpage}
\usepackage{preamble}
\usepackage{import}
\usepackage{amsmath}
\usepackage{bbm}
\usepackage[utf8]{inputenc}
\usepackage{mathtools, bm}
\usepackage{amssymb, bm}
\usepackage{xcolor}
\usepackage{emptypage}
\usepackage{pdfpages}

\usepackage[
backend=biber,
style=alphabetic,
sorting=nyt,
maxnames=4,
maxalphanames=5,
backref=true
]{biblatex}
\title{Distinction of unramified representations and relative Langlands duality}
\author{Paul Boisseau}

\begin{document}
\maketitle
\begin{abstract}
We relate distinction of irreducible unramified Arthur-type representations of a $p$-adic group for a spherical variety $X$ to the existence of fixed points on the Slodowy slice of the dual variety $\check{M}_X$ introduced by Ben-Zvi, Sakellaridis and Venkatesh. For unramified symmetric varieties, we prove that these conditions are equivalent. Our approach relies on a description of spherical functions using vector bundles on flag varieties, following an idea of Reeder.
\end{abstract}

\setcounter{tocdepth}{1}
\tableofcontents

\section{Introduction}
\subsection{Distinction and relevance for unramified representations}

\subsubsection{The problem}
\label{subsubsec:the_problem}

Let $F$ be a $p$-adic field with ring of integers $\cO$, and $\bfG$ be a connected reductive group over $F$. Let $\bfH$ be a closed algebraic subgroup of $\bfG$ defined over $F$, and consider the homogeneous variety $\bfX=\bfH \backslash \bfG$. For any scheme over $F$, we denote by regular font its set of $F$-points. The space $C^\infty(X)$ of smooth complex-valued functions on $X$ is a smooth representation of $G$ by right translation. 

\begin{defi}
    A smooth representation $\pi$ of $G$ is \emph{$H$-distinguished} if it admits a non-zero morphism to $C^\infty(X)$. If we assume that $X=H \backslash G$ (as we will in this paper), by Frobenius reciprocity it is equivalent to ask that $\Hom_H(\pi,\cc) \neq \{0\}$.
\end{defi}
A central problem in the relative Langlands program is to characterize $H$-distinction in terms of the Langlands correspondence for the group $G$.

Assume that $\bfG$ is split and that $\bfX$ is a spherical variety, which means that a Borel subgroup $\bfB$ of $\bfG$ acts on $\bfX$ with an open orbit. This includes the case of symmetric varieties, where $\bfH$ is the subgroup of $\bfG$ fixed by an involution defined over $F$. Let $\check{G}$ be the complex dual group of $\bfG$ and let $\check{\fg}$ be its Lie algebra. Under a certain hypersphericality assumption on $T^* \bfX$, \cite{BZSV} conjecturally associates to it a \emph{dual Hamiltonian variety} $\check{M}_X$. This is a $\cc$-algebraic variety equipped with an action of $\check{G}$ which commutes with an additional grading from the multiplicative group $\bG_m$. We write $\mu : \check{M}_X \to \check{\fg}$ for its moment map, where we identify $\check{\fg}$ with $\check{\fg}^*$ via a $\check{G}$-invariant non-degenerate pairing. The definition of the dual variety $\check{M}_X$ is conditional on \cite[Conjecture~4.3.16]{BZSV}. 

To explain why $\check{M}_X$ is conjecturally connected to $H$-distinction, we need to take a detour through automorphic periods. Let $k$ be a function field and assume that $\bfG,\bfH$ and $\bfX$ are defined over $k$. Let $\psi : \cL_k \times \SL_2(\cc) \to \check{G}$ be an Arthur parameter, where $\cL_k$ is the hypothetical Langlands group of $k$. The $\SL_2$-component of $\psi$ gives a $\fsl_2$-triple $\{e_\psi,h_\psi,f_\psi\}$ in $\check{\fg}$. Assuming that $\check{M}_X$ is well-defined, \cite[\S 14.3.3]{BZSV} considers the Slodowy slice 
\begin{equation*}
    \check{M}_{\mathrm{slice}}:=\mu^{-1}(f_\psi+\check{\fg}^{e_\psi}),
\end{equation*}
where $\check{\fg}^{e_\psi}$ is the centralizer of $e_\psi$ in $\check{\fg}$. By composing with $\psi$ and taking into account the grading, $\check{M}_{\mathrm{slice}}$ receives an action of $\cL_k$ through an extended parameter $\psi_E$ (see \cite[(14.14)]{BZSV}). Denote by $\check{M}_{\mathrm{slice}}^{\psi_E}$ its set of fixed points. Assuming Arthur's conjecture, to an everywhere unramified and discrete parameter $\psi$ is associated a discrete automorphic representation $\pi_\psi$ of $\bfG$. Let $\cP_H$ be the (possibly regularized) automorphic period obtained by integrating along $\bfH(k) \backslash \bfH(\bA_k)$, where $\bA_k$ is the adele ring of $k$. 

\begin{conj}[{\cite[Conjecture~14.3.5]{BZSV}} under suitable additional hypotheses]
    \label{conj:BZSV_global}
    Let $\phi \in \pi_\psi$ be everywhere unramified and non-zero. Then $\cP_H(\phi)$ is zero unless $\check{M}_{\mathrm{slice}}^{\psi_E} \neq \emptyset$, in which case it can be expressed in terms of certain special values of $L$-functions.
\end{conj}

The goal of this paper is to study a local analogue of this conjecture. Assume that $\bfG$ admits a smooth reductive model over $\cO$, and set $K:=\bfG(\cO)$ which is a (hyperspecial) maximal open compact subgroup of $G$. On the automorphic side, the counterpart to $\cP_H$ should be related to the space of local periods $\Hom_H(\pi,\cc)$. On the spectral side, the variety $\check{M}_X$ is in principle also defined for $\bfX$ over $F$. Let $W_F$ be the Weil group of $F$. We work with unramified Arthur parameters $\psi$, which we identify, up to $\check{G}$-conjugacy, with continuous morphisms $\psi : W_F \times \SL_2(\cc) \to \check{G}$ that are bounded and semisimple on $W_F$, trivial on its inertia subgroup, and algebraic on $\SL_2(\cc)$. We denote by $\pi_\psi$ the unique irreducible unramified representation of $G$, with respect to $K$, in the corresponding Langlands packet. We consider the following local version of Conjecture~\ref{conj:BZSV_global}. 

\begin{conj}
    \label{conj:unram}
    Assume that $\bfX$ is suitably unramified and that $\check{M}_X$ is well-defined. Let $\psi$ be an unramified Arthur parameter for $\bfG$. Then
    \begin{equation*}
        \pi_\psi \text{ is } H\text{-distinguished} \quad \iff \quad \check{M}_{\mathrm{slice}}^{\psi_E} \neq \emptyset.
    \end{equation*}
\end{conj}

Conjecture~\ref{conj:unram} can also be seen as the smooth (unramified) version of the conjectures of \cite{SV} on the Plancherel decomposition of $L^2(X)$. The data needed to define $\check{M}_X$ include the dual map 
\begin{equation}
    \iota : \check{G}_X \times \SL_2(\cc) \longrightarrow \check{G},
\end{equation}
where the dual group $\check{G}_X$ was introduced by \cite{GN} and $\iota$ by \cite{SV}. If $\psi|_{\SL_2(\cc)}=\iota|_{\SL_2(\cc)}$, then $\check{M}_{\mathrm{slice}}^{\psi_E} \neq \emptyset$ if and only if $\psi$ factors through $\iota$. It was proved in \cite[Theorem~1.5.1]{Sak13} that these parameters make up the support of the Plancherel measure of $L^2(X)^K$. In particular for generic such $\psi$ the corresponding $\pi_\psi$ is distinguished.  

By contrast, the smooth spectrum of $C^\infty(X)$ can contain less tempered parameters. By \cite[Theorem~1.4.1]{Sak13}, if $\pi_\psi$ is distinguished, then the nilpotent orbit attached to $\psi|_{\SL_2(\cc)}$ must be larger than or equal to that of $\iota_{|\SL_2(\cc)}$ with respect to the closure order. On the dual side, this condition is necessary to have $\check{M}_{X}^{\psi_E} \neq \emptyset$ and therefore $\check{M}_{\mathrm{slice}}^{\psi_E} \neq \emptyset$.

\begin{ex}
    Take $\bfX$ to be the Whittaker model $(\bfN \backslash \bfG,\Psi)$, where $\bfN$ is a maximal unipotent subgroup of $\bfG$ and $\Psi$ a generic character of $N$ (this fits in the framework of \cite{BZSV}). Then $\check{M}_{\mathrm{slice}}^{\psi_E} \neq \emptyset$ if and only if $\psi$ is tempered, i.e., if $\psi_{|\SL_2(\cc)}=1$, and Conjecture~\ref{conj:unram} follows from \cite{CS}.
\end{ex}

Outside of the case $\psi|_{\SL_2(\cc)}=\iota|_{\SL_2(\cc)}$, the condition $\check{M}_{\mathrm{slice}}^{\psi_E} \neq \emptyset$ can be complicated to describe.

\begin{ex}
    \label{ex:GGP}
    The condition $\check{M}_{\mathrm{slice}}^{\psi_E} \neq \emptyset$ was originally introduced by \cite[\S 4]{GGP2} in a different language and in the context of the nontempered Gan--Gross--Prasad conjectures. Their variety $\bfX$ is $\GL_n \backslash \GL_n \times \GL_{n+1}$, $\U(n) \backslash \U(n) \times \U(n+1)$ or $\mathrm{O}(n) \backslash \mathrm{O}(n) \times \mathrm{O}(n+1)$. These $\bfX$ are strongly tempered, i.e., $\check{G}_X=\check{G}$ and $\iota|_{\SL_2(\cc)}=1$. For nontempered parameters, $\check{M}_{\mathrm{slice}}^{\psi_E} \neq \emptyset$ translates into a combinatorial condition on $\psi$ (see \cite[\S 3]{GGP2}). Conjecture~\ref{conj:unram} was proved by \cite[Theorem~5.2]{GGP2} in the $\GL$-case, and by \cite{CCW} in the unitary and orthogonal cases. \cite[\S 9]{CCW} warns us that Conjecture~\ref{conj:unram} should not be expected to hold without modification outside of the unramified setting. They give an example of a (ramified) $\psi$ with $\check{M}_{\mathrm{slice}}^{\psi_E} = \emptyset$, but whose corresponding Langlands packet contains an $H$-distinguished representation. 
\end{ex}

\begin{rem}
    An interesting question is whether Conjecture~\ref{conj:unram} can be refined to give a numerical relation between $\dim \Hom_H(\pi,\cc)$ and some quantity involving $\check{M}_{\mathrm{slice}}^{\psi_E}$. Since it is likely more natural to consider the sum of multiplicities as $\pi$ varies inside the Arthur packet of $\psi$, this problem is outside the scope of this paper.
\end{rem}

\begin{defi}
    Following \cite{GGP2}, we will say that $\psi$ is \emph{relevant} if $\check{M}_{\mathrm{slice}}^{\psi_E} \neq \emptyset$.
\end{defi}

Other examples where Conjecture~\ref{conj:unram} is known include the linear periods $\GL_n \times \GL_n \backslash \GL_{2n}$ by \cite{Yang22}, the symplectic periods $\mathrm{Sp}_{2n} \backslash \GL_{2n}$ by \cite{OS08}, or the Galois periods $\GL_n(F) \backslash \GL_n(E)$ with $E/F$ quadratic by \cite{Mat142}. These results actually go beyond the case of unramified $\psi$ and hold for all irreducible unitary representations. They are not written in terms of $\check{M}_X$ and the relevance condition, but could easily be rephrased in this language.

The current paper is mainly devoted to the proof of Conjecture~\ref{conj:unram} for symmetric varieties, although we obtain slightly more (see Theorems \ref{thm:rel_implies_dist_intro} and \ref{thm:dist_implies_rel_intro}). We will make this statement precise in \S\ref{subsubsec:unram_spheri} below.

\begin{theorem}
    \label{thm:symm_var}
    Conjecture~\ref{conj:unram} holds in the sense of \S\ref{subsubsec:unram_spheri} for symmetric varieties.
\end{theorem}

\subsubsection{Unramified spherical varieties and their dual varieties}
\label{subsubsec:unram_spheri}

We now make Conjecture~\ref{conj:unram} precise by explaining what unramified conditions we impose on $\bfX$ and how we define $\check{M}_X$. We start with the variety.

\begin{ass}
    \label{ass:unram_intro}
    $\bfX$ satisfies the assumptions of \cite[Theorems~7.2.1 and~8.0.2]{Sak13}.
\end{ass}

This assumption includes in particular that $\bfX$ is affine with a model over $\cO$, and that $B$ has a unique open orbit in $X$. This implies that $X=H \backslash G$. Moreover, $\bfX$ has no spherical root of type $N$. In the core of the paper, we also allow for certain Whittaker inductions of spherical varieties (see \S\ref{subsubsec:Whittaker}). To ease the exposition, we stick to the case where $\bfX$ is a variety in the introduction. 

\begin{ex}
    \label{ex:symm_ex}
    A (non-exhaustive) list of varieties satisfying Assumption~\ref{ass:unram_intro} is given in \cite[Appendix~A]{Sak13}. Apart from those already mentioned in \S\ref{subsubsec:the_problem}, notable examples with classical $G$ include the generalized linear periods $\GL_{n} \times \GL_m \backslash \GL_{n+m}$, the generalized symplectic periods $\Sp_{2n} \times \Sp_{2m} \backslash \Sp_{2(n+m)}$, and $\GL_n \backslash \SO_{2n}$, these three families being symmetric.
\end{ex}

We now come to the definition of $\check{M}_X$. Since $\bfX$ has no spherical root of type $N$, by \cite{KS17} the dual morphism $\iota : \check{G}_X \times \SL_2(\cc) \to \check{G}$ is well-defined. The central piece in the construction of $\check{M}_X$ is a certain representation $S_X^{\mathrm{BZSV}}$ of $\check{G}_X$\footnote{More precisely, $S_X^{\mathrm{BZSV}}$ is a graded $\check{G}_X \times W_F$-representation. To ease exposition, we discard the Galois action in the introduction. This amounts to assuming that all the colours of $\bfX$ are split (see \S\ref{subsec:V_X_rep}).} defined in \cite[Definition~4.3.7]{BZSV} in terms of the geometry of $\bfX$. It is given a $\bG_m$-grading concentrated in degree $1$. \cite[Conjecture~4.3.16]{BZSV} conjectures that it is symplectic. Moreover, another graded $\check{G}_X$-representation $N_X^{\mathrm{BZSV}}$ is defined in \cite[(4.16)]{BZSV}, with $\bG_m$-grading $\geq 2$. Its description is unconditional and quite simple. Set $V_X^{\mathrm{BZSV}}:=S_X^{\mathrm{BZSV}} \oplus N_X^{\mathrm{BZSV}}$. The dual variety defined by \cite{BZSV}, which we denote by $\check{M}_X^{\mathrm{BZSV}}$, can be unfolded by \cite[\S 4.5]{BZSV} to
\begin{equation*}
    \check{M}_X^{\mathrm{BZSV}} \simeq V_X^{\mathrm{BZSV}} \times^{\check{G}_X} \check{G},
\end{equation*}
and the moment map $\mu$ can be expressed using that of $S_X^{\mathrm{BZSV}}$ (see Lemma~\ref{lem:moment_map}).

Since we are working with unramified varieties, we can use a different point of view on $\check{M}_X$. The dual group $\check{G}_X$ comes with a maximal torus $\check{A}_X$ which is the dual torus of the universal Cartan $\bfA_X$ of $\bfX$. \cite[\S 7]{Sak13} defines in terms of the geometry of $\bfX$ a certain $\bG_m$-graded representation $V_X'$ of $\check{A}_X$. Its grading is concentrated in positive degrees. We denote by $S_X'$ the degree $1$ subspace, and by $N_X'$ the degree $\geq 2$ subspace. Throughout this paper we will make the following assumption.

\begin{ass}
    \label{ass:V_X_intro} The $\check{A}_X$-representation $S_X'$ extends to a (necessarily unique up to isomorphism) symplectic $\check{G}_X$-representation $S_X$, and we have an isomorphism of graded $\check{A}_X$-representations $N_X' \simeq N_X^{\mathrm{BZSV}}|_{\check{A}_X}$. 
\end{ass}
Assuming this, we then set 
\begin{equation}
    \label{eq:M_X_intro}
    V_X:=S_X[1] \oplus N_X^{\mathrm{BZSV}}, \quad \check{M}_X := V_X \times^{\check{G}_X} \check{G},
\end{equation}
where $S_X$ is placed in degree $1$ and $\check{M}_X$ is equipped with the moment map defined by the formula of Lemma~\ref{lem:moment_map}. In particular, we do not assume that $S'_X \simeq S_X^{\mathrm{BZSV}}|_{\check{A}_X}$ nor that $T^* \bfX$ is hyperspherical. For our purposes, \eqref{eq:M_X_intro} is the most natural definition of $\check{M}_X$. It will allow us to relate the relevance condition to the unramified spherical functions built in \cite{Sak13}, which are described using $V_X'$.

\begin{ex}
    Using the computations of \cite[Appendix~A]{Sak13}, it is in principle possible to check Assumption~\ref{ass:V_X_intro} for all the varieties in this list, in particular for those of Example~\ref{ex:symm_ex}. For example, the dual $\check{M}_X^{\mathrm{BZSV}}$ is computed in \cite{CDMN} for generalized linear periods.
\end{ex}

\begin{rem}
    Under the unramified Assumption~\ref{ass:unram_intro}, and if additionally $T^* \bfX$ is hyperspherical, \cite[Proposition~9.3.3]{BZSV} proves that as graded $\check{A}_X$-representations we always have
\begin{equation}
    \label{eq:S_N_inclusions}
    S'_X \hookrightarrow S_X^{\mathrm{BZSV}}|_{\check{A}_X}, \quad N'_X \hookrightarrow N_X^{\mathrm{BZSV}}|_{\check{A}_X},
\end{equation}
and that moreover the first inclusion is an isomorphism if all the weights of $S'_X$ are minuscule. Both inclusions in \eqref{eq:S_N_inclusions} are expected to be isomorphisms by \cite[Remark~9.3.4]{BZSV}. In particular, $\check{M}_X^{\mathrm{BZSV}}$ and our $\check{M}_X$ are conjectured to agree. 

$S_X^{\mathrm{BZSV}}$ is known to be symplectic if $\check{G}=\check{G}_X$ by \cite[Lemma~4.3.17]{BZSV}, or if $\bfX$ is an \emph{excellent} symmetric variety by \cite[Proposition~9.13]{Les24}. Under this same excellent hypothesis \cite[Lemma~9.6~(3)]{Les24} also shows that the weights of $S_X^{\mathrm{BZSV}}$ are always minuscule. 
\end{rem}

\textbf{For the rest of the introduction, we assume that $\bfX$ satisfies Assumptions~\ref{ass:unram_intro} and \ref{ass:V_X_intro}}. We set up some notation. We choose a maximal split torus $\bfA$ in $\bfG$ such that $(\bfA,\bfB)$ is a suitable Borel pair in $\bfG$ with respect to $\bfX$ (see \S\ref{subsubsec:spheri_var}) and compatible with $K$. We denote by $(\check{A},\check{B})$ the dual pair in $\check{G}$. We write $\bfB^-$ and $\check{B}^-$ for the Borel subgroups of $\bfG$ and $\check{G}$ opposite to $\bfB$ and $\check{B}$ respectively. Let $\Lambda$ be the group of cocharacters of $\bfA$, and set $\fa:=\Lambda \otimes_\zz \rr$. Its dual will be denoted by $\check{\fa}$. Let $\check{\Phi}^+$ be the set of positive coroots of $\bfG$. Let $W$ be the Weyl group of $\bfG$, identified with the Weyl group of $\check{G}$.

On the $\bfX$-dual side, Assumption~\ref{ass:unram_intro} implies that $\iota|_{\check{G}_X}$ is injective. Set $\check{B}_X:=\check{G}_X \cap \check{B}$ and $\check{B}_X^-:=\check{G}_X \cap \check{B}^-$, which are Borel subgroups of $\check{G}_X$ with maximal torus $\check{A}_X$. We define $\Lambda_X$, $\fa_X$, and $\check{\fa}_X$ from $\bfA_X$ in the same way as for $\bfA$. Let $\Delta_X$ be the set of normalized simple spherical roots of $\bfX$ (see \S\ref{subsubsec:norm_spheri_roots}). We denote by $\check{\Phi}_X^+$ the set of positive roots of $\check{G}_X$, and by $W_X$ its Weyl group. There is a canonical map $\bfA \twoheadrightarrow \bfA_X$. The induced inclusion $\check{A}_X \hookrightarrow \check{A}$ coincides with the restriction of $\iota$ to $\check{A}_X \subset \check{G}_X$. It also induces a canonical map $p : \fa \twoheadrightarrow \fa_X$ which restricts to $\Lambda \twoheadrightarrow \Lambda_X$.

\subsubsection{The smooth unramified spectrum of $X$}

We now explain the relationship between Conjecture~\ref{conj:unram} and the results of \cite{Sak13} on the spectrum of the space of smooth unramified compactly supported functions $C_c^\infty(X)^K$. Let $\cH(G,K)$ be the unramified Hecke algebra of $G$. Let $\delta_{(X)} \in \check{A}$ be the character defined in \cite[\S 1.7]{Sak13}. The translate $\delta_{(X)}^{1/2} \check{A}_X$ carries a natural action of $W_X$ and we have the relative Satake map 
\begin{equation*}
    \mathrm{Sat}_X : \delta_{(X)}^{1/2} \check{A}_X / W_X \to \check{A}/W.
\end{equation*}
\cite[Theorem~1.4.1]{Sak13} proves that there is an isomorphism of $\cH(G,K)$-modules 
\begin{equation}
    \label{eq:unram_spectrum}
    C_c^\infty(X)^K \simeq \cc[\delta_{(X)}^{1/2} \check{A}_X / W_X],
\end{equation}
where the structure on the right is induced by the Satake isomorphism $\cH(G,K) \simeq \cc[\check{A} / W]$ and the pullback of $\mathrm{Sat}_X$. For every $t \in \check{A}/W$, we have the evaluation character $S_t : \cH(G,K) \to \cc$. Set $M_t:=C_c^\infty(K \backslash G) \otimes_{\cH(G,K)} S_t$, which is a smooth representation of $G$. By duality and Frobenius reciprocity, evaluation at a preimage $\delta_{(X)}^{1/2}s \in \mathrm{Sat}_X^{-1}(t)$ yields a non-zero $G$-morphism
\begin{equation*}
    L_{X,s} : M_t \longrightarrow C^\infty(X).
\end{equation*}

Let $\psi$ be an unramified Arthur parameter and write $t_\psi \in \check{A}/W$ for its Satake parameter. Then $t_\psi$ lies in the image of $\mathrm{Sat}_X$ if and only if $\check{M}_X^{\psi_E} \neq \emptyset$ (see Remark~\ref{rem:psi_sat}). \eqref{eq:unram_spectrum} therefore implies that
\begin{equation*}
    M_{t_\psi} \text{ is } H\text{-distinguished} \quad \iff \quad \check{M}_{X}^{\psi_E} \neq \emptyset.
\end{equation*}
The representation $M_{t_\psi}$ admits a unique irreducible unramified quotient, namely $\pi_\psi$, but in general the quotient map $M_{t_\psi} \twoheadrightarrow \pi_\psi$ is not an isomorphism (for example, this is never the case if $\psi$ is nontempered). On the other hand, Conjecture~\ref{conj:unram} asserts that some non-zero element in $\Hom_G(M_{t_\psi},C^\infty(X))$ factors through $M_{t_\psi} \twoheadrightarrow \pi_\psi$ if and only if the stronger condition $\check{M}_{\mathrm{slice}}^{\psi_E} \neq \emptyset$ is met. This is far more restrictive than $\check{M}_{X}^{\psi_E} \neq \emptyset$. For instance, if $X$ is strongly tempered (as in the GGP case of Example~\ref{ex:GGP}), $\mathrm{Sat}_X$ is the identity and this last condition is vacuous. 

\subsection{Main results}

\subsubsection{From relevance to distinction}

In \cite{SV}, to every subset $\Theta \subset \Delta_X$ a \emph{boundary degeneration} $\bfX_{\Theta}$ of $\bfX$ is attached. This is a $\bfG$-spherical variety. If $\bfX$ is wavefront (and under an additional technical condition), \cite[Theorem~5.1.2]{SV} shows that there exist smooth asymptotic maps $e_\Theta^* : C^\infty(X) \to C^\infty(X_\Theta)$. They are $G$-equivariant morphisms that record the asymptotic behavior of functions in the $\Theta$-direction. 

Although the $e_\Theta^*$ maps are not known to exist in general, the deepest one $e_\emptyset^*$ always does thanks to \cite[Theorem~3.30]{BP25}. We show that relevance implies distinction after composing with $e_\emptyset^*$.

\begin{theorem}[Theorem~\ref{thm:deepest_facto}]
    \label{thm:deepest_intro}
    Assume that $\check{M}_{\mathrm{slice}}^{\psi_E} \neq \emptyset$. Then there exists $\delta_{(X)}^{1/2} s \in \mathrm{Sat}_X^{-1}(t_\psi)$ such that the composition $e_\emptyset^* \circ L_{X,s} : M_{t_\psi} \to C^\infty(X_\emptyset)$ is non-zero and factors through $M_{t_\psi} \twoheadrightarrow \pi_\psi$.
\end{theorem}

Note that $L_{X,s}$ lands in $G \cdot C^\infty(X)^K$, the submodule of $C^\infty(X)$ generated by the unramified functions. To deduce from Theorem~\ref{thm:deepest_intro} that $\pi_\psi$ is $H$-distinguished, it is enough to prove that $e_\emptyset^*$ is injective on $G \cdot C^\infty(X)^K$. This property holds in the group case.

\begin{ex}
    \label{ex:group_case_intro}
    Consider the group case $\bfX=\mathrm{diag}(\bfG) \backslash \bfG \times \bfG \simeq \bfG$ seen as a $\bfG \times \bfG$-spherical variety. By Casselman's theorem on asymptotics of matrix coefficients, $e_{\emptyset}^*$ is described in terms of Jacquet modules along $B^-$. In particular, its kernel is supported on Bernstein blocks associated to non-minimal parabolic subgroups. On the other hand, $(G \times G) \cdot C^\infty(G)^{K\times K}$ is supported on the unramified principal series component. Hence $e_\emptyset^*$ is injective on $(G\times G) \cdot C^\infty(G)^{K \times K}$. 
\end{ex}

To reproduce this argument, we need some control on the spectral decomposition of $C^\infty(X)$. This is supplied by \cite{DHS} under some hypotheses on $\bfX$, the most restrictive one being that it is \emph{strongly factorizable}. Their paper applies in particular to symmetric varieties. It can be checked that the results of \cite{DHS} are enough to adapt the argument of Example~\ref{ex:group_case_intro} and show that $e_\emptyset^*$ is injective on $G \cdot C^\infty(X)^K$ (see Corollary~\ref{cor:inj_deepest_asympto}).

\begin{theorem}[Theorem~\ref{thm:rel_implies_dist}]
    \label{thm:rel_implies_dist_intro}
    Assume that $\bfX$ satisfies the assumptions of \cite{DHS} (e.g. is symmetric). Then 
    \begin{equation*}
        \check{M}_{\mathrm{slice}}^{\psi_E} \neq \emptyset \quad \implies \quad \pi_\psi \text{ is } H\text{-distinguished}.
    \end{equation*}
\end{theorem}

The results of \cite{DHS} do not apply to arbitrary spherical varieties. In fact, in Remark~\ref{rem:GGP} we show that, for the GGP case $\SO(2) \subset \SO(2) \times \SO(3)$, $e_\emptyset^*$ is not injective on $G \cdot C^\infty(X)^K$ (although the conclusion of Theorem~\ref{thm:rel_implies_dist_intro} still holds by \cite{CCW}).

\subsubsection{From distinction to relevance}

The key input in \cite{Sak13} to prove the isomorphism \eqref{eq:unram_spectrum} is an explicit formula for spherical eigenfunctions in $C^\infty(X)^K$ under the $\cH(G,K)$-action. More precisely, \cite[Theorem~1.3.1]{Sak13} describes, for every $\delta_{(X)}^{1/2} s \in \delta_{(X)}^{1/2} \check{A}_X /W_X$, a spherical function in the $S_t$-eigenspace
\begin{equation*}
    \Omega_X(s) \in C^\infty(X)^K_{S_t},
\end{equation*}
where $t=\mathrm{Sat}_X(\delta_{(X)}^{1/2} s)$. Part of Assumption~\ref{ass:unram_intro} is that $X$ admits a Cartan decomposition $X=\bigsqcup_\lambda x_\lambda \cdot K$ indexed by $\lambda \in \Lambda_X^-$, the set of antidominant cocharacters in $\Lambda_X$. As a function on $\Lambda_X^-$, $\lambda \mapsto \Omega_X(s,x_\lambda)$ coincides with the restriction of a polynomial-exponential function on the lattice $\Lambda_X$. We denote by $\Exp_X(s)$\footnote{We warn the reader that in the text we normalize the exponents slightly differently, see Definition~\ref{defi:exponents}.} its set of exponents, viewed as a subset of $\check{A}$ via $\check{A}_X \hookrightarrow \check{A}$.

\begin{ex}
    In the group case $\bfX \simeq \bfG$, we have $\check{G}_X = \check{G}$, $\Lambda_X=\Lambda$ and $\delta_{(X)}=1$. For $t \in \check{A} /W$, the spherical function $\Omega_G(t)$ is the Macdonald function from \cite{McD}, i.e., the normalized unramified matrix coefficient of $\pi_t$. Its set of exponents is denoted by $\Exp_G(t)$. 
\end{ex}

Assume that we have an embedding $L : \pi_\psi \hookrightarrow C^\infty(X)$. By a generalization of Casselman's theorem proved in \cite{Del10}, $e_\emptyset^* \circ L$ can be described in terms of the unnormalized Jacquet module of $\pi_\psi$ along $B^-$. By the Iwasawa decomposition, the set of exponents of this Jacquet module is exactly $\Exp_G(t_\psi)$. Combining this with \eqref{eq:unram_spectrum} leads to the following observation.

\begin{prop}[Corollary~\ref{cor:inc_exp}]
    \label{prop:exp_inc_intro}
    Assume that $\pi_\psi$ is distinguished. Then there exists $\delta_{(X)}^{1/2} s \in \mathrm{Sat}_X^{-1}(t_\psi)$ such that $\Exp_X(s) \subset \Exp_G(t_\psi)$.
\end{prop}

To deduce that $\psi$ is relevant from an inclusion $\Exp_X(s) \subset \Exp_G(t_\psi)$, we need additional assumptions. Consider the cone $\mathrm{Cone}(\check{\Phi}_X^+)$ generated by the positive roots of $\check{G}_X$ in $\fa_X$. We also have the \emph{color cone} $\cC_X \subset \fa_X$ which is generated by the color valuations of $\bfX$ (see \S\ref{subsubsec:colors}). In general, $\mathrm{Cone}(\check{\Phi}_X^+) \subset \cC_X$ (Lemma~\ref{lem:cone_inclusion}). By \cite{Vust} (see Lemma~\ref{lem:symmetric_cone}), it is known that $\mathrm{Cone}(\check{\Phi}_X^+)= \cC_X$ if $\bfX$ is symmetric, though this also holds for rank one varieties for example. 

\begin{theorem}[Theorem~\ref{thm:disc_implies_rel}]
    \label{thm:dist_implies_rel_intro}
    Assume either that $\mathrm{Cone}(\check{\Phi}_X^+)= \cC_X$ (e.g. that $\bfX$ is symmetric), or that the connected centralizer $Z_{\check{G}}(t_\psi)^\circ$ is equal to $\check{A}$. Then 
    \begin{equation*}
        \pi_\psi \text{ is } H\text{-distinguished} \quad \implies \quad \check{M}_{\mathrm{slice}}^{\psi_E} \neq \emptyset.
    \end{equation*}
\end{theorem}

The regularity condition $Z_{\check{G}}(t_\psi)^\circ=\check{A}$ is independent of relevance. For instance, in the $\GL_n \subset \GL_n \times \GL_{n+1}$ example, regular parameters are dense among the relevant ones, but this does not always hold. In any case, by combining Theorems~\ref{thm:rel_implies_dist_intro} and \ref{thm:dist_implies_rel_intro} we prove Conjecture~\ref{conj:unram} for symmetric varieties and therefore Theorem~\ref{thm:symm_var}.

\subsection{Spherical functions and vector bundles on flag varieties}
\label{subsec:spheri_vector}

We sketch the main ideas behind the proofs of Theorems~\ref{thm:deepest_intro} and~\ref{thm:dist_implies_rel_intro}. The key idea is to show that both relevance and distinction lead to a comparison between the spherical functions $\Omega_X(s)$ of \cite{Sak13} and the Macdonald function $\Omega_G(t)$, which we summarize in Remark~\ref{rem:summarize} at the end of \S\ref{subsec:spheri_vector}. Our treatment is inspired by \cite{Ree93} and \cite{Ree94}. Reeder's goal was to compute Jacquet modules of irreducible subquotients of unramified principal series using exponents of Iwahori-fixed Whittaker functions. We repurpose his strategy for the spherical functions $\Omega_X(s)$.

\subsubsection{Polynomial-exponential expansions of spherical functions}

Let $s \in \check{A}_X$. It follows from \cite{Sak13} that the polynomial-exponential function $\Omega_X(s)$ has the form
\begin{equation*}
    \Omega_X(s,x_\lambda)=\delta_{P(X)}^{-1/2}(\varpi^\lambda) \sum_{w \in W_X / W_{s}} e^{\lambda}(ws) P_{X,ws}(\lambda), \quad \lambda \in \Lambda_X^-,
\end{equation*}
where $\delta_{P(X)}$ is a certain modular character, $W_s$ is the stabilizer of $s$ in $W_X$ and $e^{\lambda}(ws)$ is the value of the unramified character $ws$ at $\varpi^\lambda \in A_X$ ($\varpi$ a uniformizer of $F$). The polynomials $P_{X,ws} \in \cc[\fa_X]$ control the exponents of $\Omega_X(s)$. When $W_s=\{1\}$, they are constant in $\lambda$ and rational in $s$. Higher degree terms arise from the coalescence of exponents at singular parameters. 

By changing the representative $s$, it is enough to consider $P_{X,s}$. Using the Weyl character formula, following \cite[\S 4.6]{McD}, $P_{X,s}$ can be expressed in terms of the centralizer of $s$. Set 
\begin{equation*}
    \check{G}_{X,s}=Z_{\check{G}_X}(s)^\circ, \quad \check{B}_{X,s}^-:=\check{G}_{X,s} \cap \check{B}_X^-,
\end{equation*}
and let $W_s^\circ$ be the Weyl group of $\check{G}_{X,s}$. A first insight of \cite{Ree94} (which still applies to $\Omega_X(s)$) is that $P_{X,s}$ belongs to the space of $W_s^\circ$-\emph{harmonic polynomials} $\cH^{W_s^\circ}(\fa_{X,\cc})$, i.e. those killed by every invariant differential operator in $\mathrm{Sym}(\fa_{X,\cc})^{W_s^\circ}$ with zero constant term, where $\fa_{X,\cc}:=\fa_X \otimes_\rr \cc$.

Form the flag variety 
\begin{equation*}
    \cB_{X,s}:=\check{G}_{X,s}/\check{B}_{X,s}^-.
\end{equation*}
By theorems of Borel (see \cite{BGG}) and Steinberg \cite{St64}, its singular cohomology\footnote{For technical reasons, in the paper we work with the Chow ring $A^\bullet(\cB_{X,s}) \otimes_\zz \cc$ which is isomorphic to $H^{\bullet}(\cB_{X,s},\cc)$.} is given by 
\begin{equation}
    \label{eq:BGG_intro}
    H^{\bullet}(\cB_{X,s},\cc) \simeq \cH^{W_s^\circ}(\fa_{X,\cc}),
\end{equation}
which is an isomorphism of $\mathrm{Sym}(\fa_{X,\cc})$-modules. A second insight from \cite{Ree94} is that it is possible to express the image of $P_{X,s}$ through \eqref{eq:BGG_intro} as the top Chern class of a vector bundle. 

Recall that by Assumption~\ref{ass:V_X_intro} we have the $\check{G}_X$-representation $V_X$. In \cite[\S 7]{Sak13}, a certain negative subspace $V_X^- \subset V_X$ is defined (in fact \cite{Sak13} rather works with its positive counterpart). $V_X^-$ is $\check{B}_X^-$-stable, and $V_X^- \cap S_X$ is a Lagrangian subspace of $S_X$. We can consider the weight spaces $V_{X,s}:=\{ v \in V_X \; | \; s \cdot v=q^{1/2} \cdot v\}$, where $q^{1/2}$ acts by the $\bG_m$-grading, and $V_{X,s}^-:=V_{X,s} \cap V_{X}^-$. These subspaces are respectively $\check{G}_{X,s}$ and $\check{B}_{X,s}^-$-stable. Consider the vector bundle
\begin{equation*}
    \cE_{X,s}:=\check{G}_{X,s} \times^{\check{B}_{X,s}^-} (V_{X,s}/V_{X,s}^-) \longrightarrow \cB_{X,s}.
\end{equation*}
This bundle has a top Chern class $c_{\mathrm{top}}(\cE_{X,s}) \in H^{\bullet}(\cB_{X,s},\cc)$. We can adapt \cite{Ree94} to $\Omega_X(s)$.

\begin{prop}[Proposition~\ref{prop:polynomial_coho}]
    The polynomial $P_{X,s}$ corresponds through Borel's isomorphism \eqref{eq:BGG_intro}, and up to an invertible factor in the cohomology ring, to $c_{\mathrm{top}}(\cE_{X,s})$.
\end{prop}

We now apply the machinery of Chern classes. Note that for every $v \in V_{X,s}$ there is a global section $\sigma_{X,v} \in H^0(\cB_{X,s},\cE_{X,s})$ given by 
\begin{equation}
    \label{eq:sections}
    \sigma_{X,v} : g \check{B}_{X,s}^- \in \cB_{X,s} \mapsto \left( g,g^{-1} v \;\; \text{mod } V_{X,s}^- \right) \in \cE_{X,s}.
\end{equation}
Denote by $Z(\sigma_{X,v}) \subset \cB_{X,s}$ its vanishing locus. These sections generate $\cE_{X,s}$ and for $v$ in general position, they are transverse to the zero section. Hence the Poincaré dual $[Z(\sigma_{X,v})] \in H^{ \bullet}(\cB_{X,s},\cc)$ of the fundamental class of $Z(\sigma_{X,v})$ is equal to $c_{\mathrm{top}}(\cE_{X,s})$. This lets us characterize the exponents.

\begin{cor}[Corollary~\ref{cor:exp}]
    \label{cor:exp_intro}
    $P_{X,ws} \neq 0$ if and only if $\check{G}_{X,ws} \cdot V_{X,ws}^-=V_{X,ws}$.
\end{cor}

Note that here we have crucially used Assumption~\ref{ass:V_X_intro} to consider $V_{X,s}$ as a $\check{G}_{X,s}$-representation.

\begin{ex}
    \label{ex:McD_2_intro}
    In the group case $\bfX \simeq \bfG$, $V_X$ is the adjoint representation $\check{\fg}$ of $\check{G}$. For $t \in \check{A}$, $\check{G}_{G,t}$ is simply the connected centralizer $Z_{\check{G}}(t)^\circ$ and $\cB_{G,t}$ is a flag variety of $Z_{\check{G}}(t)^\circ$. We have
    \begin{equation*}
        V_{X,t}=:\check{\fg}_t=\left\{ Y \in \check{\fg} \; | \; \Ad(t)Y=qY \right\}.
    \end{equation*}
    The orbits of this variety for the $Z_{\check{G}}(t)^\circ$-action are related to the classification of simple modules for the Iwahori--Hecke algebra in \cite{KL87}. It is known that $\check{\fg}_t$ has a single open orbit $\check{\fg}_t^\circ$. Moreover, $V_X^-$ is equal to $\check{\fn}^-$, the Lie algebra of the unipotent radical of $\check{B}^-$. Corollary~\ref{cor:exp_intro} simplifies to 
    \begin{equation*}
        P_{G,wt} \neq 0 \iff \check{\fg}_{wt}^\circ \cap \check{\fn}^- \neq \emptyset.
    \end{equation*}
    This recovers the computation of the $B^-$-Jacquet module of $\pi_t$ from \cite{Ree94}.
\end{ex}

\subsubsection{Relevance and comparison of Chern classes}

We explain the proof of Theorem~\ref{thm:deepest_intro}. We want to prove that $\check{M}_{\mathrm{slice}}^{\psi_E} \neq \emptyset$ implies factorization of $e_\emptyset^* \circ L_{X,s}$ through $\pi_\psi$. The main idea is that relevance of $\psi$ allows us to compare the map $L_{X,s}:M_{t_\psi} \to C^\infty(X)$ to a matrix coefficient of $\pi_{\psi}$, by relating $\Omega_X(s)$ to $\Omega_{G}(t_\psi)$.

Since $\check{M}_X=V_X \times^{\check{G}_X} \check{G}$, we can consider $V_X$ as the subspace $V_X \times \{1\} \subset \check{M}_X$ and restrict the moment map $\mu$ there. We can easily reformulate the relevance condition as (see Proposition~\ref{prop:unram_rel})
\begin{equation}
    \label{eq:rel_mu_intro}
    \check{M}_{\mathrm{slice}}^{\psi_E} \neq \emptyset \iff \left( \exists \; \delta_{(X)}^{1/2} s \in \mathrm{Sat}_X^{-1}(t_\psi), \quad \mu(V_{X,s}) \cap \check{\fg}_{t_\psi}^\circ \neq \emptyset \right).
\end{equation}
Assume that $\check{M}_{\mathrm{slice}}^{\psi_E} \neq \emptyset$ and take $s$ given by \eqref{eq:rel_mu_intro}. Up to conjugation, we may assume that $t_\psi=\delta_{(X)}^{1/2}s$. Then $\iota : \check{G}_X \to \check{G}$ induces a map between flag varieties 
\begin{equation*}
    \iota : \cB_{X,s} \to \cB_{G,t_\psi}.
\end{equation*}
It gives rise to a pushforward morphism $\iota_* : H^{ \bullet}(\cB_{X,s},\cc) \to H^{ \bullet}(\cB_{G,t_\psi},\cc)$. Moreover, for every $v \in V_{X,s}$ we can compare the vanishing loci of the sections from \eqref{eq:sections} and show that 
\begin{equation}
    \label{eq:section_compare}
    \iota(Z(\sigma_{X,v})) \subset Z(\sigma_{G,\mu(v)}).
\end{equation}
We now use the $\check{M}_{\mathrm{slice}}^{\psi_E} \neq \emptyset$ assumption. Since $\check{\fg}_{t_\psi}^\circ$ is open in $\check{\fg}_{t_\psi}$, \eqref{eq:rel_mu_intro} guarantees that we can take $v$ such that $v$ and $\mu(v)$ are simultaneously in generic position in $V_{X,s}$ and $\check{\fg}_{t_\psi}$. Since $[Z(\sigma_{X,v})]=c_{\mathrm{top}}(\cE_{X,s})$, \eqref{eq:section_compare} implies that
\begin{equation*}
    \iota_*(c_{\mathrm{top}}(\cE_{X,s})) \in \mathrm{Im}\left(i_{\mu(v),*} : H^\bullet(Z(\sigma_{G,\mu(v)}),\cc) \to H^{\bullet}(\cB_{G,t_\psi},\cc) \right),
\end{equation*}
where $i_{\mu(v)}$ is the closed immersion $Z(\sigma_{G,\mu(v)}) \hookrightarrow \cB_{G,t_\psi}$. Since $\mu(v)$ is generic, we have $c_{\mathrm{top}}(\cE_{G,t_\psi}) \in \mathrm{Im}(i_{\mu(v),*})$. The following theorem tells us that this image is exactly the ideal generated by $c_{\mathrm{top}}(\cE_{G,t_\psi})$ in the ring $H^\bullet(\cB_{G,t_\psi},\cc)$. It is more easily proved in the Chow ring of $\cB_{G,t_\psi}$ where the localization sequence is available. 

\begin{theorem}[Theorem~\ref{thm:ideal_computation}\footnote{More precisely, we prove this result in the Chow ring $A^{\bullet}(\cB_{G,t_\psi}) \otimes_\zz \cc$, but the version in $H^{\bullet}(\cB_{G,t_\psi},\cc)$ is equivalent by Remark~\ref{rem:homo_Chow}.}]
    \label{thm:image_intro}
    For $\mu(v)$ in general position, we have 
    \begin{equation*}
        \mathrm{Im}\left(i_{\mu(v),*}\right) = c_{\mathrm{top}}(\cE_{G,t_\psi}) \cdot  H^{\bullet}(\cB_{G,t_\psi},\cc).
    \end{equation*}
\end{theorem}

We translate this back to our polynomials through Borel's isomorphism \eqref{eq:BGG_intro}. Recall that we have the canonical map $p : \fa \to \fa_X$. The induced map $\iota_* : \cH^{W_s^\circ}(\fa_{X,\cc}) \to  \cH^{W_{t_\psi}^\circ}(\fa_\cc)$ is simply the pullback $p^*$ of functions on $\fa_{X,\cc}$ to functions on $\fa_\cc$ through $p$. Moreover $\mathrm{Sym}(\fa_\cc)$ acting on $\cc[\fa_\cc]$ generates the same cyclic modules as $\cc[\Lambda]$ acting by translation. So Theorem~\ref{thm:image_intro} translates to 
\begin{equation}
    \label{eq:poly_in_intro}
    p^*(P_{X,s}) \in \cc[\Lambda] \cdot P_{G,t_\psi}.
\end{equation}
This inclusion holds for every translate $ws$. Since each $P_{X,ws}$ is attached to a distinct exponent, by the Chinese remainder theorem we can lift \eqref{eq:poly_in_intro} to a relation between $\Omega_X(s)$ and $\Omega_G(t_\psi)$.

\begin{theorem}[Theorem~\ref{thm:module_compare}]
    \label{thm:module_intro}
    If $\check{M}_{\mathrm{slice}}^{\psi_E} \neq \emptyset$, then there exists $\delta_{(X)}^{1/2} s \in \mathrm{Sat}_X^{-1}(t_\psi)$ such that 
    \begin{equation*}
        p^*(\Omega_{X}(s)) \in \cc[\Lambda] \cdot \Omega_G(t_\psi),
    \end{equation*}
    where $\cc[\Lambda]$ acts on polynomial-exponential functions on $\Lambda$ by translations.
\end{theorem}

It remains to translate Theorem~\ref{thm:module_intro} into a representation-theoretic statement. We want to prove that $e_\emptyset^* \circ L_{X,s}$ factors through $M_{t_\psi} \twoheadrightarrow \pi_\psi$. Take $v \in M_{t_\psi}$ in the kernel. Since $M_{t_\psi}^K$ generates $M_{t_\psi}$, the Iwasawa decomposition and the factorization of $e_\emptyset^* \circ L_{X,s}$ through the $B^-$-Jacquet module of $M_{t_\psi}$ imply the existence of $Q_v \in \cc[\Lambda]$ such that
\begin{equation}
    \label{eq:asympto_exp}
    e_\emptyset^* \circ L_{X,s}(v)(x_{\emptyset,p(\lambda)}) =  (Q_v \cdot p^*\Omega_X(s))(\lambda), \quad \lambda \in \Lambda,
\end{equation} 
where $x_{\emptyset,\lambda} \in X_\emptyset$ are representatives for the Cartan decomposition of $X_\emptyset$ (indexed by $\lambda \in \Lambda_X$). Since $Q_v$ only depends on $v$, \eqref{eq:asympto_exp} also holds for $X=G$. Identifying everything with polynomial-exponential functions on $\Lambda$, Theorem~\ref{thm:module_intro} implies that 
\begin{equation*}
     p^*\left(e_\emptyset^* \circ L_{X,s}(v)\right) \in \cc[\Lambda] \cdot (Q_v \cdot \Omega_G(t_\psi)) = \cc[\Lambda] \cdot (e_\emptyset^* \circ L_{G,t_\psi}(v))
\end{equation*}
But $L_{G,t_\psi} : M_{t_\psi} \to C^\infty(G)$ corresponds to taking a matrix coefficient against a non-zero vector in $(M_{t_\psi}^\vee)^K$, and thus factors through $M_{t_\psi} \twoheadrightarrow \pi_\psi$. Since the kernel of this quotient is $K$-stable, we conclude that $e_\emptyset^* \circ L_{X,s}(v)=0$ and therefore that Theorem~\ref{thm:deepest_intro} holds.

\subsubsection{Distinction implies relevance via comparison of cones}

We now explain the proof of Theorem~\ref{thm:dist_implies_rel_intro}, and more precisely the version which assumes that $\mathrm{Cone}(\check{\Phi}_X^+)=\cC_X$, as it is the most interesting. 

If $\pi_{\psi}$ is distinguished, then by Proposition~\ref{prop:exp_inc_intro} there exists $\delta_{(X)}^{1/2}s \in \mathrm{Sat}_X^{-1}(t_\psi)$ such that $\Exp_X(s) \subset \Exp_G(t_\psi)$. To make use of this, we need to explain how the negative subspace $V_X^- \subset V_X$ is built in \cite[\S 7]{Sak13}. Recall that $\cC_X$ is the color cone of $\bfX$. \cite{Sak13} shows that the nonzero $\check{A}_X$-weights in $V_X$ belong either to $\cC_X$ or $-\cC_X$. For every $\theta \in \Lambda_X$, identified with a character of $\check{A}_X$, let $V_{X,\theta}$ be the $\theta$-weight space of $V_X$. Then 
\begin{equation}
    \label{eq:negative_space}
    V_X^-=\bigoplus_{\theta \in -\cC_X \setminus \{0\}} V_{X,\theta}.
\end{equation}

\begin{ex}
    In the group case, $\cC_X=\mathrm{Cone}(\check{\Phi}^+)$ and since the non-zero $\check{A}$-weights of $V_X=\check{\fg}$ are the roots of $\check{G}$, we recover the description $V_X^-=\check{\fn}^-$ from Example~\ref{ex:McD_2_intro}.
\end{ex}

Argue by contraposition and assume that $\psi$ is not relevant. We want to prove that $\Exp_X(s) \not\subset \Exp_G(t_\psi)$, which by Corollary~\ref{cor:exp_intro} and Example~\ref{ex:McD_2_intro} amounts to proving for every $\delta_{(X)}^{1/2} s \in \mathrm{Sat}_X^{-1}(t_\psi)$ that, up to changing the representative $s$, we have 
\begin{equation}
    \label{eq:out_exp_intro}
    \check{G}_{X,s} \cdot V_{X,s}^-=V_{X,s}, \quad \text{and} \quad \check{\fg}_{t_\psi}^\circ \cap \check{\fn}^- = \emptyset.
\end{equation} 
Since $\cC_X$ is strictly convex, \eqref{eq:negative_space} means in particular that $V_{X}^-$ is of the form $V_{X}[\lambda >0]$ for some $\lambda \in \check{\fa}_X$, where $V_{X}[\lambda >0]$ is the sum of the $\theta$-weight spaces with $\langle \lambda,\theta \rangle >0$. It turns out that we can characterize relevance exactly in these terms, though this requires going through some lengthy manipulations involving $\fsl_2$-triples.

\begin{prop}[Proposition~\ref{prop:half_rel}]
    \label{prop:lambda_intro}
    $\check{M}_{\mathrm{slice}}^{\psi_E}=\emptyset$ if and only if for all $\delta_{(X)}^{1/2} s \in \mathrm{Sat}_X^{-1}(t_\psi)$ there exists $\lambda \in \check{\fa}_X$ such that 
    \begin{equation*}
        \check{G}_{X,s} \cdot V_{X,s}[\lambda >0]=V_{X,s}, \quad \text{and} \quad \check{\fg}_{t_\psi}^\circ \cap \check{\fg}_{t_\psi}[\lambda \geq 0] = \emptyset.
    \end{equation*}
\end{prop}

Since we can replace $s$ by any element in its $W_X$-orbit, it remains to find $w \in W_X$ such that $-\cC_X \subset \{ w\lambda\geq 0\}$ and $-p(\mathrm{Cone}(\check{\Phi}^+)) \subset \{ w\lambda \geq 0\}$, where $p : \fa \twoheadrightarrow \fa_X$. In general, $\mathrm{Cone}(\check{\Phi}_X^+) \subset \mathrm{Cone}(p(\check{\Phi}^+)) \subset \cC_X$ (see Lemma~\ref{lem:cone_inclusion}), and the dual cone of $-\mathrm{Cone}(\check{\Phi}_X^+)$ is the negative Weyl chamber of $\check{G}_X$, hence a fundamental domain for the action of $W_X$ on $\check{\fa}_X$. So the existence of such $w$ follows from our $\mathrm{Cone}(\check{\Phi}_X^+)=\cC_X$ assumption. This shows that $\Exp_X(s) \not\subset \Exp_G(t_\psi)$ and therefore proves Theorem~\ref{thm:dist_implies_rel_intro} in this case.

We emphasize that although we need the $\mathrm{Cone}(\check{\Phi}_X^+)=\cC_X$ assumption to prove Theorem~\ref{thm:dist_implies_rel_intro}, we believe that the argument could work for arbitrary $\bfX$, as illustrated by this example.

\begin{ex}
    \label{ex:GGP_intro_lambda}
    Consider the simplest GGP example $\bfX=\GL_1 \backslash \GL_1 \times \GL_2$ and the Arthur parameter $\psi=\Sym^0 \cc^2 \boxtimes (\chi_z \boxtimes \Sym^1 \cc^2)$, where $\cc^2$ is the standard representation of $\SL_2(\cc)$ and $\chi_z$ the unramified character of $W_F$ sending $\Fr$ to $z \in S^1$. $\psi$ is relevant if and only if $z=1$. Recall that $\check{G}_X=\check{G}=\GL_1(\cc) \times \GL_2(\cc)$ and that, by \cite{GGP2}, $V_X=(\cc \otimes \cc^2) \oplus (\cc \otimes \cc^2)^*$, where $\cc$ and $\cc^2$ are the standard representations of $\GL_1(\cc)$ and $\GL_2(\cc)$, with $\bG_m$-grading concentrated in degree $1$. Hence, $t_\psi$ acts with the four eigenvalues $z^{\pm 1} q^{\pm 1/2}$.

    If $z \neq 1$, then $V_{X,t_\psi}=V_X[t_\psi=q^{1/2}]=\{0\}$. On the other hand, identify $\check{\fg}$ with $M_1(\cc) \oplus M_2(\cc)$. Then $\check{\fg}_{t_\psi}=\cc E_{1,2}$, and $\check{\fg}_{t_\psi}^\circ=\cc^\times E_{1,2}$. If we write $\lambda=(x,y_1,y_2) \in \check{\fa}$, its weight on $E_{1,2}$ is $y_1-y_2$. Thus any $\lambda$ with $y_1<y_2$ satisfies Proposition~\ref{prop:lambda_intro}, and this already implies that $-\mathrm{Cone}(\check{\Phi}^+) \subset \{\lambda \geq 0\}$. Let $(e_1, f_1,f_2)$ be the canonical basis of $\fa$. Then $\cC_X$ is generated by $e_1+f_1$ and $-e_1-f_2$. So $-\cC_X \subset \{ \lambda\geq 0\}$ amounts to $y_1 \leq -x \leq y_2$. This shows that, although $\mathrm{Cone}(\check{\Phi}_X^+)=\cC_X$ does not hold in this example, we can still find a suitable $\lambda$ that leads to $\Exp_X(t_\psi) \not\subset \Exp_G(t_\psi)$ (e.g. $(0,-1,1)$). For symmetric varieties, the argument works with any $\lambda$ given by Proposition~\ref{prop:lambda_intro}.
\end{ex}

\begin{rem}
    \label{rem:summarize}
    To summarize, we show that for all $\bfX$ satisfying Assumptions~\ref{ass:unram_intro} and \ref{ass:V_X_intro} we have
     \begin{equation*}
        \pi_\psi \text{ is } H\text{-distinguished} \; \implies \; \left( \exists \; \delta_{(X)}^{1/2} s \in \mathrm{Sat}_X^{-1}(t_\psi), \quad p^*(\Omega_{X}(s)) \in \cc[\Lambda] \cdot \Omega_G(t_\psi) \right) \impliedby \; \check{M}_{\mathrm{slice}}^{\psi_E} \neq \emptyset.
    \end{equation*}
   The content of Theorem~\ref{thm:symm_var} is that both implications are equivalences for symmetric varieties.
\end{rem}

\subsection{Disclosure of AI use}

We disclose our use of the version of GPT available to us (mainly GPT-6) for the following tasks, in order of decreasing significance in our opinion. 

\begin{enumerate}
    \item Giving evidence for Theorem~\ref{thm:image_intro}, first numerically and then by proposing a proof and a reference. In this approach, Theorem~\ref{thm:image_intro} was a consequence of the global invariant cycle theorem (\cite[Théorème~4.1.1(ii)]{Deligne71}). We chose instead to take this opportunity to learn more about the theory of Chern classes and give our own proof in \S\ref{subsec:ideal_chern} using only basic tools from intersection theory. AI nevertheless suggested working in the Chow ring rather than in singular cohomology, as in \cite{Ree94}, and helped us read the relevant sections of \cite{Fulton} and test some arguments. It also found a reference there for a technical input (Lemma~\ref{lem:fiber}).
    \item Helping with initial numerical computations to test whether the idea of reading relevance from exponents of spherical functions, originally devised by the author for the non-tempered GGP conjectures, could work for general spherical varieties. These computations also gave counterexamples to some earlier formulations, which led us to recognize the role of the $\mathrm{Cone}(\check{\Phi}_X^+)=\cC_X$ condition.
    \item Helping navigate the literature on spherical varieties \cite{Kn91}, \cite{Kn94}, \cite{Sak13}, \cite{Kn14}, \cite{SV}, \cite{KS17} and \cite{BZSV}. In particular, AI spotted a gap in our treatment of Whittaker inductions in a previous version, which led to Lemma~\ref{lem:KS_check}.
    \item Proofreading previous drafts and catching several mistakes, especially in our earlier treatments of Theorem~\ref{thm:image_intro}, streamlining some of our arguments and improving the exposition.
\end{enumerate}

This paper was written by the author, who takes full responsibility for its content.

\subsection{Acknowledgements}

The author thanks Raphaël Beuzart-Plessis for suggesting that his original approach to proving the non-tempered unramified GGP conjecture using asymptotics of spherical functions could be adapted to arbitrary spherical varieties. He thanks the organizers and participants of the learning seminar on Relative Langlands in Marseille, where some ideas for the present article emerged. He is also grateful to Michael Puschnigg for introducing him to Chern classes in his doctoral course. Finally, he thanks Weixiao Lu and Wyatt Reeves for helpful discussions. 

The author was supported by the Max Planck Institute for Mathematics in Bonn, which he thanks for its hospitality and financial support.

\section{Preliminaries on spherical varieties and their dual varieties}
\label{sec:preliminaries}

In \S\ref{subsec:red_gr} and \S\ref{subsec:spheri}, we collect the notation and results on reductive groups and spherical varieties needed in the rest of the paper. In \S\ref{subsec:dual_group}, we describe some properties of the dual morphism $\iota : \check{G}_X \times \SL_2(\cc) \to \check{G}$. Finally, in \S\ref{subsec:dual_var}, we explain our definition of the dual variety $\check{M}_X$.

\subsection{Reductive groups and their representations}
\label{subsec:red_gr}

\subsubsection{Fields and algebraic groups}
\label{subsubsec:Fields_and_Groups}

$F$ is a $p$-adic field with ring of integers $\cO$ and residue cardinality $q$. We pick an uniformizer $\varpi$. The absolute value $\Val{\cdot}$ on $F$ is normalized so that $\Val{\varpi}=q^{-1}$. 

Let $\bar{F}$ be an algebraic closure of $F$. Write $W_F$ for the Weil group of $F$. Let $I_F \subset W_F$ be the inertia subgroup. Let $\mathrm{Fr} \in W_F$ be an arithmetic Frobenius which is sent to $\varpi$ under the local class field theory map $W_F \to F^\times$. We write $\Val{\cdot}$ for the composition of this map with the absolute value. 

We will write objects in $\textbf{bold}$ font for schemes over $F$, and in usual font for their $F$-points. We add a subscript $\overline{F}$ to denote base change to this algebraic closure. For algebraic groups over $\cc$, we will not distinguish between schemes and their $\cc$-points. We denote by $\bG_a$ and $\bG_m$ the additive and multiplicative group schemes respectively, over $F$ or $\cc$ (depending on the context).

If $H \subset G$ are groups, we will write $N_G(H)$ for the normalizer of $H$ in $G$, and $Z_G(H)$ for the centralizer of $H$ in $G$. If $g \in G$, its centralizer in $G$ will be denoted by $Z_G(g)$. We denote by $[G,G]$ the derived group of $G$. If $G$ acts on a set $X$, we write $X^g$ for the set of points fixed by $g \in G$.

\subsubsection{Complex reductive groups and $\fsl_2$-triples}

If $G$ is a complex reductive group equipped with a Borel pair $(A,B)$, we denote by $\fg$ its complex Lie algebra and by $[\cdot,\cdot]$ its Lie bracket. For each root $\alpha$, we write $\fg_\alpha$ for the corresponding root space. We write $\mathrm{pr}_{\alpha}$ for the projection onto $\fg_{\alpha}$ with respect to the root space decomposition of $\fg$ relative to $A$. Let $B^-$ be the Borel subgroup of $G$ opposite to $B$ with respect to $A$. 

If $V$ is an algebraic representation of $G$, we also denote by $V$ the induced representation of $\fg$. If $g \in G$, $X \in \fg$, and $z \in \cc$ we have the eigenspace 
\begin{equation*}
    V[g=z]:=\{ v \in V \; | \; g\cdot v = z v\}, \quad V[X=z]:=\{ v \in V \; | \; X\cdot v = z v\}
\end{equation*}
Let $X^*(A)$ and $X_*(A)$ be the groups of characters and cocharacters of $A$. For $\chi \in X^*(A)$ we have the weight space $V_\chi$. For $\lambda \in X_*(A) \otimes_\zz \rr$, set 
\begin{equation*}
    V[\lambda \geq 0]:=\bigoplus_{\langle \chi,\lambda \rangle \geq 0} V_\chi, \quad V[\lambda > 0]:=\bigoplus_{\langle \chi,\lambda \rangle > 0} V_\chi,
\end{equation*}
where $\langle \cdot,\cdot \rangle$ is the natural pairing between characters and cocharacters. If $V$ is a graded representation, i.e. if it receives an additional commuting action from $\bG_m$, for $m \in \zz$ we write 
\begin{equation*}
    V[m]:=\{v \in V \; | \; t \cdot v=t^m v, \quad \forall \; t \in \bG_m \}.
\end{equation*}
Finally, if $v \in V$ we denote by $Z_G(v)$ its stabilizer in $G$, and by $Z_{\fg}(v)$ its stabilizer in $\fg$ for the associated Lie-algebra representation.

We denote by $\mathrm{Ad}$ and $\mathrm{ad}$ the adjoint actions of $G$ and $\fg$ respectively on $\fg$. We use the same notations for the coadjoint actions on the dual $\fg^*$. For $e \in \fg$, we write $\fg^e$ or $(\fg^*)^e$ for the kernel of $\mathrm{ad}(e)$ on $\fg$ and $\fg^*$ respectively. 

If $\varphi :  H \to G$ is a morphism of complex algebraic groups, we write $d \varphi : \fh \to \fg$ for its differential. Moreover, if $\varphi : \SL_2(\cc) \to G$, its associated $\mathfrak{sl}_2$-triple is $(e,h,f)$ with 
\begin{equation*}
    e=d\varphi \begin{pmatrix}
        0 & 1 \\ 0 & 0
    \end{pmatrix}, \quad h=d\varphi \begin{pmatrix}
        1 & 0 \\ 0 & -1
    \end{pmatrix}, \quad f=d\varphi \begin{pmatrix}
        0 & 0 \\ 1 & 0
    \end{pmatrix},
\end{equation*}
so that $[h,e]=2e$, $[h,f]=-2f$ and $[e,f]=h$. We say that $\varphi$ is principal if $e$ is regular nilpotent in $\fg$. We will write $\cc^2$ for the standard representation of $\SL_2(\cc)$, and $\Sym^j \cc^2$ for its $j$-th symmetric power. We will use the same notation for the corresponding $\mathfrak{sl}_2$-module.

\subsubsection{Reductive groups}
\label{subsubsec:red_groups}

In this paper, $\textbf{G}$ will be a split connected reductive group over $F$ (so that $G=\textbf{G}(F)$). Let $(\bfA,\bfB)$ be a Borel pair of $\bfG$. The opposite Borel subgroup of $\bfB$ with respect to $\bfA$ is denoted by $\textbf{B}^-$, and their respective unipotent radicals are $\textbf{N}$ and $\textbf{N}^-$. Let $W=N_G(A)/A$ be the Weyl group of $G$.

We write $X^*(\bfA)$ for the group of characters of $\bfA$, and $X_*(\bfA)$ for its cocharacters. We set $\fa:=X_*(\textbf{A}) \otimes_\zz \rr$, $\check{\fa}:=X^*(\textbf{A}) \otimes_\zz \rr$ and $\fa_\cc$, $\check{\fa}_\cc$ for their complexifications. These spaces are in duality via the pairing $\langle \cdot,\cdot \rangle$. 

We write $\Phi$ and $\Phi^+$ for the sets of roots and positive roots of $(\textbf{G},\textbf{A},\textbf{B})$, and $\check{\Phi}$, $\check{\Phi}^{+}$ for the corresponding coroots. Let $\Delta$ and $\check{\Delta}$ be the sets of simple roots and coroots respectively. For every $\alpha \in \Phi$, we write $\check{\alpha} \in \check{\Phi}$ for the corresponding coroot and $s_\alpha \in W$ for the corresponding reflection. Set $\rho=1/2 \sum_{\alpha \in \Phi^+} \alpha$ and $\check{\rho}=1/2 \sum_{\alpha \in \Phi^+} \check{\alpha}$.

Let $\check{G}$ be the dual group of $\textbf{G}$. This is the connected complex reductive group $\check{G}$ equipped with a Borel pair $(\check{A},\check{B})$ corresponding to the based root datum $(X_*(\textbf{A}),\check{\Delta},X^*(\textbf{A}),\Delta)$. We write $\check{B}^-=\check{A}\check{N}^-$ for the opposite Borel subgroup of $\check{B}=\check{A}\check{N}$. We identify the Weyl groups of $\bfG$ and $\check{G}$ and still denote them by $W$. We write $\check{\fg}$ for the complex Lie algebra of $\check{G}$, $\check{\fn}$ for that of $\check{N}$, and $\check{\fn}^-$ for that of $\check{N}^-$. We identify $\check{\fa}_\cc$ with $\mathrm{Lie}(\check{A})$ via differentiation of cocharacters.

We will use the following notation for characters and cocharacters. If $\chi \in X^*(\bfA)$ and $\lambda \in X_*(\bfA)$, we set for $a \in A$ and $x \in F^\times$ 
\begin{equation}
    \label{eq:char_1}
    e^{\chi}(a)=\chi(a) \in F^\times, \quad x^{\lambda}=\lambda(x) \in A.
\end{equation}
In particular, $e^{\chi}(x^{\lambda})=x^{\langle \chi,\lambda \rangle}$. We have the canonical identifications $X^*(\bfA) \simeq X_*(\check{A})$ and $X_*(\bfA) \simeq X^*(\check{A})$. To reiterate, for $t \in \check{A}$ and $z \in \cc^\times$ we have 
\begin{equation}
    \label{eq:char_2}
    e^{\lambda}(t) \in \cc^\times, \quad z^{\chi} \in \check{A}.
\end{equation}
More generally, for $\chi\in\check{\fa}$ and $z\in\rr_{>0}$, we denote by $z^\chi$ the unique element of $\check{A}$ satisfying $e^{\lambda}(z^\chi)=z^{\langle \chi,\lambda \rangle}$ for all $\lambda \in X_*(\bfA)$.

We can identify $\check{A}$ with the torus of unramified characters $\Hom(A/\bfA(\cO),\cc^\times)$. For $t \in \check{A}$, we denote by $\chi_t$ the corresponding character, which satisfies
\begin{equation}
    \label{eq:char_3}
    \chi_t(\varpi^{\lambda})=e^{\lambda}(t), \quad \lambda \in X_*(\bfA).
\end{equation}

We will also write $\Lambda$ for $X_*(\bfA)$. For every $C \leq 0$, we set 
\begin{equation*}
    \Lambda[\leq C]:=\{ \lambda \in \Lambda \; | \; \langle \alpha,\lambda \rangle \leq C, \quad \alpha \in \Delta \}, \quad \Lambda^-:=\Lambda[\leq 0].
\end{equation*}
The corresponding set in $A$ is $\varpi^{\Lambda^-}$. 

A parabolic subgroup of $\textbf{G}$ is standard (resp. anti-standard) if it contains $\textbf{B}$ (resp. $\textbf{B}^-$). It is semistandard if it contains $\bfA$. We write $\delta_P$ for the modulus character of $P$, and we still write $\delta_P \in \check{A}$ for its restriction to $A$ (an unramified character). Every semistandard parabolic subgroup $\bfP$ admits a unique Levi decomposition $\bfP=\bfM \bfU$ where $\bfM$ is its Levi subgroup containing $\bfA$, and $\bfU$ is the unipotent radical of $\bfP$. Let $\Phi_M$ be the set of roots of $\bfM$, $\Phi_M^+$ (resp. $\Delta_M$) the subset of positive (resp. simple) roots in $\bfM$, and $\Phi_U$ the set of roots of $\bfA$ in $\mathrm{Lie}(\bfU)$. We have the corresponding sets of coroots $\check{\Phi}_M$, $\check{\Phi}_M^+$ and $\check{\Delta}_M$. Set $\rho_M= 1/2 \sum_{\alpha \in \Phi_M^+} \alpha$ and $\rho_P=1/2 \sum_{\alpha \in \Phi_U} \alpha$, so that $\delta_P^{1/2}=q^{-\rho_P}$. Finally, we have the Weyl group $W_M \subset W$. 

We say that a Levi subgroup $\bfM$ of $\bfG$ is standard if it is the Levi subgroup containing $\bfA$ of a standard parabolic subgroup $\bfP$. For $\alpha\in\Delta$, we denote by $\bfP_\alpha$ the standard parabolic subgroup whose standard Levi subgroup $\bfM_\alpha$ satisfies $\Delta_{M_\alpha}=\{\alpha\}$. We then have $\bfM_\alpha=[\bfM_\alpha,\bfM_\alpha]\bfA$.

\subsubsection{Smooth representations}

Let $\pi$ be a smooth representation of $G$. If $J$ is an compact open subgroup of $G$, we write $\pi^J$ for the space of $J$-fixed vectors of $\pi$. If $\sigma$ is another smooth representation of $G$, we denote by $\Hom_G(\pi,\sigma)$ the space of smooth morphisms between them. We write $\pi^\vee$ for the smooth contragredient of $\pi$.

If $H \leq G$ is a closed subgroup and if $\sigma$ is a smooth representation of $H$, we denote by $\mathrm{Ind}_H^G \sigma$ and $\mathrm{ind}_H^G \sigma$ the smooth unnormalized induction and compactly supported induction respectively.

For any semistandard parabolic subgroup $P=MU$ of $G$ and any smooth representation $\pi$ of $G$, we write $J_P(\pi)$ for the unnormalized Jacquet module of $\pi$ along $P$ (see \cite[\S VI.1.2]{Renard}), and $j_P(\pi)=\delta_P^{-1/2} \otimes J_P(\pi)$ for the normalized version. By abuse of notation, we will still write $v$ for the projection of a $v \in \pi$ in any of them. If $\sigma$ is a smooth representation of $M$, we write $I_P^G \sigma$ for its normalized parabolic induction to $G$.

If $\bfX$ is a $\bfG$-variety, we say that a locally constant function $f : X \to \cc$ is uniformly locally constant if there exists a compact open subgroup $J \subset G$ such that $f(x\cdot j)=f(x)$ for all $x \in X$ and $j \in J$. We denote by $C^\infty(X)$ the space of uniformly locally constant functions on $X$, and $C_c^\infty(X)$ its subspace of compactly supported functions. They are both smooth representations of $G$. More generally, if $\cL$ is a $G$-equivariant complex line bundle on $X$, we denote by $C^\infty(X,\cL)$ and $C_c^\infty(X,\cL)$ its spaces of sections subject to the same conditions.

\subsubsection{Unramified representations}

Since $\bfG$ is split, we can extend it to a smooth reductive group scheme over $\cO$, together with extensions of the Borel pair $(\bfA,\bfB)$ to $\cO$. We then set $K:=\bfG(\cO)$. This is a hyperspecial maximal compact subgroup of $G$ compatible with $(\bfA,\bfB)$ so that we have the Iwasawa decomposition $G=BK$ and the Cartan decomposition $G=K \varpi^{\Lambda^-} K$. 

We write $\cH(G,K)$ for the unramified Hecke algebra $C_c^\infty(K\backslash G /K)$, equipped with convolution for the Haar measure of $G$ which gives $K$ volume $1$. We have the Satake isomorphism (see \cite{Gross})
\begin{equation}
    \label{eq:Satake}
    \cH(G,K) \simeq \cc[\check{A}/W]. 
\end{equation}
To lighten notation, we will use the same notation for an element $t \in \check{A}/W$ and its representative $t \in \check{A}$. For every $t \in \check{A}/W$, we obtain through \eqref{eq:Satake} a character $S_t : \cH(G,K) \to \cc$.

We say that a smooth representation $\pi$ of $G$ is unramified if $\pi^K \neq \{0\}$. The Satake isomorphism induces a bijection between $\check{A}/W$ and the set of isomorphism classes of irreducible unramified representations of $G$. For $t\in\check{A}/W$, we denote by $\pi_t$ the corresponding representation, characterized by the property that $\cH(G,K)$ acts on the one-dimensional space $\pi_t^K$ through $S_t$.

The compact induction $\mathrm{ind}_K^G(1)=C_c^\infty(K\backslash G)$ receives commuting actions of $\cH(G,K)$ on the right and of $G$ on the left. For $t \in \check{A}/W$, we set 
\begin{equation}
    \label{eq:M_t_defi}
    M_{t}:=\mathrm{ind}_K^G(1) \otimes_{\cH(G,K)} S_t,
\end{equation}
which is a smooth $G$-representation. It is generated by the image of the unramified vector $1_K$ which we denote by $v_t^\circ$. By Frobenius reciprocity, for every smooth representation $\pi$ of $G$ we have 
\begin{equation}
    \label{eq:universal_module}
    \Hom_G(M_{t},\pi) \simeq \left\{v \in \pi^K \; \big| \; f.v=S_t(f)v, \; f \in \cH(G,K) \right\}.
\end{equation}
In particular, $\pi_t$ is the unique irreducible quotient of $M_t$.

\begin{rem}
    We warn the reader that in general $M_{t}$ is not the standard module of $\pi_t$. For example, if $G=\SL_2$ and $t=-1$ where $-1 \in \check{A} \simeq \cc^\times$, $I_B^G(\chi_t)$ decomposes as a direct sum of two irreducible components $\pi_+ \oplus \pi_-$, with $\pi_+$ unramified. However, it is explained in \cite[\S 4]{AP12} that $M_{-1}$ is a non-trivial extension of $\pi_+$ and $\pi_-$ (this construction is attributed to Savin). But for $\GL_n$, $M_{t}$ is indeed the standard module by \cite[Corollary~1.4]{Moss21}.
\end{rem}

\subsubsection{Unramified Arthur parameters and representations}

\begin{defi}
    An unramified Arthur parameter for $G$ is a $\check{G}$-conjugacy class of continuous morphisms 
    \begin{equation*}
        \psi : W_F \times \SL_2(\cc) \to \check{G},
    \end{equation*}
    such that the restriction of $\psi$ to $W_F$ is semisimple, bounded and trivial on $I_F$, and the restriction to $\SL_2(\cc)$ is algebraic.

    Given a representative $\psi$, we write $(e_\psi,h_\psi,f_\psi)$ for the $\mathfrak{sl}_2$-triple associated to $\psi|_{\SL_2(\cc)}$. After conjugating, we may and will always assume that $s_\psi:=\psi(\mathrm{Fr},1) \in \check{A}$ and $h_\psi \in X_*(\check{A})$. We then set  
    \begin{equation}
        \label{eq:char_defi}
        t_\psi:=s_\psi q^{-h_\psi/2} \in \check{A}.
    \end{equation}
    The images of $s_\psi$ and $t_\psi$ in $\check{A}/W$ only depend on $\psi$.
\end{defi}

\begin{defi}
    We say that $\psi$ is regular if $Z_{\check{G}}(t_\psi)^\circ=\check{A}$.
\end{defi}

\begin{defi}
    If $\psi$ is an unramified Arthur parameter, we set $\pi_\psi:=\pi_{t_\psi}$. 
\end{defi}

\subsection{Spherical varieties}
\label{subsec:spheri}

In this paper, we will work with two settings: the \emph{variety} case and the \emph{Whittaker} case. From \S\ref{subsubsec:spheri_var} to \S\ref{subsubsec:colors}, we describe in detail the variety setting. We then explain the modifications for the Whittaker one in \S\ref{subsubsec:Whittaker}.

\subsubsection{Basic structure of spherical varieties}
\label{subsubsec:spheri_var}

We take a split connected reductive group $\bfG$ as in \S\ref{subsubsec:red_groups} and for now we only fix a Borel $\bfB \subset \bfG$.

\begin{defi}
    A spherical variety for $\bfG$ over $F$ is a geometrically integral normal $\bfG$-variety $\bfX$ such that $\bfB_{\bar{F}}$ has an open orbit in $\bfX_{\bar{F}}$. By uniqueness, this orbit is defined over $F$, and we denote it by $\bfX^\circ$.
\end{defi}
We will always \textbf{assume} that $\bfX$ is affine and homogeneous. Let $x_0 \in X^\circ$ (which exists by \cite[Proposition~3.2.1]{Sak08}). Let $\bfH$ be the stabilizer of $x_0$ so that 
\begin{equation*}
    \bfX \simeq \bfH \backslash \bfG.
\end{equation*}

We denote by $\textbf{P}(X)$ the stabilizer of $\textbf{X}^\circ$, which is a standard parabolic subgroup of $\textbf{G}$. Following \cite[\S 2.1]{Sak13}, we choose an adapted Levi subgroup $\bfL(X)$ of $\bfP(X)$ so that, in particular, $[\bfL(X),\bfL(X)] \subset \bfH$. This implies that the quotient 
\begin{equation*}
    \bfA_X := \bfL(X)/(\bfL(X) \cap \bfH)
\end{equation*}
is a torus. This is the universal Cartan of $\bfX$. We choose a maximal torus $\bfA$ inside $\bfB \cap \bfL(X)$ so that we have the isomorphism 
\begin{equation}
    \label{eq:A_X_iso}
    \bfA / (\bfA \cap \bfH) \xrightarrow{\sim} \bfA_X.
\end{equation}
In particular, $\bfA_X$ is split. The orbit map $a \mapsto x_0 \cdot a$ descends to $\bfA_X$ and identifies it with a subvariety of $\bfX$. Let $\bfU(X)$ be the unipotent radical of $\bfP(X)$. By the local structure theorem (\cite[Theorem~2.3.4]{SV}), the map $(a,u) \mapsto (x_0 \cdot a) \cdot u$ induces an isomorphism
\begin{equation}
    \label{eq:loc_structure}
    \bfA_X \times \bfU(X) \xrightarrow{\sim} \bfX^\circ.
\end{equation} 

As in \S~\ref{subsubsec:red_groups}, we write $\check{A}_X$ for the complex dual torus of $\bfA_X$. We also write $\Lambda_X:=X_*(\bfA_X)$, $\fa_X=X_*(\bfA_X) \otimes_\zz \rr$ and $\check{\fa}_X=X^*(\bfA_X) \otimes_\zz \rr$. From \eqref{eq:A_X_iso}, we obtain the canonical maps 
\begin{equation*}
    \iota : \check{A}_X \to \check{A}, \quad p : \fa \twoheadrightarrow \fa_X.
\end{equation*}
We identify $\check{\fa}_{X,\cc}$ with $\mathrm{Lie}(\check{A}_X)$.

In general, $\iota$ has finite kernel. We will always \textbf{assume} that it is injective. This holds under the assumptions of \cite[\S 8]{Sak13}, which we will need later. If $s \in \check{A}_X$, we will often simply write $s$ again for $\iota(s) \in \check{A}$. We also have the induced maps $X^*(\bfA_X) \hookrightarrow X^*(\bfA)$, $\Lambda \twoheadrightarrow \Lambda_X$. We will use the same notations for characters and cocharacters of $\bfA_X$ and $\check{A}_X$ as in \eqref{eq:char_1}, \eqref{eq:char_2} and \eqref{eq:char_3}. Set 
\begin{equation}
    \label{eq:delta_(X)}
    \delta_{(X)}:=\delta_B \delta_{P(X)}^{-1}=\delta_{B \cap L(X)} \in \check{A}.
\end{equation}

An important class of spherical varieties is that of symmetric varieties.

\begin{defi}
    A spherical variety $\bfX$ is said to be symmetric if $\bfH$ is the subgroup $\bfG^\theta$ of $\bfG$ fixed by an involution $\theta$ defined over $F$.
\end{defi}

\subsubsection{Normalized spherical roots of $\bfX$}
\label{subsubsec:norm_spheri_roots}

We briefly recall the construction of the root system of $\bfX$ and refer the reader to \cite[\S 2.1]{SV} for more details. Let $F(\bfX)$ be the field of rational functions on $\bfX$, and $F(\bfX)^{(\bfB)}$ its multiplicative subgroup of non-zero rational $\bfB$-eigenfunctions. Because $\bfX$ is spherical, we have an exact sequence 
\begin{equation}
    \label{eq:ses}
    1 \longrightarrow F^\times \longrightarrow F(\bfX)^{(\bfB)} \longrightarrow X^*(\bfA_X) \longrightarrow 1,
\end{equation}
where the last map sends a $\chi$-eigenfunction $f$ to $\chi$ (a character of $\bfB$ which necessarily factors through $\bfA_X$). For every $\bfG$-invariant $\qq$-valued valuation on $F(\bfX)$ trivial on $F^\times$, we therefore obtain a group morphism $X^*(\bfA_X) \to \qq$ which we identify with an element of $\fa_X$. 
\begin{defi}
    The cone in $\fa_X$ generated by the images of the valuations is the \emph{valuation cone} of $\bfX$. We denote it by $\cV_X$, and consider its negative dual cone
    \begin{equation*}
        \cV_X^\perp = \{ \chi \in \check{\fa}_X \; | \; \langle \chi,\lambda \rangle \leq 0, \quad \lambda \in \cV_X \}.
    \end{equation*}
    It is known that $\cV_X^\perp$ is a strictly convex rational polyhedral cone by \cite[Corollary 6.3]{Kn91}. The primitive generators in $X^*(\bfA_X)$ of the extremal rays of $\cV_X^\perp$ are called \emph{spherical roots}. We denote their set by $\Sigma_X$.
\end{defi}

By \cite[\S~2.2 and Corollary~3.1.2]{SV}, for each $\gamma \in \Sigma_X$ there are three mutually exclusive possibilities. Here we identify $X^*(\bfA_X)$ as a subset of $X^*(\bfA)$.
\begin{itemize}
    \item Type $T$: $\gamma$ is proportional to a root $\alpha \in \Phi^+$ with $\alpha \in X^*(\bfA_X)$.
    \item Type $N$: $\gamma$ is proportional to a root $\alpha \in \Phi^+$ with $\alpha \notin X^*(\bfA_X)$.
    \item Type $G$: $\gamma$ is proportional to $\alpha+\beta$ for two superstrongly orthogonal roots $\alpha, \beta \in \Phi^+$, i.e., $\Phi\cap (\rr \alpha + \rr \beta)=\{ \pm \alpha, \pm \beta\}$.
\end{itemize}

\begin{defi}
    The elements $\alpha$ and $\alpha+\beta$ that arise through this procedure are called the \emph{normalized spherical roots} of $\bfX$. We denote their set by $\Delta_X$. 
\end{defi}
Equivalently, the normalized spherical roots are the primitive generators in the root lattice $\zz \Phi$ of the extremal rays of $\cV_X^\perp$. If $\gamma \in \Delta_X$ is of type $G$, by \cite[Lemma~6.1]{KS17} there exists a unique decomposition $\gamma=\alpha + \beta$ (up to permutation) if we further impose that there exist $\delta_1, \delta_2 \in \Delta$ such that $\check{\alpha}-\check{\beta}=\check{\delta}_1-\check{\delta}_2$. We will always assume that $\alpha$ and $\beta$ are chosen in this way.

In this paper, we will always \textbf{assume} that $\bfX$ has no spherical roots of type $N$. Equivalently, $\Delta_X \subset X^*(\bfA_X)$. For every $C \leq 0$, we set 
\begin{equation*}
    \Lambda_X[\leq C]:=\{ \lambda \in \Lambda_X \; | \; \langle \alpha,\lambda \rangle \leq C, \quad \alpha \in \Delta_X \}, \quad \Lambda_X^-:=\Lambda_X[\leq 0].
\end{equation*}
The corresponding set in $A_X$ is $\varpi^{\Lambda_X^-}$.

We finally recall an important definition in the context of \cite{SV}. Let $\fa^-$ be the negative Weyl chamber of $\bfG$, i.e. $\fa^-=\{\lambda \in \fa \; | \; \langle \alpha,\lambda \rangle \leq 0, \; \alpha \in \Phi^+ \}$. By \cite[Corollary 5.3]{Kn91}, the image of $\fa^-$ under $\fa \twoheadrightarrow \fa_X$ is always contained in $\cV_X$.

\begin{defi}
    The variety $\bfX$ is \emph{wavefront} if the image of $\fa^-$ under $\fa \twoheadrightarrow \fa_X$ is exactly $\cV_X$.
\end{defi}

\subsubsection{The Weyl group of $\bfX$ and its root system}

The following theorem is a fundamental result of Knop. 

\begin{theorem}[{\cite[Theorem 7.4]{Kn94}}]
    There exists a finite reflection group $W_X \subset \GL(\fa_X)$ such that $\cV_X$ is a fundamental domain for the action of $W_X$ on $\fa_X$. 
\end{theorem}
For every $\gamma\in\Delta_X$, we denote by $s_\gamma\in W_X$ the reflection corresponding to the wall of $\cV_X$ defined by $\gamma$. The group $W_X$ is naturally a subgroup of $W$ thanks to the following construction. For every $\gamma \in \Delta_X$, we define 
\begin{equation}
    \label{eq:n_defi}
    n(s_\gamma)=\left\{ \begin{array}{ll}
        s_\gamma, & \gamma \text{ of type } T; \\
        s_{\alpha}s_{\beta}, & \gamma=\alpha+\beta \text{ of type } G.
    \end{array} \right.
\end{equation}
Note that $s_\alpha$ and $s_\beta$ commute because of strong orthogonality.

\begin{prop}[{\cite[Proposition~9.4]{KS17}}]
    \label{prop:W_existence}
    The map \eqref{eq:n_defi} extends uniquely to an injective group morphism $n : W_X \to W$ such that the maps $\bfA \to \bfA_X$ and $\check{A}_X \to \check{A}$ are $W_X$-equivariant and such that $W_X$ preserves $\Delta_{L(X)}$.
\end{prop}

\begin{prop}[{\cite[Proposition~2.2.1]{SV}}]
    The set 
\begin{equation*}
    \Phi_X=W_X \cdot \Delta_X
\end{equation*}
is a root system with Weyl group $W_X$ and base $\Delta_X$. 
\end{prop}
We denote by $\Phi_X^+$ the set of positive roots, and by $\check{\Phi}_X$, $\check{\Phi}_X^+$ and $\check{\Delta}_X$ the sets of coroots, positive coroots and simple coroots, respectively.

By \cite[Proposition~3.1.6]{SV}, for every $\gamma \in \Delta_X$ we have 
\begin{equation}
    \label{eq:proj_formula}
    \check{\gamma}=\left\{ \begin{array}{ll}
        p(\check{\alpha}) & \text{if } \gamma=\alpha \text{ is of type } T; \\
        p(\check{\alpha})=p(\check{\beta}) & \text{if } \gamma=\alpha+\beta \text{ is of type } G. 
    \end{array} \right.
\end{equation}
In particular, $\check{\Phi}_X \subset X_*(\bfA_X)$. In fact, this remains true if we allow spherical roots of type $N$. However, the inclusion $\Phi_X \subset X^*(\bfA_X)$ is equivalent to $\bfX$ having no spherical root of type $N$.

\begin{cor}[{\cite[Proposition~2.2.2]{SV}}]
    \label{cor:root_datum}
    $(X^*(\bfA_X),\Phi_X,X_*(\bfA_X),\check{\Phi}_X)$ is a root datum.
\end{cor}

We set $\rho_X=1/2 \sum_{\gamma \in \Phi_X^+} \gamma$ and $\check{\rho}_X=1/2 \sum_{\gamma \in \Phi_X^+} \check{\gamma}$.

\subsubsection{Colors and the color cone}
\label{subsubsec:colors}

\begin{defi}[{\cite[\S2,3]{Kn91}}]
    A color $\bfD$ of $\bfX$ is a $\bfB_{\bar{F}}$-stable but not $\bfG_{\bar{F}}$-stable prime divisor of $\bfX_{\bar{F}}$.
\end{defi}

Each color $\bfD$ defines a valuation which, by restriction to $F(\bfX)^{(\bfB)}$, induces, via the short exact sequence \eqref{eq:ses}, an element $\theta_{\bfD} \in \Lambda_X \subset \fa_X$.

\begin{defi}
    The cone in $\fa_X$ generated by the $\theta_{\bfD}$ is the \emph{color cone} of $\bfX$. We denote it by $\cC_{X}$.
\end{defi}

Since $\bfG$ and $\bfA_X$ are split, the lattices and ambient root datum are unchanged under algebraic extensions of $F$. Moreover, the valuation cone is a geometric invariant. Consequently, $\cV_X$, $\Sigma_X$, $\Delta_X$, $W_X$, $\Phi_X$, $\check{\Phi}_X$ and $\cC_X$ all depend only on the geometric spherical variety $\bfX_{\bar{F}}$.

\begin{lem}
    \label{lem:cone_inclusion}
    The cone $\cC_X$ is rational polyhedral and strictly convex. Moreover, we have 
    \begin{equation*}
        \mathrm{Cone}(\check{\Phi}_X^+) \subset \mathrm{Cone}(p(\check{\Phi}^+)) \subset \cC_X.
    \end{equation*}
\end{lem}

\begin{proof}
    Since the set of colors is finite and their associated valuations belong to $\Lambda_X$, the cone $\cC_X$ is rational polyhedral. Its strict convexity follows from \cite[\S 6]{Kn91} as $\bfX$ is quasi-affine (see also \cite[\S 7.2]{Sak13}). We have $\mathrm{Cone}(\check{\Phi}_X^+)=\mathrm{Cone}(\check{\Delta}_X)$, so the first inclusion follows from \eqref{eq:proj_formula}. Finally, applying \cite[Proposition~2.3]{Kn14} to $\bfX_{\bar{F}}$, we see that $p(\check{\alpha})$ is a nonnegative linear combination of color valuations for every $\alpha \in \Delta$. Since $\mathrm{Cone}(p(\check{\Phi}^+))=\mathrm{Cone}(p(\check{\Delta}))$, hence the second inclusion.
\end{proof}

\begin{rem}
    \label{eq:intersection_cone}
    We always have 
    \begin{equation*}
        \cV_X \cap \mathrm{Cone}(\check{\Phi}_X^+) = \{0\}, \quad \cV_X + \mathrm{Cone}(\check{\Phi}_X^+) = \fa_X.
    \end{equation*}
    Indeed, $\cV_X$ is the closed negative Weyl chamber for the based root system $(\Phi_X,\Delta_X)$. On the other hand, because $\bfX$ is affine, by \cite[\S 6]{Kn91} we have $\cV_X \cap \cC_X = \{0\}$ (this characterizes affine varieties among quasi-affine ones).
\end{rem}

An observation which will play an important role for us is that the cones in Lemma~\ref{lem:cone_inclusion} are equal in the symmetric case.

\begin{lem}
    \label{lem:symmetric_cone}
    If $\bfX$ is a symmetric variety, we have 
    \begin{equation*}
        \mathrm{Cone}(\check{\Phi}_X^+) = \mathrm{Cone}(p(\check{\Phi}^+)) = \cC_X.
    \end{equation*}
\end{lem}

\begin{proof}
    By \cite[Proposition~B.7]{Les24}, we have $\{\theta_\bfD \; | \; \bfD \text{ color}\}=\check{\Delta}_X^n$. In \cite[\S 3.1.1]{Les24}, $\check{\Delta}_X^n$ is defined to be the set of simple $n$-spherical coroots of $\bfX$, while our $\check{\Delta}_X$ is denoted by $\check{\Delta}_X^{sv}$. These two sets differ by positive scaling, hence they generate the same cone. This proves that $\mathrm{Cone}(\check{\Phi}_X^+) = \cC_X$, and the remaining equalities follow from Lemma~\ref{lem:cone_inclusion}.
\end{proof}

\subsubsection{The Whittaker case}
\label{subsubsec:Whittaker}

Apart from the case of spherical varieties $\bfX$, which we will refer to as the \emph{variety case} in the paper, we will also work with certain Whittaker inductions which we call the \emph{Whittaker case}.

\begin{defi}
    Let $\psi$ be a nontrivial smooth additive character of $F$. We call Whittaker induction the datum of $(\bfX,\cL_\Psi)$ where:
    \begin{itemize}
        \item $\bfX$ is a quasi-affine spherical variety of the form $\bfX=\bfX^L \times^{\bfP} \bfG$, where $\bfP=\bfL \bfU$ is a proper anti-standard parabolic subgroup of $\bfG$, and $\bfX^L$ a spherical variety of $\bfL$, on which $\bfP$ acts via its Levi quotient;
        \item $\cL_\Psi$ is the complex line bundle over $X$ defined by an $\bfL$-equivariant morphism $\ell : \bfX^L \to \Hom(\textbf{U},\bG_a)$, i.e., if we take $x_0^L \in (X^L)^\circ$ with stabilizer $\bfM \subset \bfL$, the smooth sections of $\cL_\Psi$ over the $G$-orbit of $x_0^L$ can be identified with the $f \in C^\infty(G)$ such that 
        \begin{equation*}
            f(umg)=\psi(\ell(x_0^L)(u))f(g), \quad u \in U, \quad m \in M, \quad g \in G.
        \end{equation*}
        
        Let $x_0=[x_0^L,1] \in X^\circ$. Its stabilizer is $\bfH:=\bfU \bfM$. We set $\Psi(um)=\psi(\ell(x_0^L)(u))$.
    \end{itemize}
\end{defi}
We will always \textbf{assume} that $\bfX^L$ is affine, homogeneous, \textbf{wavefront}, with no spherical roots of type $N$. We will always \textbf{assume} that $\ell$ is generic: this means that $\ell(x_0^L)$ belongs to the open $\bfL$-orbit in $\Hom(\textbf{U},\bG_a)$. To harmonize notations, we will let $\Psi$ be the trivial character of $H$ in the variety case, and $\cL_\Psi$ be the trivial line bundle. 

We have $\bfA_X=\bfA_{X^L}$. We define all the objects $\check{A}_X$, $\Lambda_X$, $\fa_X$, $\check{\fa}_X$, $\iota : \check{A}_X \to \check{A}$ (still assumed to be injective), $p : \fa \to \fa_X$, $\bfP(X)$, $\bfL(X)$ and $\cC_X$ with respect to $\bfX$.

However, the definitions of the Weyl group of $(\bfX,\cL_\Psi)$ and its root system require modifications. Let $\bfX_0$ be the total space of the $\bG_a$-torsor defined by $\ell$, i.e. $\bfX_0=\bfM \bfU_0 \backslash \bfG$ where $\bfU_0=\ker \ell(x_0^L)$. Let $y_0$ be a lift of $x_0$ in $\bfX_0$ with stabilizer $\bfH_0= \bfM \bfU_0$. We have $\bfH / \bfH_0 \simeq \bG_a$ which gives rise to a $\bfG$-equivariant $\bG_a$-torsor 
\begin{equation*}
    \pi : \bfX_0 \to \bfX.
\end{equation*}
The variety $\bfX_0$ is not spherical in general, but in \cite{Kn94} Knop has associated to any irreducible $\bfG$-variety a \emph{little} Weyl group. We denote by $W_X$ the little Weyl group of $\bfX_0$. Moreover, we set 
\begin{equation*}
    \Delta_X = \Delta_{X^L} \cup (\Delta \setminus \Delta_L).
\end{equation*}
The next proposition is where we need the assumption that $\bfX^L$ is wavefront.

\begin{prop}[{\cite[Proposition~2.6.2]{SV}}] 
    \label{prop:whitt_root}
    The set $\Phi_X=W_X \cdot \Delta_X$ is a root system with Weyl group $W_X$ and base $\Delta_X$. Moreover, $\Phi_X \subset X^*(\bfA_X)$.
\end{prop}

The roots in $\Delta_{X^L} \subset \Delta_X$ retain their type $T$ or $G$ according to \eqref{eq:n_defi} for the spherical variety $\bfX^L$. The roots $\gamma \in \Delta \setminus \Delta_L$ are said to be of type $(U,\psi)$. We can simply extend the definition of the map $n$ of \eqref{eq:n_defi} by setting $n(s_\gamma)=s_\gamma$. However, it is not obvious that it extends to a morphism as in Proposition~\ref{prop:W_existence}. To explain this, we need to dive a little in the mechanism of \cite{KS17}.

With respect to $\bfG$, \cite{KS17} considers \emph{weak spherical data} $\cS=(\Xi,\Sigma,S^p)$ where 
\begin{equation*}
    \Xi \subset X^*(\bfA), \quad \Sigma \subset \Xi, \quad S^p \subset \Delta,
\end{equation*}
satisfying the axioms of \cite[Definition~5.1]{KS17}. To such $\cS$, \cite[Theorem~7.1]{KS17} associates a Weyl group $W_\cS$ generated by reflections $s_\gamma$ for $\gamma \in \Sigma$. Moreover, a map $n$ on these reflections is defined by setting $n(s_\gamma)=s_\gamma$ or $n(s_\gamma)=s_\alpha s_\beta$ depending on whether $\gamma \in \Phi$ or $\gamma=\alpha + \beta$ exactly as in \eqref{eq:n_defi}. The content of \cite[Proposition~9.4]{KS17} is that it extends uniquely to a group morphism $W_\cS \to W$ satisfying the analogues of the conditions listed in Proposition~\ref{prop:W_existence}. 

\cite[Proposition~5.4]{KS17} tells us that $\bfX_0$ gives rise to a weak spherical datum $(\Xi(\bfX_0),\Sigma(\bfX_0),S^p(\bfX_0))$. The Weyl group associated to this datum is precisely $W_X$. On the other hand, the map $n$ defined in \eqref{eq:n_defi} is associated to the triple $(X^*(\bfA_X),\Delta_X,\Delta_{L(X)})$. To invoke \cite[Proposition~9.4]{KS17}, we need the following lemma.

\begin{lem}
    \label{lem:KS_check}
    The weak spherical datum of $\bfX_0$ is $(\Xi(\bfX_0),\Sigma(\bfX_0),S^p(\bfX_0))=(X^*(\bfA_X),\Delta_X,\Delta_{L(X)})$.
\end{lem}

\begin{proof}
    By \cite[proof of Proposition~2.6.2]{SV}, we have $\Sigma(\bfX_0)=\Delta_X \subset X^*(\bfA_X)$. Moreover, since $\bfP$ is anti-standard, we have $\bfH_0 \cap \bfB=\bfH \cap \bfB$. Thus $\pi$ restricts to an isomorphism $y_0 \bfB \simeq x_0 \bfB$ providing a $\bfB$-equivariant trivialization $\pi^{-1}(\bfX^\circ) \simeq \bG_a \times \bfX^\circ$, where $\bfB$ acts trivially on $\bG_a$. Therefore, the lattices of rational $\bfB$-eigencharacters of $\bfX_0$ and $\bfX$ coincide. By \eqref{eq:ses}, the latter is $X^*(\bfA_X)$. \cite[(5.3)]{KS17} now implies that $\Xi(\bfX_0)=X^*(\bfA_X)$.
    
    We focus on the last equality. If $\bfY$ is an irreducible $\bfG$-variety, the definition of \cite[Equation~(5.3)]{KS17} is 
    \begin{equation*}
        S^p(\bfY):=\left\{ \alpha \in \Delta \; | \; x \textbf{P}_\alpha=x \textbf{B} \; \text{ for } x \text{ in a dense subset of } \bfY \right\},
    \end{equation*}
    By the definition of $\bfP(X)$ we have $S^p(\bfX)=\Delta_{L(X)}$.

    Let $\alpha \in S^p(\bfX_0)$. We have a dense subset $\Omega \subset \bfX_0$ such that $y \bfP_\alpha=y\bfB$ for $y \in \Omega$. Since $\pi$ is surjective and $\bfG$-equivariant, $\pi(\Omega)$ is dense in $\bfX$ and $\pi(y) \bfP_\alpha=\pi(y)\bfB$ so that $\alpha \in S^p(\bfX)$.

    Let $\alpha \in \Delta_{L(X)}$. Since $\bfH_0$ is the kernel of a group morphism $\bfH \to \bG_a$ and since $[\bfL(X),\bfL(X)] \subset \bfH$, by semisimplicity we have $[\bfL(X),\bfL(X)] \subset \bfH_0$. Therefore, $[\bfM_\alpha,\bfM_\alpha] \subset \bfH_0$. So $\bfP_\alpha=\bfM_\alpha \bfB \subset \bfH_0 \bfB$ which implies that $y_0 \bfP_\alpha = y_0 \bfB$. Since $\bfX^\circ=x_0 \bfB$, we have $\pi^{-1}(\bfX^\circ)=\bG_a \cdot y_0 \bfB$, and because the actions of $\bG_a$ and $\bfG$ commute, for every $y \in \pi^{-1}(\bfX^\circ)$ we have $y \bfP_\alpha = y \bfB$. Since $\pi^{-1}(\bfX^\circ)$ is dense in $\bfX_0$, we have $\alpha \in S^p(\bfX_0)$. This finishes the proof of the lemma.
\end{proof}

Thanks to Lemma~\ref{lem:KS_check}, Proposition~\ref{prop:W_existence} holds for $(\bfX,\cL_\Psi)$. By equivariance of $p$, formula \eqref{eq:proj_formula} remains valid, with the same formula for roots of type $(U,\psi)$ as for roots of type $T$. In particular, Corollary~\ref{cor:root_datum} and Lemma~\ref{lem:cone_inclusion} remain valid. We define $\Lambda_X[\leq C]$, $\Lambda_X^-$, $\rho_X$ and $\check{\rho}_X$ with respect to the root system $(\Delta_X,\Phi_X)$ of Proposition~\ref{prop:whitt_root}.

\subsection{The dual group of a spherical variety}
\label{subsec:dual_group}

For the rest of \S\ref{sec:preliminaries}, we take $(\bfX,\cL_\Psi)$ as in \S\ref{subsec:spheri}. 

\subsubsection{Definition of the dual group}
\label{subsubsec:dual_group}

\begin{defi}
    Let $\check{G}_X$ be the connected complex reductive group with root datum \\ $(X_*(\bfA_X),\check{\Phi}_X,X^*(\bfA_X),\Phi_X)$, dual to the one of Corollary~\ref{cor:root_datum}.
\end{defi}

Using the based root datum $(X_*(\bfA_X),\check{\Delta}_X,X^*(\bfA_X),\Delta_X)$, we obtain a Borel pair $(\check{A}_X,\check{B}_X)$ in $\check{G}_X$. We denote by $\check{B}_X^-$ the Borel opposite to $\check{B}_X$ with respect to $\check{A}_X$. In particular, $W_X$ identifies with the Weyl group of $\check{G}_X$. Let $\check{\fg}_X$ be the complex Lie algebra of $\check{G}_X$. We also have $\check{\fn}_X$ and $\check{\fn}_X^-$.

We now relate $\check{G}_X$ to $\check{G}$. The following theorem is proved under certain conditions in \cite[\S 3]{SV}, building on \cite{GN}, and unconditionally in \cite{KS17}. We denote by $\check{L}(X)$ the standard Levi subgroup of $\check{G}$ dual to $\bfL(X)$.

\begin{theorem}[{\cite[Theorem 9.7, Proposition~9.10 and Remark~7.8]{KS17}}]
    \label{thm:dual_group}
    There exists a morphism 
    \begin{equation*}
        \iota : \check{G}_X \times \SL_2(\cc) \to \check{G},
    \end{equation*}
    such that its restriction to $\check{A}_X$ is $ \iota : \check{A}_X \to \check{A}$, $\iota|_{\check{G}_X}$ is injective, and  
    \begin{equation*}
        \iota : \SL_2(\cc) \to \check{L}(X)
    \end{equation*} 
    is a principal morphism.
\end{theorem}
In general, $\iota_{| \check{G}_X}$ has finite kernel contained in $\check{A}_X$. But because of our assumption that $\check{A}_X \hookrightarrow \check{A}$, it is injective. We will simply write again $\iota$ for its restriction to either $\check{G}_X$ or $\SL_2(\cc)$, and $d \iota$ for its differential. We denote by $\{e_\iota,h_\iota,f_\iota\}$ the $\mathfrak{sl}_2$-triple associated to the restriction of $\iota$ to $\SL_2(\cc)$. We follow the normalization of \cite{KS17}, i.e.,
\begin{equation}
    \label{eq:dominant_h}
    h_\iota=2\rho_{L(X)}, \quad \delta_{(X)}=q^{-h_\iota}.
\end{equation}

\begin{rem}
    In \cite[\S 4.2.2]{BZSV}, a definition of the dual group $\check{G}_X$ is given for $(\textbf{X},\cL_\Psi)$ without the wavefront assumption on $\textbf{X}^L$. However, without this assumption, it is not known whether the Weyl group of the resulting group $\check{G}_X$ coincides with Knop's little Weyl group of $\bfX_0$.
\end{rem}

\subsubsection{Compatibility of the dual morphism with root systems}

We want to exhibit further compatibilities of $\iota$ and use them to make the morphism $n : W_X \to W$ more explicit. First, we record that by its construction in \cite{KS17}, $\iota$ satisfies an additional property. For every $\gamma \in \Phi_X$, we define 
\begin{equation}
    \label{eq:gamma_wedge}
    \gamma^\wedge:=\left\{ \check{\beta} \in \check{\Phi} \; \big| \; \mathrm{pr}_{\check{\beta}} \circ (d \iota)|_{(\check{\fg}_X)_{\check{\gamma}}} \neq 0 \right\}.
\end{equation}
Then by \cite[proof of Theorem~7.10~(ii)]{KS17} we have for $\gamma \in \Delta_X$ 
\begin{equation}
    \label{eq:adapted_wedge}
    \gamma^\wedge= \left\{ \begin{array}{ll}
        \{ \check{\alpha} \} & \text{if } \gamma=\alpha \text{ is of type } T \text{ or } (U,\psi), \\
        \{ \check{\alpha},\check{\beta} \} & \text{if } \gamma=\alpha+\beta \text{ is of type } G.
    \end{array} \right.
\end{equation}
The following observation is straightforward.
\begin{lem}
    \label{lem:d_image}
    Let $\gamma \in \Phi_X$. Then 
    \begin{equation}
        \label{eq:d_inclusion}
            d \iota\left((\check{\fg}_X)_{\check{\gamma}} \right) \subset \bigoplus_{\check{\beta} \in \gamma^\wedge} \check{\fg}_{\check{\beta}}.
    \end{equation}
    Moreover, for every $\check{\beta} \in \gamma^\wedge$ we have $\check{\beta}|_{\check{A}_X}=\check{\gamma}$ and $\langle \check{\beta},h_\iota \rangle=0$.
\end{lem}

\begin{proof}
    $d\iota$ is $\check{A}_X$-equivariant so the result follows by looking at the $\check{A}$-weight decomposition, using additionally the fact that the image of $\SL_2(\cc)$ under $\iota$ commutes with that of $\check{G}_X$ by Theorem~\ref{thm:dual_group}.
\end{proof}

In \cite[Theorem~7.3]{KS17}, it is proved that there exists a unique connected reductive subgroup $G_X^\wedge$ of $\check{G}$ containing $\check{A}$ whose set of simple roots is 
\begin{equation}
    \label{eq:simple_wedge}
    \Delta_X^\wedge:=\bigcup_{\gamma \in \Delta_X} \gamma^\wedge.
\end{equation}
By \cite[Theorem~7.7]{KS17}, $\iota|_{\check{G}_X}$ factors through $G_X^\wedge$. Moreover, we have 
\begin{equation}
    \label{eq:cent_torus}
        Z_{G_X^\wedge}(\iota(\check{A}_X))=\check{A}.
\end{equation}
Indeed, Lemma~\ref{lem:d_image} and \eqref{eq:simple_wedge} imply that the restriction of every simple root of $G_X^\wedge$ to $\check{A}_X$ is a simple root in $\check{G}_X$. Consequently, no root of $G_X^\wedge$ restricts trivially to $\check{A}_X$, since every root is a positive or negative integral combination of simple roots. Since the centralizer of a torus in a connected reductive group is connected, this proves \eqref{eq:cent_torus}. 

\eqref{eq:cent_torus} is the main advantage of working with $G_X^\wedge$, as $Z_{\check{G}}(\iota(\check{A}_X))$ can be bigger than $\check{A}$. This is crucial to prove the following compatibility. 

\begin{lem}
    \label{lem:i=n}
    We have $\iota(N_{\check{G}_X}(\check{A}_X)) \subset N_{\check{G}}(\check{A})$, and the induced morphism $W_X \to W$ is exactly $n$.
\end{lem}

\begin{proof}
    Because $W_X$ is generated by simple reflections, \eqref{eq:n_defi} implies that $n$ sends $W_X$ to the Weyl group $W_{G_X^\wedge}$ of $G_X^\wedge$ (taken with respect to the maximal torus $\check{A}$). Let $w \in W_X$ and choose representatives $\dot{w} \in N_{\check{G}_X}(\check{A}_X)$ and $\dot{n} \in N_{G_X^\wedge}(\check{A})$ of $w$ and $n(w)$ respectively. By Proposition~\ref{prop:W_existence}, $\iota(\dot{w})$ and $\dot{n}$ induce the same action on $\iota(\check{A}_X)$. Therefore, $\dot{n}^{-1} \iota(\dot{w}) \in  Z_{G_X^\wedge}(\iota(\check{A}_X))=\check{A}$, i.e. $\iota(\dot{w}) \in \dot{n} \check{A}$. This proves both claims.
\end{proof}

We now want to compute $\gamma^\wedge$ for arbitrary roots $\gamma \in \Phi_X$. Given that $\Phi_X=W_X \Delta_X$, we need to understand the behavior of $\gamma \mapsto \gamma^\wedge$ under Weyl translation.

\begin{lem}
    \label{lem:gamma^wedge}
    For every $\gamma \in \Phi_X$ and $w \in W_X$ we have
    \begin{equation}
        \label{eq:wedge_equi}
        (w \gamma)^\wedge=n(w) \gamma^\wedge.
    \end{equation}
\end{lem}

\begin{proof}
    Let $\dot{w} \in N_{\check{G}_X}(\check{A}_X)$ be a representative of $w$. By Lemma~\ref{lem:i=n}, $\iota(\dot{w})$ is a representative of $n(w)$. Moreover, 
    \begin{equation*}
        d \iota ((\check{\fg}_X)_{w\check{\gamma}})=\mathrm{Ad}(\iota(\dot{w})) d \iota((\check{\fg}_X)_{\check{\gamma}}).
    \end{equation*}
    By the same argument, for every $\check{\beta} \in \check{\Phi}$ we have $\mathrm{Ad}(\iota(\dot{w})) \check{\fg}_{\check{\beta}}=\check{\fg}_{n(w) \check{\beta}}$. So the lemma follows from the definition of $\gamma^\wedge$ in \eqref{eq:gamma_wedge}. 
\end{proof}

\begin{cor}
    \label{cor:wedge}
    Let $\gamma \in \Phi_X$. Then $\gamma^\wedge$ contains one or two coroots, and in the latter case they are superstrongly orthogonal. If $\gamma \in \Phi^+_X$, then $\gamma^\wedge \subset \check{\Phi}^+$. Moreover 
    \begin{equation}
        \label{eq:n_unfold}
        n(s_\gamma)=\prod_{\check{\beta} \in \gamma^\wedge} s_\beta.
    \end{equation}
\end{cor}

\begin{proof}
    The assertions on cardinality, orthogonality and the formula for $n$ in \eqref{eq:n_unfold} all follow from Lemma~\ref{lem:gamma^wedge} because we know that they hold for simple positive roots by \eqref{eq:n_defi} and \eqref{eq:adapted_wedge}. For positivity, if $\gamma \in \Phi_X^+$ we know that every element $\check{\beta}$ in $\gamma^\wedge$ is a root of $G_X^\wedge$ because $\iota(\check{G}_X) \subset G_X^\wedge$. By Lemma~\ref{lem:d_image}, it restricts to the positive root $\check{\gamma}$. But by \eqref{eq:simple_wedge} simple roots of $G_X^\wedge$ restrict to simple roots of $\check{G}_X$, so $\check{\beta}$ has to be positive in $G_X^\wedge$, hence in $\check{G}$.
\end{proof}

We finally deduce that $\iota$ is compatible with our choices of Borel subgroups.

\begin{cor}
    \label{cor:Borel_inclusion}
    We have 
    \begin{equation*}
        \iota(\check{B}_X) \subset \check{B}, \quad \iota(\check{B}_X^-) \subset \check{B}^-.
    \end{equation*}
\end{cor}

\begin{proof}
    By Corollary~\ref{cor:wedge}, for every $\gamma \in \Phi_X^+$ we have $\gamma^\wedge \subset \check{\Phi}^+$. By Lemma~\ref{lem:d_image}, this implies that $d \iota(\check{\fn}_X) \subset \check{\fn}$. Since $\iota(\check{A}_X) \subset \check{A}$, the result follows by exponentiating.
\end{proof}

\subsection{The dual Hamiltonian variety of $(\textbf{X},\cL_\Psi)$}
\label{subsec:dual_var}

Following \cite[\S 3.2]{BZSV}, one can associate to $(\bfX,\cL_\Psi)$  the $\bfG$-Hamiltonian variety $\bfM_X=T^* \bfX$ (or its twisted version in the Whittaker case). When $M_X$ is \emph{hyperspherical} in the sense of \cite[\S 3.5.1]{BZSV}, \cite[\S 4]{BZSV} conjecturally associates to it a dual $\check{G}$-Hamiltonian variety $\check{M}_X$, which is the Whittaker induction of a conjecturally symplectic representation $S_X$ of $\check{G}_X$. $\check{M}_X$ can also be unfolded as an ordinary induction of a larger representation $V_X$ of $\check{G}_X$.

In \S\ref{subsec:dual_var}, we briefly recall these constructions. For the purposes of this paper, we will take the latter description as our definition of $\check{M}_X$, using a representation $V_X$ constructed from the combinatorial data of \cite{Sak13}, rather than from its description in \cite{BZSV}. In particular, we do not require $M_X$ to be hyperspherical. 

\subsubsection{$\check{M}_X$ as a Whittaker induction}

We denote by $S_X$ the conjecturally symplectic graded representation of $\check{G}_X \times W_F$ (see \cite[Conjectures~4.3.16 and 4.8.8]{BZSV}). Assuming that it is symplectic, let $\omega_{S_X}$ be its symplectic form and $\mu_{S_X} : S_X \to \check{\fg}_X^*$ be its moment map, so that $\langle \mu_{S_X}(v),Y \rangle=\omega_{S_X}(Y \cdot v,v)/2$ for $v \in S_X$ and $Y \in \check{\fg}_X$. By taking the dual of the derivative of $\iota : \check{G}_X \to \check{G}$, we obtain a map $(d \iota)^* : \check{\fg}^* \to \check{\fg}_X^*$.

\begin{defi}[{\cite[(3.19)]{BZSV}}]
    The dual Hamiltonian variety $\check{M}_X$ is the Whittaker induction of $S_X$ along $\iota$. It is the graded $\check{G}$-Hamiltonian variety with commuting $W_F$-action whose underlying variety is given by
    \begin{equation}
        \label{eq:M_X^vee_defi}
        \check{M}_X \simeq \left(S_X \times_{(\check{\fg}_X)^*} (\check{\fg}^{*})^{e_\iota}\right) \times^{\check{G}_X} \check{G},
\end{equation}
the fiber product being taken with respect to $\mu_{S_X}$ and $(d \iota)^*$. We denote its moment map by $\mu : \check{M}_X \to \check{\fg}^*$.
\end{defi}

\begin{rem}
    Throughout this paper, we \textbf{assume} that the action of $W_F$ on $S_X$ is unramified, i.e. factors through $W_F / I_F \simeq \Fr^{\zz}$, and bounded. In practice, it will be a sum of sign characters (see Definition~\ref{defi:dual_reps}).
\end{rem}

\subsubsection{Unfolding $\check{M}_X$}
\label{subsubsec:unfolding}

Choose a symmetric nondegenerate $\check{G}$-invariant pairing on $\check{\fg}$ which restricts to a nondegenerate pairing in $\check{\fa}_X$. It identifies $\check{\fg}$ with $\check{\fg}^*$. Let $(\check{\fg}_X)^\perp$ be the orthogonal complement of $d\iota(\check{\fg}_X)$ in $\check{\fg}$. It is stable under both commuting $\check{G}_X$ and $\SL_2(\cc)$ actions, and we set 
\begin{equation}
    \label{eq:N_X}
    N_X:=(\check{\fg}_X^\perp)^{e_\iota}.
\end{equation}
We equip $N_X$ with the following grading: each $m$-weight space in $N_X$ for the action of $\mathrm{ad}(h_\iota)$ is placed in degree $m+2$. We equip $N_X$ with the trivial $W_F$ action.

\begin{rem}
    \label{rem:compute_N_X}
    More concretely, $N_X$ can be computed as follows. The orthogonal complement $\check{\fg}_X^\perp$ admits a decomposition as a $\check{G}_X \times \SL_2(\cc)$-representation 
    \begin{equation*}
        \check{\fg}_X^\perp=\bigoplus_{d \geq 0} M_d \boxtimes \Sym^d \cc^2,
    \end{equation*}
    where $M_d$ is a multiplicity space (a representation of $\check{G}_X$) and $\cc^2$ is the standard representation of $\SL_2(\cc)$. Taking the kernel of $\mathrm{ad}(e_\iota)$ amounts to retaining the highest-weight line in each $\Sym^d \cc^2$. Taking into account the shift of grading, we get 
    \begin{equation*}
        N_X=\bigoplus_{d \geq 0} M_d[d+2].
    \end{equation*}
\end{rem}

\begin{defi}
    \label{defi:V_X}
    The graded $\check{G}_X \times W_F$-representation $V_X$ is 
    \begin{equation*}
        V_X:=S_X[1] \oplus N_X,
    \end{equation*}
    where $S_X$ is placed in degree $1$.
\end{defi}

According to \cite[\S 4.5]{BZSV}, there is an identification as graded $\check{G} \times W_F $-varieties 
\begin{equation}
    \label{eq:M_X^vee}
    \check{M}_X \simeq V_X \times^{\check{G}_X} \check{G}.
\end{equation}
It depends on a choice of a $\check{G}_X \times \SL_2(\cc)$-equivariant splitting $j : (\check{\fg}_X)^* \to (\check{\fg})^*$ of $(d \iota)^*$ induced by the orthogonal decomposition $\check{\fg}=d \iota (\check{\fg}_X) \oplus \check{\fg}_X^\perp$. \eqref{eq:M_X^vee} follows from the isomorphism
\begin{equation}
    \label{eq:explicit_iso}
    (v,n) \in S_X \oplus N_X \mapsto (v,j(\mu_{S_X}(v))+n) \in S_X \times_{\check{\fg}_X^*} (\check{\fg}^*)^{e_\iota}.
\end{equation}
Following \cite[(2.13)]{BZSV}, we will act on the left on $\check{M}_X$ (but the grading is not changed). This means that if we write elements in $V_X \times^{\check{G}_X} \check{G}$ as $[v,g]$, we have
\begin{equation}
    \label{eq:explicit_action}
    (x,\gamma,z) \cdot [v,g]=[(\gamma,z) \cdot v,z^{h_\iota} gx^{-1}], \quad (x,\gamma,z) \in \check{G} \times W_F  \times \bG_{m}.
\end{equation}
$V_X$ embeds in $\check{M}_X$ via $v \mapsto [v,1]$. We still denote by $\mu$ the restriction of the moment map to $V_X$. 

\begin{lem}
    \label{lem:moment_map}
    For $v+n \in S_X \oplus N_X=V_X$, we have 
     \begin{equation*}
        \mu(v+n)=f_\iota+j(\mu_{S_X}(v))+n \in \check{\fg}^*.
    \end{equation*}
    This is a $\check{G}_X \times W_F$-equivariant map. Moreover, for $v \in V_X$, $g \in \check{G}$ and $z \in \bG_m$ we have 
    \begin{equation}
        \label{eq:mu_description}
        \mu([v,g])=\mathrm{Ad}(g^{-1})\mu(v), \quad \text{and} \quad \mu(z \cdot v)=z^2 \Ad(z^{h_\iota})\mu(v).
    \end{equation}
\end{lem}

\begin{proof}
    This follows from \cite[\S 3.4.8]{BZSV} and \eqref{eq:explicit_action}.
\end{proof}

\begin{rem}
    \label{rem:dual_sense}
    For any symplectic representation $S_X$ of $\check{G}_X \times W_F $, we may define the graded $\check{G} \times W_F$-variety $\check{M}_X$ using the unfolded expression \eqref{eq:M_X^vee} and the moment map from Lemma~\ref{lem:moment_map}. From now on, we define $\check{M}_X$ in this way without requiring that $S_X$ is the representation conjecturally prescribed in \cite{BZSV}.
\end{rem}

\section{Relevance of unramified Arthur parameters}
\label{sec:relevance}

In \S\ref{sec:relevance}, we assume that $(\bfX,\cL_\Psi)$ has a dual variety $\check{M}_X$ in the sense of Remark~\ref{rem:dual_sense}, i.e. $\check{M}_X := V_X \times^{\check{G}_X} \check{G}$ with $V_X=S_X[1] \oplus N_X$, $S_X$ symplectic and $N_X$ defined in \eqref{eq:N_X}. We will define the notion of relevance for unramified Arthur parameters in \S\ref{subsec:defi_rel} using the moment map $\mu$. We will then provide two alternative characterizations. In \S\ref{subsec:linear_relevance}, we will reduce relevance to a linear criterion involving the representation $V_X$. This will allow us to give in \S\ref{subsec:rel_orbits} an alternative characterization in terms of the geometry of attracting loci of one-parameter subgroups.

\subsection{Relevance and the moment map}
\label{subsec:defi_rel}

\subsubsection{Relevance as the existence of fixed points}

The relevance condition is motivated by \cite[Conjecture~14.3.5]{BZSV}, but we use the terminology from \cite{GGP2}. We first borrow a notion from \cite[\S 14]{BZSV}.

\begin{defi}
    Let $\psi$ be an unramified Arthur parameter for $G$. Its extended parameter is
    \begin{equation}
        \label{eq:extended_defi}
        \psi_E : \gamma \in W_F \mapsto \left( \psi\left( \gamma, \begin{pmatrix}
            \Val{\gamma}^{1/2} & \\ & \Val{\gamma}^{-1/2}
        \end{pmatrix}\right) ,\gamma, \Val{\gamma}^{1/2} \right) \in \check{G} \times W_F  \times \bG_{m}.
    \end{equation}
\end{defi}

Given $\psi$, we can consider the slice $\check{M}_{\mathrm{slice}} \subset \check{M}_X$ which is the subvariety
\begin{equation*}
    \check{M}_{\mathrm{slice}}=\mu^{-1}(f_\psi+\check{\fg}^{e_\psi}).
\end{equation*}
By \cite[Remark~14.3.4]{BZSV}, it is stable under the action of $W_F$ through $\psi_E$ (this can also be seen through \eqref{eq:mu_description}). We denote by $(\check{M}_{\mathrm{slice}})^{\psi_E}$ the set of fixed points for this action. 

\begin{defi}
    \label{defi:relevance}
    We say that an unramified Arthur parameter $\psi$ for $G$ is \emph{relevant} if
    \begin{equation}
        \label{eq:fixed_point}
        \left(\check{M}_{\mathrm{slice}}\right)^{\psi_E} \neq \emptyset.
    \end{equation}
    This condition only depends on the conjugacy class of $\psi$.
\end{defi}

\begin{rem}
    We warn the reader that \cite[(14.14)]{BZSV} replaces $\Val{\cdot}$ in the definition of $\psi_E$ by the cyclotomic character $\varpi$ which satisfies $\varpi(\mathrm{Fr})=q$ by \cite[(2.2)]{BZSV}, while we have $\Val{\mathrm{Fr}}=q^{-1}$. This doesn't affect the relevance condition. Also note that \cite[\S 14]{BZSV} defines $\psi_E$ only in the setting of "split forms" where there is no Galois action. For our purposes it is useful to allow one.
\end{rem}

Because we are working with unramified parameters, relevance can be tested by computing only the points fixed by $\psi_E(\Fr)$.

\begin{lem}
    \label{lem:unramified_relevance}
    An unramified Arthur parameter $\psi$ for $G$ is relevant if and only if
    \begin{equation}
    \mu^{-1}(f_\psi)^{\psi_E(\mathrm{Fr})} \neq \emptyset.
\end{equation}
\end{lem}

\begin{proof}
    By the argument just above \cite[Conjecture~14.3.5]{BZSV}, using the boundedness of $\psi_{|W_F}$ and of the action of $W_F$ on $\check{M}_X$, we have $\check{M}_{\mathrm{slice}}^{\psi_E}=\mu^{-1}(f_\psi)^{\psi_E}$. Since the actions of both $\psi$ and $W_F$ on $\check{M}_X$ are unramified, the existence of fixed points can be tested on $\psi_E(\Fr)$.
\end{proof}

\subsubsection{Open orbits for $\fsl_2$-triples}

To rephrase relevance, we need to recall a well-known result on the action of centralizers of semisimple elements arising from $\fsl_2$-triples. To do this, we temporarily deviate from our notation and let $H$ be a complex reductive group with Lie algebra $\fh$.

\begin{lem}
    \label{lem:sl_2}
    Let $\{e,h,f\}$ be an $\fsl_2$-triple in $\fh$. Then $Z_H(h)^\circ$ has a unique open orbit in $\fh[h=-2]$ which we denote by $\fh[h=-2]^\circ$. We have 
    \begin{equation*}
        \fh[h=-2]^\circ=\mathrm{Ad}(Z_H(h)^\circ) \cdot f.
    \end{equation*}
    Moreover, for $Y \in \fh[h=-2]$, the following assertions are equivalent.
    \begin{enumerate}
        \item $Y \in \fh[h=-2]^\circ$.
        \item For every integer $k \geq 0$, the map 
        \begin{equation}
            \label{eq:derivative_iso}
            \mathrm{ad}(Y)^k : \fh[h=k] \longrightarrow \fh[h=-k],
        \end{equation}
        is an isomorphism.
        \item The map 
        \begin{equation*}
            \mathrm{ad}(Y) : \fh[h=0] \longrightarrow \fh[h=-2],
        \end{equation*}
        is surjective.
    \end{enumerate}
\end{lem}

\begin{proof}
    We first note that 2. always holds for $Y=f$. Indeed, we can consider $\fh$ as an $\fsl_2$-module and decompose it as a direct sum of $\Sym^j \cc^2$. On each irreducible summand, the $h$-weights are $j,j-2, \hdots,-j$, each with multiplicity one, and $f$ acts by lowering the weight, except on the $-j$-space where it is zero. Hence \eqref{eq:derivative_iso} is an isomorphism.

    2. implies 3. since $\mathrm{ad}(Y)^2 : \fh[h=2] \longrightarrow \fh[h=-2]$ factors through $\fh[h=0] \longrightarrow \fh[h=-2]$. Moreover, note that $\fh[h=0]$ is the Lie algebra of $Z_H(h)^\circ$. Hence, 3. is equivalent to the surjectivity of the differential at the identity of the orbit map $g \in Z_H(h)^\circ \mapsto \mathrm{Ad}(g)Y \in \fh[h=-2]$, which is itself equivalent to $\mathrm{Ad}(Z_H(h)^\circ )Y$ being open. Since $\fh[h=-2]$ is an irreducible variety, this open orbit is unique. Hence $\fh[h=-2]^\circ$ exists, is equal to $\mathrm{Ad}(Z_H(h)^\circ)f$, and 3. implies 1.

    2. is invariant under the adjoint action of $Z_H(h)^\circ$. Since 2. holds for $f$, 1. implies 2.
\end{proof}

\subsubsection{Vogan varieties}

We now want to describe the relevance condition through the unfolded description $\check{M}_X \simeq V_X \times^{\check{G}_X} \check{G}$. The key notion for us will be the Vogan variety. We defer the motivation for its appearance until Examples \ref{ex:group_case} and \ref{ex:Whittaker_model} where we discuss the group case and the Whittaker model.

\begin{defi}[{\cite[(4.4)(e)]{Vo93}}]
    \label{def:vogan}
    We set for any $t \in \check{A}$
\begin{equation*}
    \check{\fg}_{t}:=\check{\fg}[t=q]=\left\{ Y \in \check{\fg} \; | \; \mathrm{Ad}(t)Y=q Y \right\}.
\end{equation*}
    According to \cite[Proposition~4.5.(d)]{Vo93}, $Z_{\check{G}}(t)$ acts on $\check{\fg}_{t}$ with a unique open orbit which we denote by $\check{\fg}^{\circ}_{t}$. 
\end{defi}

Let $\psi$ be an unramified Arthur parameter so that we have the $\fsl_2$-triple $\{e_\psi,h_\psi,f_\psi\}$ in $\check{\fg}$. Since $[h_\psi,f_\psi]=-2 f_\psi$, we have $f_\psi \in \check{\fg}_{t_\psi}$. Then we can explicitly describe $\check{\fg}^{\circ}_{t_\psi}$.

\begin{lem}
    \label{lem:f_in_open}
    We have
    \begin{equation*}
        \check{\fg}^{\circ}_{t_\psi}=\Ad(Z_{\check{G}}(t_\psi)^\circ )f_\psi.
    \end{equation*}
\end{lem}

\begin{proof}
    Write $t_\psi=s_\psi q^{-h_\psi/2}$ where $s_\psi \in \check{A}$ unitary. We have $\check{\fg}_{t_\psi}=Z_{\check{\fg}}(s_\psi)[h_\psi=-2]$, and similarly $Z_{\check{G}}(t_\psi)=Z_{\check{G}}(s_\psi) \cap Z_{\check{G}}(h_\psi)$. We can now apply Lemma~\ref{lem:sl_2} to $H:=Z_{\check{G}}(s_\psi)^\circ$ and to the $\fsl_2$-triple $\{e_\psi,h_\psi,f_\psi\}$ (which is centralized by $s_\psi$). Since $\fh[h_\psi=-2]=\check{\fg}_{t_\psi}$ and $Z_H(h_\psi)^\circ=Z_{\check{G}}(t_\psi)^\circ$, we deduce that $\check{\fg}^{\circ}_{t_\psi}=\Ad(Z_{\check{G}}(t_\psi)^\circ )f_\psi$.
\end{proof}

\subsubsection{Unfolding relevance}

\begin{defi}
    Recall that $\delta_{(X)}^{1/2}=q^{-h_\iota/2}$ by \eqref{eq:dominant_h} and that Proposition~\ref{prop:W_existence} implies that it is fixed by $W_X$. The morphism $\iota$ induces the relative Satake parameter map
    \begin{equation*}
        \mathrm{Sat}_X : \left( \delta_{(X)}^{1/2} \check{A}_X \right) / W_X \to \check{A} / W.
    \end{equation*}
\end{defi}

\begin{rem}
    If $t \in \mathrm{Sat}_X^{-1}(t_\psi)$, we will always write $t=\delta_{(X)}^{1/2} s$ with $s \in \check{A}_X$ a representative. We will then choose a representative $t_\psi$ such that $t=t_\psi$.
\end{rem}

We fix an unramified Arthur parameter $\psi$ for $G$. We can now unfold the fixed points in the slice $\check{M}_{\mathrm{slice}}^{\psi_E}$. We start with the set of fixed points on the whole variety $\check{M}_X$. We identify $V_X$ with its image under the closed embedding $v \mapsto [v,1] \in V_X \times^{\check{G}_X} \check{G} \simeq \check{M}_X$. 

\begin{lem}
    \label{lem:fixed_points_linear}
    Let $t \in \mathrm{Sat}_X^{-1}(t_\psi)$. Then 
    \begin{equation}
        \label{eq:fixed_points_compute}
    \check{M}_X^{\psi_E} \cap V_X=V_{X,s},
\end{equation}
where 
\begin{equation}
    \label{eq:V_X,s_X}
    V_{X,s}:=\left\{ v \in V_X \; \big| \; (s,\Fr)\cdot v=q^{1/2} \cdot v \right\}, 
\end{equation} 
with $q^{1/2} \in \bG_m$ acting by grading. Moreover, 
\begin{equation}
    \label{eq:m_inclusion}
    \mu(V_{X,s}) \subset \check{\fg}_t.
\end{equation}
\end{lem}

\begin{proof}
    By \eqref{eq:explicit_action} and \eqref{eq:extended_defi}, for $v \in V_{X}$ we have $\psi_E(\Fr) \cdot[v,1]=[(\Fr,q^{-1/2}) \cdot v,s^{-1}]=[q^{-1/2} \cdot ((s,\Fr)\cdot v),1]$. This proves \eqref{eq:fixed_points_compute}. 

    For \eqref{eq:m_inclusion}, we use Lemma~\ref{lem:moment_map}. By equivariance, we have $\mu((s,\Fr)\cdot v)=\Ad(s)\mu(v)$. By compatibility with the grading, $\mu(q^{1/2} \cdot v)=q \mathrm{Ad}(q^{h_\iota/2})\mu(v)$. Since $t=\delta_{(X)}^{1/2} s$ and $\delta_{(X)}^{1/2}=q^{-h_\iota/2}$ by \eqref{eq:dominant_h}, for $v \in V_{X,s}$ we get $\mu(v) \in \check{\fg}_t$ as desired.
\end{proof}

\begin{rem}
    \label{rem:N_X_compute}
    If $v \in N_X \subset \check{\fg}$, we have $q^{1/2} \cdot v=q \mathrm{Ad}(q^{h_\iota/2})v$. Since $t=\delta_{(X)}^{1/2} s$, this gives $N_X \cap V_{X,s}=N_X[t=q]=(\check{\fg}_X^\perp)^{e_\iota} \cap \check{\fg}_t$. On the other hand, since the grading of $S_X$ is concentrated in degree $1$ we have $S_X \cap V_{X,s}=S_X[(s,\Fr)=q^{1/2}]$.
\end{rem}

We specialize the computation of the fixed points further on the slice $\check{M}_{\mathrm{slice}}$. This leads to the following criterion for relevance.

\begin{prop}
    \label{prop:unram_rel}
    $\psi$ is relevant if and only if there exists $t=\delta_{(X)}^{1/2} s \in \mathrm{Sat}_X^{-1}(t_\psi)$ such that 
    \begin{equation}
        \label{eq:non_empty_intersection}
             \mu \left(V_{X,s}\right) \cap \check{\fg}^{\circ}_{t} \neq \emptyset.
    \end{equation}
\end{prop}

\begin{proof}
    By Lemma~\ref{lem:unramified_relevance} and \eqref{eq:explicit_action}, $\psi$ is relevant if and only if there exists $v \in V_X$ and $g \in \check{G}$ with 
      \begin{equation}
        \label{eq:relevance_explicit}
        [v,g]=[(\Fr,q^{-1/2}) \cdot v,\delta_{(X)}^{1/2} g t_\psi^{-1}], \quad \text{and} \quad \mu([v,g])=f_\psi.
    \end{equation}
    Recall that we assumed that $\iota_{| \check{G}_X}$ was injective, so we suppress it from the notation. Projecting the first equality onto $\check{G}_X \backslash \check{G}$, we obtain $g t_\psi g^{-1} \in \delta_{(X)}^{1/2} \check{G}_X$. Since $\delta_{(X)}^{1/2}$ is semisimple and centralizes $\check{G}_X$ by Theorem~\ref{thm:dual_group}, up to changing the representative $(v,g)$ we may assume that 
    \begin{equation*}
        g t_\psi g^{-1} = \delta_{(X)}^{1/2} s =:t, \quad s \in \check{A}_X,
    \end{equation*}
    so that $t \in \mathrm{Sat}_X^{-1}(t_\psi)$. Conjugate $\psi$ and simultaneously translating $[v,g]$, we may assume that $t_\psi=t$ so that $g \in Z_{\check{G}}(t_\psi)$. Since $g$ now centralizes the image of $\psi_E$, the first equality in \eqref{eq:relevance_explicit} is equivalent to 
    \begin{equation*}
        [v,1] \in \check{M}_X^{\psi_E}, 
    \end{equation*}
    which amounts to $v \in V_{X,s}$ by Lemma~\ref{lem:fixed_points_linear}. Moreover, by Lemma~\ref{lem:moment_map} the second equality in \eqref{eq:relevance_explicit} is equivalent to 
    \begin{equation*}
        \mu(v)=\mathrm{Ad}(g)f_\psi.
    \end{equation*}
    By Lemma~\ref{lem:f_in_open}, the existence of such $g \in Z_{\check{G}}(t_\psi)$ and $v \in V_{X,s}$ is equivalent to $\mu(V_{X,s}) \cap \check{\fg}_t^\circ \neq \emptyset$ since $Z_{\check{G}}(t_\psi)$ has the same open orbit as $Z_{\check{G}}(t_\psi)^\circ$. This concludes the proof.
\end{proof}

\begin{rem}
    \label{rem:psi_sat}
    Combining the proof of Proposition~\ref{prop:unram_rel} with Lemma~\ref{lem:fixed_points_linear}, we see that we have also proved that 
    \begin{equation*}
        t_\psi \in \mathrm{im}(\mathrm{Sat}_X) \iff M_X^{\psi_E} \neq \emptyset.
    \end{equation*}
    Moreover, if $t_\psi \in \mathrm{im}(\mathrm{Sat}_X)$, up to conjugation we have $t_\psi=q^{-h_\iota/2}s$ and therefore $\mathrm{Ad}(t_\psi)f_\iota=q f_\iota$, hence $f_\iota \in \check{\fg}_{t_\psi}$. Since $\check{\fg}_{t_\psi}^\circ$ is dense in this space, by Lemma~\ref{lem:f_in_open} we conclude that we have
    \begin{equation*}
        \mathrm{Ad}(\check{G}) \cdot f_\iota \subseteq \overline{\mathrm{Ad}(\check{G}) \cdot f_\psi}.
    \end{equation*}
\end{rem}

\begin{ex}[The group case]
    \label{ex:group_case}
    Consider $\bfX=\mathrm{diag}(\bfG) \backslash \bfG \times \bfG \simeq \bfG$ as a $\bfG \times \bfG$-variety. Let $c$ be the Chevalley involution of $\check{G}$, which acts by $s \mapsto s^{-1}$ on the maximal torus $\check{A}$. By \cite[\S 7.6.2]{BZSV}, $\check{G}_X = \check{G}$ is embedded in $\check{G} \times \check{G}$ via $g \mapsto (g,c(g))$, and $\iota$ is trivial on $\SL_2(\cc)$. Moreover, $S_X=0$ and $V_X=\check{\fg}$ with the adjoint action of $\check{G}$, the trivial action of $W_F$ and grading concentrated in degree $2$. Therefore, $\check{M}_X=T^* \check{G}$. The relative Satake map is simply $s \in \check{A} \mapsto (s,s^{-1})$. For $(t,t^{-1}) \in \check{A}_X$, we recover the Vogan variety 
    \begin{equation*}
        V_{X,t}=\check{\fg}_t.
    \end{equation*}
    Moreover, $\mu : \check{\fg}_t \to \check{\fg}_t \oplus \check{\fg}_{t^{-1}}$ is the anti-diagonal map $Y \mapsto (Y,-dc(Y))$. The open orbit is $\check{\fg}^\circ_t \oplus \check{\fg}^\circ_{t^{-1}}$, and since $dc$ induces an isomorphism $\check{\fg}^\circ_t \simeq \check{\fg}^\circ_{t^{-1}}$, we conclude that $\psi$ is relevant if and only if $\psi=(\psi_G,\psi_G^\vee)$ for some unramified Arthur parameter $\psi_G$ of $G$ with dual $\psi_G^\vee$. In this case, the open orbit condition is automatic: it is enough for $t_\psi$ to lie in the image of $\mathrm{Sat}_X$.
\end{ex}

\begin{ex}[Whittaker model]
    \label{ex:Whittaker_model}
    Take $(\bfX,\cL_\Psi)$ with $\bfX=\bfN^- \backslash \bfG$ and $\Psi$ a nondegenerate character of $N^-$. By \cite[\S 7.6.4]{BZSV}, $\check{G}_X=\check{G}$, $S_X=N_X=V_X=\{0\}$ so that $\check{M}_X$ is just a point. Moreover, $\mu$ is the zero map. Therefore, $\psi$ is relevant if and only if $0 \in \check{\fg}^\circ_{t_\psi}$ which is equivalent to $\check{\fg}_{t_\psi}=\{0\}$, or in other words to $f_\psi=0$. Here, $\mathrm{Sat}_X$ is the identity and everything boils down to the open orbit requirement.

    Let $J$ be an Iwahori subgroup of $G$. By Kazhdan-Lusztig classification (\cite[Theorem~7.12]{KL87} and \cite[Theorem~2]{Ree02} without the connected center assumption), irreducible representations $\pi$ of $G$ such that $\pi^J \neq 0$ are classified by triples $(t,\cO,\rho)$ where $t \in \check{A}$, $\cO$ is a $Z_{\check{G}}(t)$-orbit in $\check{\fg}_t$, and for $Y \in \cO$, $\rho$ is an irreducible representation of $\pi_0(Z_{\check{G}}(t,Y))$ appearing in a certain cohomology. For $t$ fixed, this describes all the irreducible subquotients of $I_B^G \chi_t$. By \cite[\S 10.1]{Ree94} (\cite[Lemma~7.3]{Sol25} without the connected center assumption), with a suitable normalization of the parametrization the only generic one is associated to $\cO=\check{\fg}_t^\circ$ and $\rho=1$. Our $\pi_t$ corresponds to $(t,\{0\},1)$. 
\end{ex}

\subsection{A linearized criterion for relevance}
\label{subsec:linear_relevance}

We now explain how to reduce the relevance of an unramified Arthur parameter $\psi$ to the computation of the eigenspaces of $s \in \check{A}_X$ on the stabilizers $Z_{\check{\fg}_X}(v)$ of the vectors $v \in V_{X,s}$. We start with a lemma on $N_X$. We denote by $N_X^\perp$ its orthogonal complement in $\check{\fg}$. 

\begin{lem}
    \label{lem:ortho_N}
    For every $Y \in f_\iota + \check{\fg}^{e_\iota}$, we have 
    \begin{equation*}
        Z_{\check{\fg}}(Y) \cap N_X^\perp=Z_{\check{\fg}_X}(Y).
    \end{equation*}
\end{lem}

\begin{proof}
    By invariance of the pairing, we have $(\check{\fg}^{e_\iota})^\perp=[e_\iota,\check{\fg}]$, where we write $[Y,\check{\fg}]$ for the image of $\mathrm{ad}(Y)$. Since $N_X=(\check{\fg}_X^\perp)^{e_\iota}$, this gives $N_X^\perp=\check{\fg}_X + [e_\iota,\check{\fg}]$. In particular, $Z_{\check{\fg}_X}(Y) \subset Z_{\check{\fg}}(Y) \cap N_X^\perp$.

    For the converse, let $Y=f_\iota+Z \in f_\iota + \check{\fg}^{e_\iota}$. Take $\xi \in Z_{\check{\fg}}(Y) \cap N_X^\perp$. We can write $\xi=\xi_X+\eta$, where $\xi_X \in \check{\fg}_X$ and $\eta \in [e_\iota,\check{\fg}]$. We want to prove that $\eta=0$. Since $[\xi,Y]=0$, we have $[\xi_X,Y]=-[\eta,Y]$. But $\check{\fg}_X$ commutes with $e_\iota$ and $f_\iota$ by Theorem~\ref{thm:dual_group}. Therefore, 
    \begin{equation*}
        [e_\iota,[\eta,Y]]=-[e_\iota,[\xi_X,Z]]=[Z,[e_\iota,\xi_X]]-[\xi_X,[e_\iota,Z]]=0.
    \end{equation*}
    So we get $[\eta,Y] \in \check{\fg}^{e_\iota}$. 
    
    Note that $f_\iota \in \check{\fg}[h_\iota=-2]$, and $Z \in \check{\fg}^{e_\iota} \subset \check{\fg}[h_\iota \geq 0]$ (see Remark~\ref{rem:compute_N_X}). Suppose that $\eta \neq 0$. Decompose it according to $h_\iota$-weights and let $k \in \zz$ be the smallest one, with associated projection $\eta_k \neq 0$. Then $[\eta,f_\iota] \in \check{\fg}[h_\iota \geq k-2]$ and $[\eta,Z] \in \check{\fg}[h_\iota \geq k]$. Therefore, the projection of $[\eta,Y]$ on $\check{\fg}[h_\iota=k-2]$ is $[\eta_k,f_\iota]$. Since $\check{\fg}^{e_\iota}$ is stable under the action of $h_\iota$, we still have $[\eta_k,f_\iota] \in \check{\fg}^{e_\iota}$. So
    \begin{equation*}
        [\eta_k,f_\iota] \in [\check{\fg},f_\iota] \cap \check{\fg}^{e_\iota}=\{0\}.
    \end{equation*}
    Indeed, by decomposing the $\mathfrak{sl}_2$-module $\check{\fg}$ as a sum of $\Sym^{d} \cc^2$ (where $\cc^2$ is the standard representation), it is enough to show that $\mathrm{im}(f_\iota) \cap \ker(e_\iota)=\{0\}$ for this representation. But $\ker(e_\iota)$ is the highest $h_\iota$-weight line, while $f_\iota$ acts by lowering the weight. Therefore this intersection is zero.

    We conclude that $\eta_k \in \check{\fg}^{f_\iota}$. Recall that $\eta \in [e_\iota,\check{\fg}]$. Once again, by projecting we see that $\eta_k \in [e_\iota,\check{\fg}]$. It follows that 
    \begin{equation*}
        \eta_k \in [e_\iota,\check{\fg}] \cap \check{\fg}^{f_\iota} =\{0\}.
    \end{equation*}
    This is a contradiction and therefore $\eta=0$. This proves that $\xi=\xi_X \in Z_{\check{\fg}_X}(Y)$.
\end{proof}

We can now reformulate relevance. We fix a $t=\delta_{(X)}^{1/2} s$ with $s \in \check{A}_X$. We start by linearizing the $\mu(V_{X,s}) \cap \check{\fg}_t^\circ \neq \emptyset$ condition from Proposition~\ref{prop:unram_rel}. Consider the map 
\begin{equation}
    \label{eq:F_defi}
    F: (g,v) \in Z_{\check{G}}(t) \times V_{X,s} \mapsto \Ad(g) \mu(v) \in \check{\fg}_t.
\end{equation}

\begin{lem}
    \label{lem:diff_surj}
    $\mu(V_{X,s}) \cap \check{\fg}_t^\circ \neq \emptyset$ if and only if there exists $v \in V_{X,s}$ such that the differential $d_{(1,v)} F$ is surjective.
\end{lem}

\begin{proof}
    The image of $F$ is a union of $Z_{\check{G}}(t)$-orbits in $\check{\fg}_t$. Since $\check{\fg}_t^\circ$ is the unique open orbit, we conclude that $\mu(V_{X,s}) \cap \check{\fg}_t^\circ \neq \emptyset$ if and only if $F$ is dominant. Since $Z_{\check{G}}(t) \times V_{X,s}$ and $\check{\fg}_t$ are smooth, and $\check{\fg}_t$ is irreducible, this is equivalent to the existence of $(g,v) \in Z_{\check{G}}(t) \times V_{X,s}$ such that the differential $d_{(g,v)} F$ is surjective. 
    
    If we denote by $L_g$ the left multiplication by $g$, we see that $d_{(g,v)} F \circ (d_1 L_g \oplus \mathrm{id})=\mathrm{Ad}(g) \circ d_{(1,v)} F$. Therefore, it is equivalent to have a $v \in V_{X,s}$ such that $d_{(1,v)} F$ is surjective.
\end{proof}

We compute the image of the differential.

\begin{lem}
    \label{lem:im_compute}
    For every $v \in V_{X,s}$, write $v=x+n \in S_X \oplus N_X$. We have 
     \begin{equation}
                \label{eq:image_diff}
        \mathrm{im} \left(d_{(1,v)} F\right)=[\check{\fg}[t=1],\mu(v)] + d_x\mu_{S_X}(S_X[(s,\Fr)=q^{1/2}]) + N_X[t=q].
    \end{equation}
\end{lem}

\begin{proof}
    The tangent space $T_{(1,v)}(Z_{\check{G}}(t) \times V_{X,s})$ is $\check{\fg}[t=1] \oplus V_{X,s}$. \eqref{eq:F_defi} readily gives 
    \begin{equation*}
        \mathrm{im} \left(d_{(1,v)} F\right)=[\check{\fg}[t=1],\mu(v)] + d_v\mu(V_{X,s}).
    \end{equation*}
    Using Lemma~\ref{lem:moment_map} and the descriptions $S_X \cap V_{X,s}=S_X[(s,\Fr)=q^{1/2}]$ and $N_X \cap V_{X,s}=N_X[t=q]$ from Remark~\ref{rem:N_X_compute}, we easily conclude that \eqref{eq:image_diff} holds.
\end{proof}

Note that $\check{\fg}_t=\check{\fg}[t=q]$ is in perfect duality with $\check{\fg}[t=q^{-1}]$. We want to compute the orthogonal complement of $\mathrm{im}(d_{(1,v)} F)$ in that space, which we denote by $(\mathrm{im}(d_{(1,v)} F))^\perp$. This is where we use Lemma~\ref{lem:ortho_N}. If $v \in V_X$, recall that $Z_{\check{\fg}_X}(v)$ is its stabilizer in $\check{\fg}_X$. Since $\Fr$ acts trivially on $\check{\fg}_X$, if $v \in V_{X,s}$ then $Z_{\check{\fg}_X}(v)$ is $s$-stable.

\begin{lem}
    \label{lem:ortho_compute}
    For $v \in V_{X,s}$, we have 
    \begin{equation}
        \label{eq:ortho_compute}
        (\mathrm{im}(d_{(1,v)} F))^\perp=Z_{\check{\fg}_X}(v)[s=q^{-1}].
    \end{equation}
\end{lem}

\begin{proof}
    Write $v=x+n$. By Lemma~\ref{lem:im_compute}, we have to compute the orthogonal complement (inside $\check{\fg}[t=q^{-1}]$) of each summand in \eqref{eq:image_diff}. All the orthogonal complements will be taken in this space. If $\xi \in \check{\fg}[t=q^{-1}]$ and $a \in \check{\fg}[t=1]$, by invariance of the pairing we have $\langle \xi,[a,\mu(v)] \rangle=\langle [\mu(v),\xi],a \rangle$. But $[\mu(v),\xi] \in \check{\fg}[t=1]$ and the pairing is non-degenerate on this space. Hence 
    \begin{equation*}
        \left( [\check{\fg}[t=1],\mu(v)] \right)^\perp=Z_{\check{\fg}}(\mu(v))[t=q^{-1}].
    \end{equation*}
    Moreover, since $\check{\fg}[t=q^{-1}]$ can only pair non-trivially with $\check{\fg}[t=z]$ if $z=q$, and because $N_X$ is stable under $t$, we conclude that 
    \begin{equation*}
        (N_X[t=q])^\perp=N_X^\perp \cap \check{\fg}[t=q^{-1}],
    \end{equation*}
    where $N_X^\perp$ is the orthogonal complement of $N_X$ in $\check{\fg}$. By Lemma~\ref{lem:moment_map}, we see that $\mu(V_X) \subset f_\iota + \check{\fg}^{e_\iota}$. Using Lemma~\ref{lem:ortho_N}, since $\delta_{(X)}^{1/2}$ acts trivially on $\check{\fg}_X$, we conclude that 
    \begin{equation}
        \label{eq:inter_ortho}
        \left( [\check{\fg}[t=1],\mu(v)] \right)^\perp \cap (N_X[t=q])^\perp = Z_{\check{\fg}_X}(\mu(v))[s=q^{-1}].
    \end{equation}
    Now take $\xi \in Z_{\check{\fg}_X}(\mu(v))[s=q^{-1}]$. By definition of the moment map, we have for every $u \in S_X$
    \begin{equation}
        \label{eq:diff_pairing}
        \langle \xi, d_x \mu_{S_X}(u) \rangle=\omega_{S_X}(\xi \cdot x,u).
    \end{equation}
    $\omega_{S_X}$ puts $S_X[(s,\Fr)=q^{-1/2}]$ and $S_X[(s,\Fr)=q^{1/2}]$ in perfect duality since $(s,\Fr)$ acts by a semisimple symplectic operator. Since $\xi \cdot x \in S_X[(s,\Fr)=q^{-1/2}]$, \eqref{eq:diff_pairing} implies that $\xi$ is orthogonal to $d_x \mu_{S_X}(S_X[(s,\Fr)=q^{1/2}])$ if and only if $\xi \cdot x=0$.

    Putting everything together, we arrive at 
    \begin{equation*}
        (\mathrm{im}(d_{(1,v)} F))^\perp=Z_{\check{\fg}_X}(\mu(v))[s=q^{-1}] \cap Z_{\check{\fg}_X}(x).
    \end{equation*}
    To conclude, by Lemma~\ref{lem:moment_map} we have $\mu(v)=f_\iota+\mu_{S_X}(x)+n$. We know that $\check{\fg}_X$ commutes with $f_\iota$. Moreover, if $\xi \in \check{\fg}_X$ we have $[\xi,\mu_{S_X}(x)]=d_x \mu_{S_X}(\xi \cdot x)$. This proves that 
    \begin{equation*}
        Z_{\check{\fg}_X}(\mu(v)) \cap Z_{\check{\fg}_X}(x)=Z_{\check{\fg}_X}(n)\cap Z_{\check{\fg}_X}(x)=Z_{\check{\fg}_X}(v).
    \end{equation*}
    Taking into account the $s=q^{-1}$ eigenspace, this gives exactly \eqref{eq:ortho_compute}.
\end{proof}

We state our linearized criterion for relevance, which does not involve the open orbit $\check{\fg}_t^\circ$ anymore.

\begin{prop}
    \label{prop:linear_relevance}
    Let $\psi$ be an unramified Arthur parameter for $G$. Then $\psi$ is relevant if and only if there exist $t=\delta_{(X)}^{1/2} s \in \mathrm{Sat}_X^{-1}(t_\psi)$ and $v \in V_{X,s}$ such that 
    \begin{equation}
        \label{eq:Z_compute}
        Z_{\check{\fg}_X}(v)[s=q^{-1}]=\{0\}.
    \end{equation}
\end{prop}

Equivalently, we are asking that, for a generic $v \in V_{X,s}$, the map $Y \in \check{\fg}_X[s=q^{-1}] \mapsto Y \cdot v$ be injective, which amounts to asking the orbit map $g \in \check{G}_X \mapsto g \cdot v$ to be immersive at the identity in the $q^{-1}$-eigendirections of $\mathrm{Ad}(s)$.

\begin{proof}
    By Proposition~\ref{prop:unram_rel}, $\psi$ is relevant if and only if there exists $t=\delta_{(X)}^{1/2} s \in \mathrm{Sat}_X^{-1}(t_\psi)$ such that $\mu(V_{X,s}) \cap \check{\fg}_t^\circ \neq \emptyset$. By Lemma~\ref{lem:diff_surj}, it is equivalent to ask that there exists such $t$ and $v \in V_{X,s}$ such that $d_{(1,v)} F$ is surjective. Since its image is contained in $\check{\fg}_t$, it is equivalent to require that its orthogonal complement in $\check{\fg}[t=q^{-1}]$ is $\{0\}$, which amounts exactly to \eqref{eq:Z_compute} by Lemma~\ref{lem:ortho_compute}.
\end{proof}

\subsection{Contraction along one-parameter subgroups}
\label{subsec:rel_orbits}

We are now going to give our final criterion for relevance, building on Proposition~\ref{prop:linear_relevance}. Throughout \S\ref{subsec:rel_orbits}, we fix an unramified Arthur parameter $\psi$, as well as $t=\delta_{(X)}^{1/2} s \in \mathrm{Sat}_X^{-1}(t_\psi)$. Up to conjugating, we assume that $t=t_\psi$. We consider the connected centralizers 
\begin{equation*}
    \check{G}_{X,s}:=Z_{\check{G}_X}(s)^\circ, \quad \check{G}_t:=Z_{\check{G}}(t)^\circ.
\end{equation*}
Write $s=u q^{\eta}$ where $u \in \check{A}_X$ unitary and $\eta \in \check{\fa}_X$. By construction, $V_X$ is strictly positively graded, and on each degree $d>0$ part of $V_{X,s}$ we have $(s,\Fr)\cdot v=q^{d/2} v$ by Lemma~\ref{lem:fixed_points_linear}. Since $u$ and $\Fr$ act with eigenvalues of absolute value $1$, we conclude that 
\begin{equation}
    \label{eq:attracting}
    V_{X,s}[\eta >0] =V_{X,s}.
\end{equation}
Therefore, $\eta$ contracts $V_{X,s}$ to zero. The goal of \S\ref{subsec:rel_orbits} is to show that $\mu(V_{X,s}) \cap \check{\fg}_t^\circ = \emptyset$ if and only if there exists a $\lambda$ whose attracting set of zero in $V_{X,s}$ intersects each $\check{G}_{X,s}$-orbit, while its attracting set of the fixed point locus in $\check{\fg}_t$ does not intersect the open orbit $\check{\fg}_t^\circ$. To make this precise, we prove the easy direction of this criterion.

\begin{lem}
    \label{lem:easy_implication}
    Assume that there exists $\lambda \in \check{\fa}_X$ such that 
    \begin{equation}
        \label{eq:orbit_comp}
        \check{G}_{X,s} \cdot V_{X,s}[\lambda >0]=V_{X,s}, \quad \text{and} \quad \check{\fg}_t^\circ \cap \check{\fg}_t[\lambda \geq 0] = \emptyset.
    \end{equation}
    Then $\mu(V_{X,s}) \cap \check{\fg}_t^\circ = \emptyset$.
\end{lem}

\begin{proof}
    Since $\mu$ is polynomial and $\check{A}_X$-equivariant by Lemma~\ref{lem:moment_map}, by decomposing it into homogeneous components we see that 
    \begin{equation*}
        \mu(V_X[\lambda >0 ]) \subset \mu(0) + \check{\fg}[\lambda >0].
    \end{equation*}
    But $\mu(0)$ is fixed by $\check{A}_X$, hence $\mu(V_X[\lambda >0 ]) \subset \check{\fg}[\lambda  \geq 0]$. In particular, the second condition in \eqref{eq:orbit_comp} implies that $\mu(V_{X,s}[\lambda >0]) \cap \check{\fg}_t^\circ = \emptyset$. Since $\check{\fg}_t^\circ$ is stable under $\check{G}_{X,s} \subset \check{G}_t$ and $\mu$ is equivariant by Lemma~\ref{lem:moment_map}, the first condition implies that $\mu(V_{X,s}) \cap \check{\fg}_t^\circ = \emptyset$.
\end{proof}

The goal of \S\ref{subsec:rel_orbits} is to prove that the converse of Lemma~\ref{lem:easy_implication} holds. 

\subsubsection{Adapted $\mathfrak{sl}_2$-triples}

The difficulty in proving the converse of Lemma~\ref{lem:easy_implication} is that, although it is easy to produce $\eta \in \check{\fa}_X$ such that $\check{G}_{X,s} \cdot V_{X,s}[\eta >0]=V_{X,s}$ as in \eqref{eq:attracting}, this real cocharacter is a priori insensitive to the open orbit $\check{\fg}_t^\circ$. For example, if $\check{A}_X=\check{A}$, then with our $\eta$ we have $\check{\fg}_t[\eta \geq 0] = \check{\fg}_t$ and in particular \eqref{eq:orbit_comp} does not hold. To control the intersection of the open orbit with the attracting set, we will make use of semisimple elements arising from $\fsl_2$-triples. Our key tool is this elementary lemma.

\begin{lem}
    \label{lem:sl2_orbit}
    Let $\{e,h,f\}$ be an $\mathfrak{sl}_2$-triple in $\check{\fg}$ with $h \neq 0$ and $h \in \check{\fa}$. Assume that 
    \begin{equation*}
        \check{\fg}[h=-2]^\circ \cap \check{\fg}[h_\psi=-2] \neq \emptyset.
    \end{equation*}
    Then 
    \begin{equation*}
        \check{\fg}[h_\psi=-2]^\circ \cap \check{\fg}[h \geq 0] = \emptyset.
    \end{equation*}
\end{lem}

\begin{proof}
    Take $Y_0 \in \check{\fg}[h=-2]^\circ \cap \check{\fg}[h_\psi=-2]$. By Lemma~\ref{lem:sl_2}, for every integer $m>0$ we have an isomorphism
    \begin{equation}
        \label{eq:f_iso}
        \mathrm{ad}(Y_0)^m : \check{\fg}[h=m] \xrightarrow{\sim} \check{\fg}[h=-m].
    \end{equation}
    Since $h$ and $h_\psi$ belong to $\check{\fa}$, they commute and we can decompose \eqref{eq:f_iso} according to $h_\psi$-weights. Because $[h_\psi,Y_0]=-2Y_0$, we obtain for every $j \in \zz$ 
     \begin{equation}
        \label{eq:f_iso_2}
        \mathrm{ad}(Y_0)^m : \check{\fg}[h=m,h_\psi=j] \xrightarrow{\sim} \check{\fg}[h=-m,h_\psi=j-2m].
    \end{equation}
    By decomposing $\check{\fg}$ according to root spaces, we see that $\check{\fg}[h=m,h_\psi=j]$ is the direct sum of the $\check{\fg}_{\check{\alpha}}$ with $\check{\alpha} \in \check{\Phi}$, $\check{\alpha}(h)=m$ and $\check{\alpha}(h_\psi)=j$. Since $\check{\Phi}$ is stable under $\check{\alpha} \mapsto -\check{\alpha}$, combining this with \eqref{eq:f_iso_2} we conclude that 
    \begin{equation}
        \label{eq:triple_iso}
        \check{\fg}[h=m,h_\psi=j] \simeq  \check{\fg}[h=-m,h_\psi=-j] \simeq  \check{\fg}[h=m,h_\psi=2m-j].
    \end{equation}

    We now choose $m$ maximal so that $\check{\fg}[h=m] \neq \{0\}$, and $j$ maximal so that $\check{\fg}[h=m,h_\psi=j] \neq \{0\}$. Since $e \in \check{\fg}[h=2]$, we have $m>0$. By \eqref{eq:triple_iso}, the smallest $h_\psi$-weight in $\check{\fg}[h=m]$ is $2m-j$, so that $j \geq m>0$. Moreover, since $-j < 2m-j$, we obtain $\check{\fg}[h=m,h_\psi=-j]=\{0\}$. 

    Now suppose by contradiction that we have $Y \in \check{\fg}[h_\psi=-2]^\circ \cap \check{\fg}[h \geq 0]$. Since $Y$ has nonnegative $h$-weights and $m$ is maximal, we see that $\mathrm{ad}(Y)$ preserves $\check{\fg}[h=m]$. On the other hand, since $j>0$ Lemma~\ref{lem:sl_2} implies that 
    \begin{equation*}
        \mathrm{ad}(Y)^j : \check{\fg}[h_\psi=j] \xrightarrow{\sim} \check{\fg}[h_\psi=-j].
    \end{equation*}
    By restricting this isomorphism to the $h=m$ weight space, we obtain an injection 
    \begin{equation*}
        \check{\fg}[h=m,h_\psi=j] \hookrightarrow \check{\fg}[h=m,h_\psi=-j],
    \end{equation*}
    which is a contradiction.
\end{proof}

We can now translate this lemma to the case of the open orbit $\check{\fg}_t^\circ$.

\begin{lem}
    \label{lem:g_sl2}
    Let $\{e,h,f\}$ be an $\mathfrak{sl}_2$-triple in $\check{\fg}_X$ with $h \neq 0$ satisfying
    \begin{equation*}
        e \in \check{\fg}_X[s=q^{-1}], \quad h \in \check{\fa}_X, \quad f \in \check{\fg}_X[s=q].
    \end{equation*}
    Then 
    \begin{equation*}
        \check{\fg}_t^\circ \cap \check{\fg}_t[h \geq 0] = \emptyset.
    \end{equation*}
\end{lem}

\begin{proof}
    By Lemma~\ref{lem:sl_2}, we have $f \in \check{\fg}[h=-2]^\circ$. Moreover, since $\delta_{(X)}^{1/2}$ centralizes $\check{G}_X$ we have $f \in \check{\fg}_t$ and therefore $f \in \check{\fg}[h=-2]^\circ \cap \check{\fg}[h_\psi=-2]$. By Lemma~\ref{lem:sl2_orbit}, we get $\check{\fg}[h_\psi=-2]^\circ \cap \check{\fg}[h \geq 0]= \emptyset$. Since $Z_{\check{G}}(t) \subset Z_{\check{G}}(h_\psi)$, we deduce from Lemmas~\ref{lem:sl_2} and \ref{lem:f_in_open} that $\check{\fg}_t^\circ \subset \check{\fg}[h_\psi=-2]^\circ$.
\end{proof}

We now need to choose our $\fsl_2$-triple in order to ensure that $\check{G}_{X,s} \cdot V_{X,s}[\lambda >0]=V_{X,s}$. This relies on a variation of the Jacobson-Morozov theorem.

\begin{lem}
    \label{lem:JM_grade}
    Let $e \in \check{\fg}_X[s=q^{-1}]$ be non-zero. Then there exists a $\mathfrak{sl}_2$-triple $\{e,h,f\}$ in $\check{\fg}_X$ satisfying $h \in \check{\fg}_X[s=1]$, $f \in \check{\fg}_X[s=q]$.
\end{lem}

\begin{proof}
    For every $z \in \cc^\times$ and $k \geq 1$, we have $\mathrm{ad}(e)^k(\check{\fg}_X[s=z]) \subset (\check{\fg}_X[s=zq^{-k}])$. Therefore, $e$ is nilpotent and since $q \neq 1$, $e \in [\check{\fg}_X,\check{\fg}_X]$. By the usual Jacobson-Morozov theorem, we complete it to a $\mathrm{sl}_2$-triple $\{e,h_0,f_0\}$. Denote by $h$ and $f_1$ the projections of $h_0$ and $f_0$ onto $\check{\fg}_X[s=1]$ and $\check{\fg}_X[s=q]$ respectively. Since $e \in \check{\fg}_X[s=q^{-1}]$, by projecting $[h_0,e]=2e$ and $[e,f_0]=h_0$, we obtain $[h,e]=2e$ and $[e,f_1]=h$. However, we don't have $[h,f_1]=-2f_1$ a priori. This implies that
    \begin{equation*}
        h-h_0 \in \ker (\mathrm{ad}(e)) \cap \mathrm{im} (\mathrm{ad}(e)).
    \end{equation*}
    By decomposing $\check{\fg}_X$ as a sum of $\Sym^j \cc^2$ with respect to our $\mathrm{sl}_2$-action, we see that $\ker (\mathrm{ad}(e)) \subset \check{\fg}_X[h_0 \geq 0]$ as we pick the highest-weight vector each time. But $e$ acts trivially on $\Sym^0 \cc^2$, thus 
    \begin{equation*}
        h-h_0 \in \check{\fg}_X[h_0>0].
    \end{equation*}
    Therefore, $\mathrm{ad}(h-h_0)$ strictly increases the $h_0$-weight. This shows that $\mathrm{ad}(h)=\mathrm{ad}(h_0)+\mathrm{ad}(h-h_0)$ is block upper-triangular, with scalar diagonal blocks corresponding to pairwise distinct $h_0$-eigenvalues. It follows that $h$ is semisimple. In particular, let $f$ be the projection of $f_1$ on $\check{\fg}_X[h=-2]$. It satisfies $[h,f]=-2f$. Moreover, since $e \in \check{\fg}_X[h=2]$, by projecting onto the $h$ weight zero subspace we get $[e,f_1]=[e,f]=h$. Finally, since $\mathrm{ad}(h)$ and $\mathrm{Ad}(s)$ commute, we still have $f \in \check{\fg}_X[s=q]$, which shows that  $\{e,h,f\}$ has the desired properties.
\end{proof}

For each $\check{G}_{X,s}$-orbit $\cO$ in $V_{X,s}$, this lets us build a $\fsl_2$-triple such that $V_{X,s}[h \geq 0]$ intersects $\cO$. 

\begin{lem}
    \label{lem:V_X_sl2}
    Assume that $\mu(V_{X,s}) \cap \check{\fg}_t^\circ=\emptyset$. Then for every $v \in V_{X,s}$ there exists $g \in \check{G}_{X,s}$ and an $\mathfrak{sl}_2$-triple $\{e,h,f\}$ in $\check{\fg}_X$ satisfying
    \begin{equation}
        \label{eq:weight_condition}
        e \in \check{\fg}_X[s=q^{-1}], \quad h \in \check{\fa}_X, \quad f \in \check{\fg}_X[s=q],
    \end{equation}
    such that 
    \begin{equation*}
        g v \in V_{X,s}[h \geq 0].
    \end{equation*}
\end{lem}

\begin{proof}
    By Proposition~\ref{prop:linear_relevance}, there exists a non-zero $e \in Z_{\check{\fg}_X}(v)[s=q^{-1}]$. Thanks to Lemma~\ref{lem:JM_grade}, we extend it to an $\mathfrak{sl}_2$-triple in $\check{\fg}_X$ satisfying $h \in \check{\fg}_X[s=1]$, $f \in \check{\fg}_X[s=q]$. As in the proof of Lemma~\ref{lem:JM_grade}, we see that $\ker(e : V_X \to V_X) \subset V_X[h \geq 0]$. In particular, $v \in V_X[h \geq 0]$. By construction $h$ is semisimple and lies in $\mathrm{Lie}(\check{G}_{X,s})$. Moreover, $\check{A}_X$ is a maximal torus of $\check{G}_{X,s}$. By conjugacy of maximal tori, we can find $g \in \check{G}_{X,s}$ such that $\mathrm{Ad}(g)h \in \check{\fa}_X$ (the real subspace since $h$ is the differential of a cocharacter). Since $g$ centralizes $s$, we can now apply $g$ to our $\mathfrak{sl}_2$-triple and to $v$ to prove the lemma.
\end{proof}

Combining our lemmas, for every $\check{G}_{X,s}$-orbit $\cO$ in $V_{X,s}$ we obtain a cocharacter $\lambda$ whose attracting loci separate $\cO$ from $\check{\fg}_t^\circ$ in the following sense. For an example of Corollary~\ref{cor:weight_separation}, we refer to Example~\ref{ex:GGP_intro_lambda}.

\begin{cor}
    \label{cor:weight_separation}
    Assume that $\mu(V_{X,s}) \cap \check{\fg}_t^\circ=\emptyset$. Then for every $v \in V_{X,s}$ there exists $g \in \check{G}_{X,s}$ and $\lambda \in \check{\fa}_X$ satisfying 
    \begin{equation}
        \label{eq:weight_positive}
        g v \in V_{X,s}[\lambda > 0], \quad \text{and} \quad \check{\fg}_t^\circ \cap \check{\fg}_t[\lambda \geq 0] = \emptyset.
    \end{equation}
\end{cor}

\begin{proof}
    Lemmas~\ref{lem:g_sl2} and \ref{lem:V_X_sl2} give us $g \in \check{G}_{X,s}$ and $h \in \check{\fa}_X$ such that $g v \in V_{X,s}[h \geq 0]$ and $\check{\fg}_t^\circ \cap \check{\fg}_t[h \geq 0] = \emptyset$. Write $s=u q^{\eta}$. By \eqref{eq:attracting}, we have $V_{X,s} \subset V_X[\eta >0]$. In particular, for every $\varepsilon>0$ we get 
    \begin{equation*}
        V_{X,s}[h \geq 0] \subset V_{X,s}[h+\varepsilon \eta > 0].
    \end{equation*}
    On the other hand, since there are only finitely many $\check{A}_X$-weights in $\check{\fg}$, for $\varepsilon$ small enough we have 
    \begin{equation*}
        \check{\fg}_t[h + \varepsilon \eta \geq 0] \subset \check{\fg}_t[h \geq 0].
    \end{equation*}
    So taking $\lambda=h +\varepsilon \eta$ gives \eqref{eq:weight_positive}.
\end{proof}

\subsubsection{A criterion for relevance via one-parameter subgroups}

Corollary~\ref{cor:weight_separation} provides a $\lambda$ for each $\check{G}_{X,s}$-orbit in $V_{X,s}$. To prove the converse of Lemma~\ref{lem:easy_implication}, we need one that works for all of them at once. This relies on the following observation.

\begin{lem}
    \label{lem:closed}
    For every $\lambda \in \check{\fa}_X$, the subset $\check{G}_{X,s} \cdot V_{X,s}[\lambda>0]$ is closed in $V_{X,s}$.
\end{lem}

\begin{proof}
    Let $\check{B}_{X,s}$ be a Borel subgroup of $\check{G}_{X,s}$ containing $\check{A}_X$ such that all its roots lie in the $\lambda \geq 0$ half-space. Then $V_{X,s}[\lambda>0]$ is stable under $\check{B}_{X,s}$. We can therefore consider the vector bundle 
    \begin{equation*}
        \check{G}_{X,s} \times^{\check{B}_{X,s}} V_{X,s}[\lambda>0] \longrightarrow \check{G}_{X,s}/\check{B}_{X,s}.
    \end{equation*}
    It identifies with a closed vector subbundle of $(\check{G}_{X,s}/\check{B}_{X,s}) \times V_{X,s}$. Since $(\check{G}_{X,s}/\check{B}_{X,s})$ is projective, the projection $(\check{G}_{X,s}/\check{B}_{X,s}) \times V_{X,s} \to V_{X,s}$ is proper. But the image of our closed subbundle is precisely $\check{G}_{X,s} \cdot V_{X,s}[\lambda>0]$ which is therefore closed in $V_{X,s}$.
\end{proof}

We now come to our strongest criterion for relevance. It is easier to state in a negative form.

\begin{prop}
    \label{prop:half_rel}
    Let $\psi$ be an unramified Arthur parameter for $G$. Then $\psi$ is nonrelevant if and only if for every $t=\delta_{(X)}^{1/2} s \in \mathrm{Sat}_X^{-1}(t_\psi)$ there exists $\lambda \in \check{\fa}_X$ such that 
    \begin{equation*}
        \check{G}_{X,s} \cdot V_{X,s}[\lambda>0] =V_{X,s}, \quad \text{and} \quad \check{\fg}_t^\circ \cap \check{\fg}_t[\lambda \geq 0] = \emptyset.
    \end{equation*}
\end{prop}

\begin{proof}
    Assume that $\psi$ is not relevant. By Proposition~\ref{prop:unram_rel}, for every $t=\delta_{(X)}^{1/2} s \in \mathrm{Sat}_X^{-1}(t_\psi)$ we have $\mu(V_{X,s}) \cap \check{\fg}_t^\circ = \emptyset$. Then by Corollary~\ref{cor:weight_separation} we have 
    \begin{equation*}
        V_{X,s}=\bigcup_{\substack{\lambda \in \check{\fa}_X \\ \check{\fg}_t^\circ \cap \check{\fg}_t[\lambda \geq 0] = \emptyset}}\check{G}_{X,s} \cdot V_{X,s}[\lambda>0].
    \end{equation*}
    Since there are only finitely many $\check{A}_X$-weights in $V_X$, this union is actually finite. Moreover, $V_{X,s}$ is irreducible as a $\cc$-variety. Hence by Lemma~\ref{lem:closed} there exists $\lambda \in \check{\fa}_X$ such that $\check{G}_{X,s} \cdot V_{X,s}[\lambda>0] =V_{X,s}$ and $\check{\fg}_t^\circ \cap \check{\fg}_t[\lambda \geq 0] = \emptyset$. The converse implication is Lemma~\ref{lem:easy_implication}.
\end{proof}

Although its purpose might not be clear at the moment, Proposition~\ref{prop:half_rel} turns out to have a natural explanation in terms of exponents of the unramified eigenfunctions $\Omega_X(s) \in C^\infty(X,\cL_\Psi)^K$ constructed in \cite{Sak13}. As we will see in \S\ref{sec:unram_hypo} and \S\ref{sec:VB}, these exponents are closely related to a certain negative subspace $V_X^- \subset V_X$ which can be realized as $V_X[\lambda >0]$ for some $\lambda \in \check{\fa}_X$. In the group case we have $V_X=\check{\fg}$ by Example~\ref{ex:group_case}. Proposition~\ref{prop:half_rel} is telling us that (under a certain hypothesis on $\bfX$) nonrelevance of $\psi$ implies that the exponents of $\Omega_X(s)$ are not contained in those of the Macdonald function. This will be the content of Theorem~\ref{thm:exp_rel_cone}.

\section{Unramified spherical varieties}
\label{sec:unram_hypo}
In \S\ref{sec:unram_hypo}, we fix $(\bfX,\cL_\Psi)$ satisfying the desiderata of \S\ref{sec:preliminaries}. In \S\ref{subsec:unram}, we state the unramified Assumption~\ref{ass:unram} that we will impose on $(\bfX,\cL_\Psi)$ for the rest of this paper. In \S\ref{subsec:spheri_spheri}, we recall the results of \cite{Sak13} on the space of unramified sections $C^\infty(X,\cL_\Psi)^K$. We also explain our definition of the representation $V_X$ in \S\ref{subsubsec:assumption_V}, which requires Assumption~\ref{ass:V_X}. 

\subsection{Unramified assumptions}
\label{subsec:unram}

From now on, we will work with unramified pairs $(\bfX,\cL_\Psi)$. This means that they satisfy the following assumption.

\begin{ass}
    \label{ass:unram}
    \begin{itemize}
    \item All the algebraic objects over $F$ introduced in \S\ref{sec:preliminaries} admit models over $\cO$. In the Whittaker case, the character $\psi$ has conductor $\cO$.
    \item $(\textbf{X},\cL_\Psi)$ satisfies the assumptions of \cite[Theorem~7.2.1]{Sak13} and \cite[Theorem~8.0.2]{Sak13}.
    \item For every $\gamma \in \Delta_X$, the standard Levi subgroup of $\bfG$ associated with the support of $\gamma$ is a classical group.
\end{itemize}
\end{ass}
In the third condition, the support of $\gamma$ is the set of simple roots appearing with non-zero coefficients in its expansion along $\Delta$. Being a classical group means that every connected component in the Dynkin diagram is of type $A$, $B$, $C$ or $D$. This condition appears in \cite[Theorem~6.3.2]{Sak13} to prove the assumption \cite[Statement~6.3.1]{Sak13} needed in \cite[\S7 and \S8]{Sak13}.

For the rest of \S\ref{sec:unram_hypo}, we assume that $(\bfX,\cL_\Psi)$ satisfies the unramified Assumption~\ref{ass:unram}. We refer to \cite[\S 2 and 6]{Sak18} for a discussion of these assumptions. They include the assumptions we made in \S\ref{sec:preliminaries} on $\bfX$ (but not on $S_X$), except the injectivity of $\iota$ which we now record.

\begin{lem}
    \label{lem:torus_inclusion}
    $X^\circ$ consists of a unique $B$-orbit. Moreover, $A \to A_X$ is surjective and therefore $\iota : \check{A}_X \to \check{A}$ is injective. Finally, we have $\delta_{P(X)} \in \check{A}_X$.
\end{lem}

\begin{proof}
    The first assertion is part of Assumption~\ref{ass:unram} (see \cite[\S 8]{Sak13}). Because $B=(L(X) \cap N) AU(X)$ and $L(X) \cap N \subset [L(X),L(X)] \subset H$, we have $X^\circ =x_0 A U(X)$. Taking $F$-points in the local structure theorem \eqref{eq:loc_structure}, we obtain $A_X \times U(X) \simeq X^\circ$. The composition of the orbit map $A \times U(X) \to X^\circ$ with $X^\circ \simeq A_X \times U(X)$ is the product of the identity on $U(X)$ and the canonical map $A \to A_X$, which is therefore surjective. The third assertion is \cite[(3.5)]{Sak13}.
\end{proof}

\begin{rem}
    \label{rem:one_orbit}
    Lemma~\ref{lem:torus_inclusion} implies that $X \simeq H\backslash G$. Indeed, since $\bfX$ is homogeneous every $G$-orbit in $X$ is open in the $p$-adic topology (\cite[Part II, Chapter IV, \S5]{Serre92}) and hence also closed. Since $\bfX$ is smooth, $X^\circ=x_0 \cdot B \subset x_0 \cdot G$ is dense in $X$ and we have $X=x_0 \cdot G$. 
\end{rem}

Another requirement of Assumption~\ref{ass:unram} is the existence of a strong Cartan decomposition. By \cite[\S 2]{Sak13}, we can take $x_0 \in \bfX^\circ(\cO)$. For every $\lambda \in \Lambda_X$, we set $x_\lambda= x_0 \cdot \varpi^{\lambda}$. In the Whittaker case, we say that a $K$-orbit in $X$ is relevant if the bundle $\cL_\Psi$ admits a non-zero $K$-invariant section on it. Write $X_{\mathrm{rel}}$ for the union of these orbits in $X$, and also set $X_{\mathrm{rel}}=X$ in the variety case. Then \cite[Axiom~2.4.1 and \S 8]{Sak13} requires that 
\begin{equation}
        \label{eq:Cartan}
        X_{\mathrm{rel}}= \bigsqcup_{\lambda \in \Lambda_X^-} x_{\lambda} \cdot K. 
\end{equation}
For every $\lambda \in \Lambda_X^-$, we write $1_{x_{\lambda}K}\in C_c^\infty(X,\cL_\Psi)^K$ for the unique section supported on this orbit and equal to $1$ at $x_{\lambda}$.

\subsection{Spherical functions on spherical varieties}
\label{subsec:spheri_spheri}

In \S\ref{subsec:spheri_spheri}, we recall the main results of \cite{Sak13} on the $\cH(G,K)$-module $C^\infty(X,\cL_\Psi)^K$. Our main object of interest will be the family of spherical functions $\Omega_X(s,\cdot)$. They are described using certain multisets $\Theta$ and $\Theta^+$.

\subsubsection{The multisets $\Theta$ and $\Theta^+$}

\begin{defi}[{\cite[Lemma~7.1.2]{Sak13}}]
    We say that a color $\bfD$ of $\bfX$ belongs to a simple spherical root $\gamma \in \Delta_X$ if $\langle \gamma, \theta_{\bfD} \rangle >0$. In the Whittaker case, we consider colors of $\bfX^L$ and roots in $\Delta_{X^L}$\footnote{This is not the definition of \cite{Sak13} where colors of $\textbf{X}$ are used. We follow the correction of \cite[Footnote~80]{BZSV}. For simplicity, we only deal with the variety case in what follows, and leave the modifications to the reader.}
\end{defi}

In the terminology of \cite{Sak13}, colors that belong to at least one $\gamma$ are \emph{relevant}. Therefore, $\bfD$ is relevant if and only if $\theta_{\bfD} \notin \cV_X$. But in Remark~\ref{eq:intersection_cone}, we observed that because $\bfX$ is affine we have $\cV_X \cap \cC_X=\{0\}$. Hence all colors are relevant as $\theta_{\bfD} \in \cC_X \setminus \{0\}$.

Following \cite[\S 7.1]{Sak13} and \cite[\S 9.3]{BZSV}, we now define a certain multiset $\Theta$. Its elements $(\theta,\sigma,r)$ are of the form 
\begin{equation*}
    \theta \in \Lambda_X, \quad \sigma \in \{ \pm 1\}, \quad r \in \frac{1}{2} \zz.
\end{equation*}
We first define a multiset $\cD_V$ of virtual weighted colors. This is done in two steps. 
\begin{defi}
    For every color $\bfD$, set $r_{\bfD}=\langle \rho_{P(X)},\theta_\bfD \rangle$. If $\bfD$ is defined over $F$, set $\sigma_{\bfD}=1$. For each pair of distinct Galois conjugates $\bfD$ and $\bfD'$, set $\sigma_{\bfD}=1$ and $\sigma_{\bfD'}=-1$. Define $\cD_A$ to be the multiset of actual weighted colors 
    \begin{equation*}
        \cD_A=\left\{ (\theta_\bfD,\sigma_\bfD,r_\bfD) \; | \; \bfD \text{ color of } \bfX  \right\}.
    \end{equation*}
\end{defi}

\begin{defi}
    For each color $\bfD$ belonging to a simple spherical root $\gamma \in \Delta_X$ of type $T$, set 
    \begin{equation*}
        d_{\bfD,\gamma}=(-s_\gamma \theta_\bfD,\sigma_\gamma,\langle \gamma, \check{\rho} \rangle-r_{\bfD}),
    \end{equation*}
    where $\sigma_\gamma=1$ if $\gamma$ is split and $-1$ otherwise (see \cite[\S 6.3]{Sak13}). Define $\cD_V$ to be the multiset of virtual weighted colors, that is, the smallest multiset containing $\cD_A$ and all the $d_{\bfD,\gamma}$, with multiplicity at least $2$ if $\gamma$ is split and $d_{\bfD,\gamma}=(\theta_\bfD,\sigma_\bfD,r_\bfD)$. \footnote{In \cite[\S 9.3]{BZSV}, it is required that whenever $(\theta,\sigma,r) \in \cD_V$ with $\langle \theta,\gamma \rangle >0$ where $\gamma$ is split of type $T$, then $(-s_\gamma \theta,\sigma,\langle \gamma,\check{\rho} \rangle-\langle \rho_{P(X)},\theta \rangle) \in \cD_V$. Following \cite[\S 7.1]{Sak13}, we only impose this if $(\theta,\sigma,r) \in \cD_A$. The difference can be seen with the $\bG_m \times \mathrm{Sp}_4$-variety $\bfX=\mathrm{Sp}_2 \backslash \mathrm{Sp}_4$, and our choice agrees with the computations of \cite[\S 6.7]{Sak13}.}
\end{defi}

Note that $\cD_A$ is really a multiset since distinct colors need not give rise to distinct triples.

\begin{ex}[{\cite[\S 4.3.3]{BZSV}}]
    For $\bfX = \bG_m \backslash \PGL_2$, there are two colors $\bfD_1$ and $\bfD_2$ which correspond, respectively, under the isomorphism $\bfX \simeq (\mathbb{P}^1 \times \mathbb{P}^1) \setminus \mathrm{diag}(\mathbb{P}^1)$ to $(\{0\} \times \mathbb{P}^1) \setminus \{(0,0)\}$ and $(\mathbb{P}^1 \times \{0\}) \setminus \{(0,0)\}$. Writing $\Delta=\Delta_X=\{\alpha\}$, we have $\theta_{\bfD_1}=\theta_{\bfD_2}=\check{\alpha}/2$. Thus $\cD_A$ consists of $(\check{\alpha}/2,1,1/2)$ with multiplicity $2$. Moreover, $\alpha$ is split of type $T$ and $d_{\bfD_1,\alpha}=d_{\bfD_2,\alpha}=(\check{\alpha}/2,1,1/2)$. Since this triple already occurs with multiplicity $2$ in $\cD_A$, we have $\cD_V=\cD_A$.
\end{ex}

\begin{defi}
    Define $\Theta$ to be the smallest multiset containing $\cD_V$ and invariant under the action of $W_X$ by $(\theta,\sigma,r)\mapsto (w \theta,\sigma,r)$ and under the involution $(\theta,\sigma,r)\mapsto (-\theta,\sigma,r)$. Set 
    \begin{equation}
        \label{eq:Theta_+}
        \Theta^+:=\left\{ (\theta,\sigma,r) \in \Theta \; | \; \theta \in \cC_{\textbf{X}} \right\}
    \end{equation}
\end{defi}

\cite[Statement~7.1.5]{Sak13} (which is part of Assumption~\ref{ass:unram}) assumes that
\begin{equation}
    \label{eq:Theta-}
            \Theta=\Theta^+ \sqcup (-\Theta^+).
\end{equation}
Conversely, the color cone can be recovered from the positive multiset since
\begin{equation}
    \label{eq:cone_inclusion}
    \mathrm{Cone}(\Theta^+)=\cC_X.
\end{equation}

\begin{ex}
    With $\bfX = \bG_m \backslash \PGL_2$, $\Theta$ consists of $(\check{\alpha}/2,1,1/2)$ and $(-\check{\alpha}/2,1,1/2)$, while $\Theta^+$ only contains the first triple, each triple occurring with multiplicity $2$.
\end{ex}

In the next lemma, we use the assumptions on Levi subgroups associated to simple spherical roots being of classical type, which is also assumed in \cite[\S 9.3]{BZSV}.

\begin{lem}
    \label{lem:Theta}
    Let $(\theta,\sigma,r) \in \Theta$. Then $r>0$. Moreover, if $\sigma=-1$, then $r=1/2$.
\end{lem}

\begin{proof}
    For both assertions, it suffices to consider triples in $\cD_V$. The first follows from the rank-one and rank-two computations of \cite[\S 6]{Sak13}, as observed immediately after \cite[(9.12)]{BZSV}.

    Suppose now that $\sigma=-1$. If $(\theta,-1,r) \in \cD_A$, then $r=1/2$ by the computation following \cite[(9.12)]{BZSV}. Otherwise, the triple is of the form $d_{\bfD,\gamma} \in \cD_V$ with $\gamma$ non-split of type $T$. By inspecting \cite[\S\S 6.6-6.9]{Sak13} and the reductions in \cite[\S \S 6.12-6.21]{Sak13}, either $\gamma \in \Delta$ or $\gamma$ is associated with an even sphere $\SO_{2n} \backslash \SO_{2n+1}$ from \cite[\S 6.14]{Sak13}. In both cases, \cite[Lemma~9.3.8]{BZSV} shows that $r=1/2$.
\end{proof}

\subsubsection{The spherical functions}
\label{label:spherical_functions}

We now recall the definition of the unramified function $\Omega_X$ from \cite{Sak13}.

\begin{defi}
    For $\lambda \in \Lambda_X$ and $s \in \check{A}_X$, define the Weyl character
    \begin{equation*}
    \mathrm{ch}_{\lambda}(s):=\frac{\sum_{w \in W_X} \epsilon(w) e^{\check{\rho}_X-w \check{\rho}_X+w \lambda}(s)}{\prod_{\check{\gamma} \in \check{\Phi}_{X}^{+}} (1-e^{\check{\gamma}}(s))} \in \cc[\check{A}_X]^{W_X} \simeq \cc[\check{A}_X/W_X],
\end{equation*} 
where $\epsilon(w) \in \{ \pm 1\}$ is the sign of $w$. If $\lambda \in \Lambda_X^-$, this is the character of the irreducible representation of $\check{G}_X$ with lowest weight $\lambda$.
\end{defi}

For every $\theta \in \Lambda_X$, denote by $T_\theta$ the operator acting on functions on $\Lambda_X$ by translation by $\theta$, i.e. $T_\theta f(\lambda)=f(\lambda+\theta)$.

\begin{defi}
    \label{defi:spheri_vector}
    For $\lambda \in \Lambda_X^-$ and $s \in \check{A}_X$, define 
    \begin{equation}
    \label{eq:Phi_defi}
    \Omega_X(s,x_{\lambda})=c^{-1} \delta_{P(X)}^{-1/2} (\varpi^\lambda) \prod_{(\theta,\sigma,r) \in \Theta^+}(1-\sigma q^{-r} T_{\theta}) \mathrm{ch}_{\lambda}(s),
    \end{equation}
    where by \cite[Theorem~7.2.1]{Sak13} the scalar $c \in \cc^\times$ is chosen so that $\Omega_X(s,x_0)=1$. 
\end{defi}

For every $s \in \check{A}_X$, $\Omega_X(s)$ is an eigenfunction of $\cH(G,K)$ with eigencharacter $S_t$ in $C^\infty(X,\cL_\Psi)^K$ where $t =\mathrm{Sat}_X(\delta_{(X)}^{1/2}s)$. It is naturally indexed by $\delta_{(X)}^{1/2} s$, but we suppress $\delta_{(X)}^{1/2}$ from the notation for simplicity.

\subsubsection{The Hecke module structure}

By composing the Satake isomorphism \eqref{eq:Satake} with the pullback along $\mathrm{Sat}_X$, we obtain a map 
\begin{equation}
    \label{eq:quotient_pi}
    \cH(G,K) \xrightarrow{\sim} \cc[\check{A}]^W \to \cc[\delta_{(X)}^{1/2} \check{A}_X]^{W_X}.
\end{equation}

\begin{theorem}[{\cite[Theorem~8.0.2]{Sak13}}]
    \label{thm:Hecke_structure}
    The map $1_{x_{\lambda}K}/\vol(x_\lambda K) \mapsto \Omega_X(\cdot ,x_\lambda)$ induces an isomorphism of $\cH(G,K)$-modules 
    \begin{equation*}
        C_c^\infty(X,\cL_\Psi)^K \simeq \cc[\delta_{(X)}^{1/2} \check{A}_X]^{W_X},
    \end{equation*}
    where $\cH(G,K)$ acts on the left by duality with its action on $C^\infty(X,\cL_{\Psi^{-1}})^K$, and on the right by multiplication via \eqref{eq:quotient_pi}.
\end{theorem}

\subsection{The representation $V_X$}
\label{subsec:V_X_rep}

Following \cite[\S9.3.2]{BZSV}, we package the information contained in $\Theta$ into a graded representation $V_X'$ of $\check{A}_X$, with an additional action of $W_F$. 

\subsubsection{Construction of $V_X'$ and its negative subspace}

Write $\check{\fl}(X)$ for the Lie algebra of $\check{L}(X) \subset \check{G}$. It is stable for the $\SL_2(\cc)$-action through $\iota$. Consider 
\begin{equation*}
    \check{\fl}(X)^{e_\iota} / \check{\fa}_X \simeq \check{\fl}(X) \cap N_X,
\end{equation*}
where the identification comes from our pairing on $\check{\fg}$. Then $\check{\fl}(X)^{e_\iota} / \check{\fa}_X$ is a graded $\check{A}_X$-subrepresentation of $N_X$ concentrated in degree $\geq 2$.

For every $\theta \in \Lambda_X$ and $\sigma \in \{ \pm 1\}$, write $\cc_{\theta,\sigma}$ for the one-dimensional $\check{A}_X \times W_F$-representation on which $\check{A}_X$ acts by $\theta$ and the action of $W_F$ is unramified with $\mathrm{Fr}$ acting by $\sigma$. For $k \in \zz$, we further write $\cc_{\theta,\sigma}[k]$ for the graded $\check{A}_X \times W_F$-representation concentrated in degree $k$.

\begin{defi}
    \label{defi:dual_reps}
    Define the graded $\check{A}_X \times W_F $-representations  
    \begin{equation}
        \label{eq:S_N}
        S_X':= \bigoplus_{\substack{(\theta,\sigma,r) \in \Theta \\ r=1/2}} \cc_{\theta,\sigma}[2r],  \quad N_X':=\left( \check{\fl}(X)^{e_\iota}/\check{\fa}_X \right) \oplus \bigoplus_{\substack{(\theta,\sigma,r) \in \Theta \\ r>1/2}} \cc_{\theta,\sigma}[2r].
    \end{equation}
    The action of $W_F$ on $N_X'$ is trivial by Lemma~\ref{lem:Theta}. Set
    \begin{equation*}
        V_X'=S_X' \oplus N_X'.
    \end{equation*}
    Note that all its non-zero $\check{A}_X$-weights come from $\Theta$ as $\check{A}_X$ acts trivally on $ \check{\fl}(X)^{e_\iota}/\check{\fa}_X $.
\end{defi}

\begin{defi}
    Inside $V_X'$, consider the negative subspace 
\begin{equation}
    \label{eq:V_X_half}
    (V_X')^-:=\bigoplus_{(\theta,\sigma,r) \in \Theta^+} \cc_{-\theta,\sigma}[2r].
\end{equation}
\end{defi}

By Lemma~\ref{lem:Theta}, we have 
\begin{equation*}
    S_X'=V_X'[1], \quad N_X'=\bigoplus_{k \geq 2} V_X'[k].
\end{equation*}
Moreover, if we write $(V_X')_\theta$ for the $\theta$-summand of $(V_X')$, by \eqref{eq:Theta-}, we have 
\begin{equation}
    \label{eq:negative_cone}
    (V_X')^-=\bigoplus_{\theta \in -\cC_X \setminus \{0\}} (V_X')_{\theta}.
\end{equation}

\subsubsection{Assumption on $V_X'$: extension to the dual group}
\label{subsubsec:assumption_V}

We now state our main hypothesis on the representation $V_X'$.

\begin{ass}
    \label{ass:V_X}
    \begin{enumerate}
        \item The graded $\check{A}_X \times W_F $-representation $S_X'$ extends to a (necessarily unique up to isomorphism) symplectic graded $\check{G}_X \times W_F$-representation $S_X$.
        \item We have an isomorphism of graded $\check{A}_X$-representations $N_X' \simeq N_X|_{\check{A}_X}$. 
    \end{enumerate}
\end{ass}
As in Definition~\ref{defi:V_X}, we will write $V_X$ for the graded $\check{G}_X \times W_F$-representation $S_X \oplus N_X$. If Assumption~\ref{ass:V_X} is satisfied, we can carry the subspace $(V_X')^-$ from \eqref{eq:V_X_half} through the isomorphism and obtain $V_X^- \subset V_X$. 

\begin{lem}
    \label{lem:stable_borel}
    $V_X^-$ is a $\check{B}_X^-$-stable subspace of $V_X$. Moreover, $\mu(V_X^-) \subset \check{\fn}^-$.
\end{lem}

\begin{proof}
    Since $\cC_X$ is strictly convex there exists $\lambda \in \check{\fa}_X$ which is strictly negative on $\cC_X \setminus \{0\}$. By \eqref{eq:negative_cone}, we have $V_X^-=V_X[\lambda >0]$. By Lemma~\ref{lem:cone_inclusion}, we also have $\check{\fn}_X^- \subset \check{\fg}_X[\lambda \geq 0]$ and $\check{\fg}[\lambda>0]\subset \check{\fn}^-$. Since $V_X^-$ is stable under $\check{A}_X$, the first inclusion implies, by exponentiating, that it is stable under $\check{B}_X^-$. As in the proof of Lemma~\ref{lem:easy_implication}, since $\mu$ is polynomial and $\check{A}_X$-equivariant, we get thanks to the second inclusion $\mu(V_X^-) \subset \mu(0) + \check{\fg}[\lambda>0] \subset \mu(0) + \check{\fn}^-$. But $\mu(0)=f_\iota$ by Lemma~\ref{lem:moment_map}, which belongs to $\check{\fn}^-$. This ends the proof.
\end{proof}

\section{Spherical functions and vector bundles on flag varieties}
\label{sec:VB}

In \S\ref{sec:VB}, we assume that $(\textbf{X},\cL_\Psi)$ satisfies the unramified Assumption~\ref{ass:unram} and $V_X'$ satisfies Assumption~\ref{ass:V_X}. We fix $s \in \check{A}_X$. Our first goal in \S\ref{subsec:expo_poly} is to study the set of exponents of $\Omega_X(s)$. To do this, we rephrase the problem in terms of Chern classes $c_r(\cE)$ of vector bundles on flag varieties in \S\ref{subsec:Chern_class}. \S\ref{subsec:ideal_chern} is devoted to the computation of the ideal generated by $c_r(\cE)$ in the Chow ring, under certain conditions. Finally, in \S\ref{subsec:iso_explicit} we interpret our results in terms of the polynomial-exponential expansion of $\Omega_X(s)$.

\subsection{Polynomial-exponential expression for $\Omega_X(s)$}
\label{subsec:expo_poly}

In Definition~\ref{defi:spheri_vector}, we introduced $\Omega_X(s,\cdot)$ as a function on $X$. In \S\ref{sec:VB}, it will be more convenient to view it as a function on $\Lambda_X^-$ via $\lambda \mapsto \Omega_X(s,x_\lambda)$. We will freely alternate between the two points of view, and simply write $\Omega_X(s)$ for this function.

\subsubsection{An expression for singular parameters}
\label{subsubsec:sing_param}

We write $W_{s}$ for the stabilizer of $s$ in $W_X$. For every $w \in W_X/W_{s}$, set  
\begin{equation*}
    \check{G}_{ws}:=Z_{\check{G}_X}(ws)^\circ, \quad \check{B}_{ws}:=\check{G}_{ws} \cap \check{B}_X, \quad \check{B}_{ws}^-:=\check{G}_{ws} \cap \check{B}_X^-.
\end{equation*}
We warn the reader that we have not decorated $\check{G}_{ws}$, $\check{B}_{ws}$, and $\check{B}^-_{ws}$ with an $X$. Nevertheless, $\check{G}_{ws}$ is a connected reductive subgroup of $\check{G}_X$ with Borel subgroups $\check{B}_{ws}$ and $\check{B}_{ws}^-$. For notational simplicity, since $X$ is fixed, we omit the subscript $X$ for most objects introduced in \S\ref{sec:VB} when there is no ambiguity. We write $\check{\Phi}_{ws}^+$ for the set of positive roots of $\check{A}_X$ in $\check{G}_{ws}$ with respect to $\check{B}_{ws}$. Define the Weyl discriminant by
\begin{equation}
    \label{eq:Weyl_disc}
    D_{ws}(\lambda)=\prod_{\check{\beta} \in \check{\Phi}_{ws}^+} \langle \beta,\lambda \rangle, \quad \lambda \in \fa_{X,\cc}.
\end{equation}
By the second equality of \cite[Lemma~2.5]{Ree94} applied to $\mu=\lambda-2\check{\rho}_X$, and after inverting left and right conventions, we get the singular variant of the Weyl character formula
\begin{equation}
    \label{eq:singular_Schur}
    \mathrm{ch}_{\lambda}(s)=\sum_{w \in W_X / W_{s}} e^{\lambda}(ws) \kappa_{ws} D_{ws}(\lambda-\check{\rho}_X), \quad \lambda \in \Lambda_X,
\end{equation}
for some constants $\kappa_{ws} \in \cc^\times$. Combining this with \eqref{eq:Phi_defi}, we therefore have for $\lambda \in \Lambda_X^-$
\begin{equation}
    \label{eq:omega_poly_exp}
    \Omega_X(s,x_\lambda)=c^{-1} \delta_{P(X)}^{-1/2} (\varpi^\lambda) \sum_{w \in W_X / W_{s}} e^{\lambda}(ws) P_{ws}(\lambda),
\end{equation}
where for $w \in W_X / W_{s}$, we have set 
\begin{equation}
    \label{eq:P_defi}
    P_{ws}(\lambda)=\kappa_{ws} \prod_{(\theta,\sigma,r) \in \Theta^+} \left( 1-\sigma q^{-r} e^{\theta}(ws) T_{\theta} \right) D_{ws}(\lambda-\check{\rho}_X).
\end{equation}
$P_{ws}$ is a polynomial function on $\fa_{X,\cc}$, and we conclude that $\Omega_X(s)$ is the restriction to $\Lambda_X^-$ of an exponential-polynomial function on $\Lambda_X$. Its exponential-polynomial decomposition is unique, even upon restricting to $\Lambda_X^-$.

\begin{defi}
    \label{defi:exponents}
    We write $\mathrm{Exp}_X(s) \subset \check{A}_X$ for the set of exponents of $\delta_{P(X)}^{1/2} \Omega_X(s)$, i.e., the subset of the $ws$ with $w \in W_X / W_{s}$ such that $P_{ws} \neq 0$. For $t=\delta_{(X)}^{1/2}s$, we set $\Exp_X(t):=\delta_{(X)}^{1/2} \Exp_X(s)$. We view this as a subset of $\check{A}$ via the embedding $\check{A}_X \hookrightarrow \check{A}$.
\end{defi}

\subsubsection{Harmonic polynomials}
\label{subsubsec:harmo}

Note that $\fa_{X,\cc} = \check{\fa}_{X,\cc}^*$ so that we can consider $D_{s}$ as a polynomial on $\check{\fa}_{X,\cc}^*$ and $\Lambda_X$ as a lattice in $\check{\fa}_X^*$. Consider the graded symmetric algebra 
\begin{equation}
    \label{eq:symmetric_alg}
    S:=\Sym(\check{\fa}_{X,\cc}^*)
\end{equation}
It acts on $\cc[\check{\fa}_{X,\cc}^*]$ by constant-coefficients differential operators. In particular, for every $\mu \in \check{\fa}^*_{X,\cc}$ we denote by $\partial_{\mu} \in S$ the directional derivative in the direction $\mu$. We also have an action of $\cc[\Lambda_X]$ on $\cc[\check{\fa}_{X,\cc}^*]$ by the translations $T_{\theta}$. It commutes with that of $S$. These two actions generate the same cyclic modules.

\begin{lem}
    \label{lem:symmetric_action}
    For every $P \in \cc[\check{\fa}_{X,\cc}^*]$ we have 
    \begin{equation*}
        S \cdot P=\cc[\Lambda_X] \cdot P.
    \end{equation*}
\end{lem}

\begin{proof}
    The $\supset$ inclusion follows from Taylor's formula: for every $\mu \in \Lambda_X$ we have
    \begin{equation}
        \label{eq:Taylor}
        T_{\mu}P=\sum_{n=0}^{\deg P} \frac{1}{n !} \partial_{\mu}^n  P.
    \end{equation}
    Conversely, by inverting \eqref{eq:Taylor} we see that $\partial_{\mu} P \in \cc[\Lambda_X] \cdot P$. Since the two actions commute and $\Lambda_X$ spans the vector space $\check{\fa}_{X,\cc}^*$, we conclude that $S \cdot P \subset \cc[\Lambda_X] \cdot P$.
\end{proof}

For our polynomial $P_s$, \eqref{eq:P_defi} now reads
\begin{equation*}
    P_{s} \in S \cdot D_{s}
\end{equation*}

Let $W_{s}^\circ$ be the Weyl group of the connected centralizer $\check{G}_{s}$. The algebra $S$ carries an action of $W_X$ which preserves degree. Let $S_+$ be the positive degree ideal, and let $\langle S_+^{W_{s}^\circ} \rangle$ be the ideal generated by the $W_{s}^\circ$-invariant elements with no constant term. Then $S/\langle S_+^{W_{s}^\circ} \rangle$ is the coinvariant algebra of $W_{s}^\circ$. It inherits the grading from $S$. Consider the map $f \in S \mapsto f \cdot D_{s} \in \cc[\check{\fa}_{X,\cc}^*]$. It factors through $S/\langle S_+^{W_{s}^\circ} \rangle$. By \cite[Theorem~1.3(c)]{St64}, it induces an isomorphism of $S$-modules
\begin{equation}
    \label{eq:coinvariant_algebra}
    S/\langle S_+^{W_{s}^\circ} \rangle \simeq S \cdot D_{s},
\end{equation}
and both spaces have dimension $\Val{W_{s}^\circ}$. We write $[f]$ for the class of $f \in S$ in this quotient, so that $[f]=f \cdot D_s$ under \eqref{eq:coinvariant_algebra}. If $P \in S \cdot D_s$, we also write $[P] \in S/\langle S_+^{W_{s}^\circ} \rangle$ for its image through \eqref{eq:coinvariant_algebra}. 

\begin{defi}
    We denote by $\cH^{W_s^\circ}(\check{\fa}^*_{X,\cc})$ the space of \emph{harmonic} polynomials in $\cc[\check{\fa}^*_{X,\cc}]$ killed by $S_+^{W_{s}^\circ}$. By Steinberg's theorem, we have $\cH^{W_s^\circ}(\check{\fa}^*_{X,\cc})=S \cdot D_s$.
\end{defi}

Recall that in \eqref{eq:V_X,s_X} we introduced the subspace $V_{X,s}=\{v \; | \; (s,\Fr) \cdot v = q^{1/2} \cdot v\}$. Set 
\begin{equation*}
    V_{X,s}^-:=V_{X,s} \cap V_X^-.
\end{equation*}
As a graded $\check{A}_X \times W_F$-representation, the quotient admits a decomposition
\begin{equation}
    \label{eq:quotient_weights}
    V_{X,s} /V_{X,s}^- \simeq \bigoplus_{(\theta,\sigma,r) \in \Theta_s^+} \cc_{\theta,\sigma}[2r],
\end{equation}
where $\Theta_{s}^+:= \left\{ (\theta,\sigma,r) \in \Theta^+ \; \big| \;  \sigma q^{-r} e^{\theta}(s)=1 \right\}$. This multiset is significant as it records precisely the non-invertible factors of $[P_s]$. This observation is inspired by \cite[Proposition~4.1]{Ree94}.

\begin{lem}
    \label{lem:harmonic}
    There exists an invertible element  $[u]$ in $S/\langle S_+^{W_{s}^\circ} \rangle$ such that 
    \begin{equation*}
        [P_{s}] = [u] \times \prod_{(\theta,\sigma,r) \in \Theta^+_{s}} [\partial_{\theta}] \quad \text{in } S/\langle S_+^{W_{s}^\circ}\rangle.
    \end{equation*}
\end{lem}

\begin{proof}
    Note that for all $\mu \in \check{\fa}_{X,\cc}^*$, $\partial_{\mu}$ is a degree $1$ element of $S$ and finite dimensionality implies that $[\partial_{\mu}]$ is nilpotent. We can therefore consider $e^{[\partial_\mu]}:=\sum_{n \geq 0} [\partial_{\mu}]^n/n!$. If we write $[P_{s}]$ for the image of $P_{s}$ through \eqref{eq:coinvariant_algebra}, Taylor's formula \eqref{eq:Taylor} tells us that \eqref{eq:P_defi} reads as
    \begin{equation*}
            [P_{s}]=\kappa_s e^{-[\partial_{\check{\rho}_X}]} \prod_{(\theta,\sigma,r) \in \Theta^+} \left(1-\sigma q^{-r} e^{\theta}(s) e^{[\partial_\theta]} \right).
    \end{equation*} 
    If $(\theta,\sigma,r) \notin \Theta^+_s$, the corresponding factor has constant term $1-\sigma q^{-r}e^{\theta}(s) \neq 0$, hence is invertible. If $(\theta,\sigma,r) \in \Theta^+_s$, the corresponding factor is $1-e^{[\partial_\theta]}$ which is equal to $[\partial_\theta]$ up to an invertible element. This proves the lemma.
\end{proof}

\subsection{Chern classes for vector bundles on flag varieties}
\label{subsec:Chern_class}

Although the expression given by Lemma~\ref{lem:harmonic} in terms of harmonic polynomials is explicit, it seems quite hard to use in practice. We now rephrase it in the language of vector bundles on flag varieties following \cite[Section~5]{Ree94}. Because the argument is general, we deviate from our notation and write $H$ for a connected split complex reductive group, $(A,B)$ for a Borel pair in $H$ and $W$ for its Weyl group. Our main object of study is the flag variety 
\begin{equation*}
    \cB:=H / B.
\end{equation*}
Unlike \cite{Ree94}, we work with the Chow ring rather than singular cohomology. These rings coincide for flag varieties after tensoring with $\cc$, but the localization sequence for Chow groups will be crucial in the proof of Theorem~\ref{thm:ideal_computation}.

\subsubsection{Chow groups and algebraic Chern classes}
\label{subsubsec:chow}

We define Chow groups of varieties following the exposition of \cite{Fulton}. To ease notations, we will write $Y$ to denote either a variety over $\cc$ (i.e. a separated, reduced and irreducible scheme of finite type over $\cc$), or its $\cc$-points. We reserve the notation $X$ for our spherical variety. We will also have to consider possibly reducible and non-reduced schemes $\textbf{Z}$ over $\cc$, which we will again denote by $Z$ (this should not cause confusion as we will emphasize non-reducedness whenever it occurs). 

\begin{defi}[{\cite[\S 1.3]{Fulton}}]
    Let $Y$ be a variety over $\cc$. Let $k$ be an integer. A codimension $k$ cycle on $Y$ is a formal finite sum $\sum n_i Z_i$, where the $Z_i$ are closed subvarieties of $Y$ of codimension $k$, and the $n_i$ are integers. We say that a cycle is effective if all the $n_i$ are non-negative. 

    For every closed subvariety $Z \subset Y$ of codimension $k-1$ and every non-zero rational function $f \in \cc(Z)^\times$, we can consider the principal divisor $\sum_{D \subset Z} \mathrm{ord}_D(f)D$, where $D$ runs over the closed subvarieties of codimension $1$ in $Z$. This is a cycle of codimension $k$ on $Y$. Two cycles of codimension $k$ on $Y$ are rationally equivalent if they differ by a finite sum of principal divisors.
    
    The Chow group $A^k(Y)$ of cycles of codimension $k$ on $Y$ is the quotient of the group of cycles of codimension $k$ by rational equivalence. We set 
    \begin{equation*}
        A^\bullet(Y):=\bigoplus_{i} A^i(Y).
    \end{equation*}

    If $Z$ is a (possibly non-reduced) closed subscheme of $Y$, as in \cite[\S 1.5]{Fulton} we set 
\begin{equation*}
    [Z]:=\sum_i m_i [Z_i] \in A^\bullet(Y),
\end{equation*}
where the $Z_i$ are the irreducible components of the reduced scheme of $Z$ and the $m_i$ are the corresponding multiplicities (i.e., $m_i$ is the length of the local ring $\cO_{Z,\eta_i}$ where $\eta_i$ is the generic point of $Z_i$). This is the class of an effective cycle.

Finally, we will denote by $A_{k}(Y)$ the Chow group of cycles of dimension $k$, so that $A_k(Y)=A^{\dim Y-k}(Y)$.
\end{defi}

More generally, if $Y$ is a smooth separated scheme of finite type over $\cc$, not necessarily irreducible, then $Y$ is a finite disjoint union of (smooth) irreducible varieties $Y_i$. We extend the definition by setting
\begin{equation*}
    A^\bullet(Y):=\bigoplus_i A^\bullet(Y_i).
\end{equation*}

Still under the assumption that $Y$ is smooth, $A^\bullet(Y)$ has a commutative graded ring structure (see \cite[\S 8.3]{Fulton}) whose unit element is $[Y] \in A^0(Y)$. On the other hand, we also have the even singular cohomology $H^{2 \bullet}(Y,\zz)$ which is also a commutative graded ring for the cup product. Here we place $H^{2i}$ in degree $i$. 

\begin{defi}
    Let $\cE \to Y$ be an algebraic complex vector bundle of rank $r$ over a smooth variety $Y$. For $0 \leq i \leq r$, we denote the Chern classes of \cite[\S 3.2]{Fulton} by
\begin{equation*}
    c_i(\cE) \in A^i(Y), \quad c(\cE)=\sum_{i=0}^r c_i(\cE) \in A^\bullet(Y).
\end{equation*}
\end{defi}

The top Chern class $c_r(\cE)$ has the following geometric interpretation.

\begin{lem}
    \label{lem:codim_cycle}
    If $\sigma \in H^0(Y,\cE)$ has zero scheme $Z(\sigma)$ (possibly non-reduced) of codimension $r$, then 
    \begin{equation*}
        [Z(\sigma)]=c_r(\cE) \in A^r(Y).
    \end{equation*}
\end{lem}

\begin{proof}
    Since $Y$ is smooth and $Z(\sigma)$ has codimension $r$, $\sigma$ is regular and \cite[Example~3.2.16(ii)]{Fulton} applies.
\end{proof}

Chern classes satisfy two fundamental properties.

\begin{prop}
    \label{prop:fundamental_pro}
    \begin{enumerate}
        \item If $\cL$ and $\cL'$ are two line bundles, then $c_1(\cL \otimes \cL')=c_1(\cL)+c_1(\cL') \in A^1(Y)$.
        \item If $0 \to \cE' \to \cE \to \cE'' \to 0$ is a short exact sequence of vector bundles, then $c(\cE)=c(\cE')c(\cE'')$.
    \end{enumerate}
\end{prop}

\begin{proof}
    (1) is \cite[Proposition~2.5(e)]{Fulton} and (2) is \cite[Theorem~3.2(e)]{Fulton}.
\end{proof}

\subsubsection{Chow groups of flag varieties}
\label{subsubsec:sing_coh}

We now come back to our flag variety $\cB=H/B$. Using a classical result of Borel, we can describe explicitly the Chow groups $A^k(\cB)_\cc:=A^k(\cB) \otimes_\zz \cc$ in terms of harmonic polynomials.

Set $\fa^*_\cc:=X^*(A) \otimes_\zz \cc$. As in \eqref{eq:symmetric_alg}, we set $S:=\mathrm{Sym}(\fa^*_{\cc})$ which acts on $\cc[\fa_\cc^*]$. We have the coinvariant algebra $S/\langle S_+^W \rangle$ from \S\ref{subsubsec:harmo}. For every $\mu \in X^*(A)$, we can extend the character $\mu$ trivially to $B$ and consider the line bundle 
\begin{equation*}
    \cL_\mu=H \times^B \cc_\mu \to \cB.
\end{equation*}
Note that $\cL_\mu \otimes \cL_\lambda \simeq \cL_{\mu+\lambda}$. By Proposition~\ref{prop:fundamental_pro}, the assignment $\mu \mapsto c_1(\cL_{\mu}) \in A^1(\cB)$ is additive. We extend it by $\cc$-linearity and because $A^\bullet(\cB)_\cc$ is commutative to morphism of graded ring $S \to A^\bullet(\cB)_\cc$. This gives a map
\begin{equation}
    \label{eq:Chern_map}
    \partial_\mu \in S \mapsto c_1(\cL_{\mu}) \in A^{\bullet}(\cB)_\cc. 
\end{equation}

\begin{prop}
    \label{prop:Chern_ring}
    The map \eqref{eq:Chern_map} induces an isomorphism of graded $\cc$-algebras
    \begin{equation}
        \label{eq:Borel_iso}
        S / \langle S_{+}^{W} \rangle \simeq A^{\bullet}(\cB)_\cc.
    \end{equation}
\end{prop}

\begin{proof}
    Let $H^{\bullet}(\cB,\zz)$ (resp. $H^{\bullet}(\cB,\cc)$) be the singular cohomology of $\cB$ with $\zz$-coefficients (resp. with $\cc$-coefficients). Because $\cB$ admits a Schubert cell decomposition (see \cite[\S 1.3]{Br05}), $H^{\bullet}(\cB,\zz)$ is torsion-free and concentrated in even degrees. Both $H^{2\bullet}(\cB,\zz)$ and $H^{2\bullet}(\cB,\cc)$ are graded rings, with multiplication given by the cup product, and we place $H^{2i}$ in degree $i$. They are commutative as the cohomology is concentrated in even degrees. If we set $H^{2 \bullet}(\cB,\zz)_\cc:=H^{2 \bullet}(\cB,\zz) \otimes_\zz \cc$, we have a canonical isomorphism of graded $\cc$-algebras $H^{2\bullet}(\cB,\zz)_\cc \simeq H^{2\bullet}(\cB,\cc)$.
    
    By Borel's theorem (\cite[Proposition~1.3(ii)]{BGG} and \cite[\S 3.6]{Ree94}) we have an isomorphism of graded $\cc$-algebras 
    \begin{equation*}
        S / \langle S_{+}^{W} \rangle \simeq H^{2\bullet}(\cB,\cc).
    \end{equation*}
    Moreover, it is defined by the same formula as \eqref{eq:Chern_map}, up to replacing $c_1(\cL_\mu)$ by the topological Chern class $c_1^{\mathrm{Top}}(\cL_\mu) \in H^2(\cB,\zz)$, viewed in $H^2(\cB,\cc)$ by extension of scalars.

    By \cite[Corollary~19.2(b)]{Fulton}, for every smooth variety $Y$ there is a cycle class map 
    \begin{equation}
        \label{eq:class_map}
        \mathrm{cl} : A^\bullet(Y) \to H^{2 \bullet}(Y,\zz),
    \end{equation}
    which is a morphism of graded rings. For flag varieties, it is an isomorphism by \cite[Remark~1.4.2]{Br05}, and by extension of scalars it gives $A^\bullet(\cB)_\cc \simeq H^{2 \bullet}(\cB,\cc)$. To conclude, it remains to note that for any vector bundle $\cE$ on a smooth variety $Y$ we have $\mathrm{cl}(c(\cE))=c^{\mathrm{Top}}(\cE)$, which is the content of \cite[Proposition~19.1.2]{Fulton}.
\end{proof}

Because $H$ is connected, we have the useful corollary from the injectivity of the class map \eqref{eq:class_map}. 

\begin{cor}
    \label{cor:connected}
    For every closed subvariety $Z \subset \cB$ and every $h \in H$ we have 
    \begin{equation*}
        [h Z]=[Z] \quad \text{in } A^{\bullet}(\cB).
    \end{equation*}
\end{cor}

\subsubsection{Computing top Chern classes on $\cB$}
\label{subsubsec:compute_chern}

\begin{defi}
    We say that an algebraic vector bundle $\cE \to \cB$ is homogeneous if it is of the form $\cE \simeq H \times^B V_\cE$ for an algebraic $B$-representation $V_\cE$.
\end{defi}

Using Proposition~\ref{prop:Chern_ring} and Whitney's formula (Proposition~\ref{prop:fundamental_pro}(2)), we see that top Chern classes of homogeneous vector bundles are determined by the weights of $V_\cE$.

\begin{lem}
    \label{lem:bundle}
    Let $\cE \to \cB$ be a homogeneous vector bundle of rank $r$. Let $\mu_1,\hdots,\mu_r \in X^*(A)$ be the weights of $A$ in $V_\cE$. Then under the Borel isomorphism \eqref{eq:Borel_iso} we have
    \begin{equation*}
        c_r(\cE)=\prod_{i=1}^{r} [\partial_{\mu_i}] \in S / \langle S_{+}^{W} \rangle.
    \end{equation*}
\end{lem}

\begin{proof}
    By the Lie--Kolchin theorem, we have a filtration by $B$-stable subspaces $0=V_0 \subset V_1 \subset \hdots \subset V_r=V_\cE$, such that, up to reordering, $V_{i}/V_{i-1} \simeq \cc_{\mu_i}$. This induces a filtration of vector bundles $0=\cE_0 \subset \cE_1 \subset \hdots \subset \cE_r=\cE$ with $\cE_{i}/\cE_{i-1} \simeq \cL_{\mu_i}$. By Proposition~\ref{prop:fundamental_pro}(2) and \eqref{eq:Chern_map}, under \eqref{eq:Borel_iso} we have $c(\cE)=\prod c(\cL_{\mu_i})=\prod (1+[\partial_{\mu_i}])$. We conclude by considering the degree-$r$ part.
\end{proof}

For our purposes, we need to consider a specific type of homogeneous vector bundle $\cE$. Namely, assume that there exists a representation $V$ of $H$ and a $B$-stable subspace $V^-$ such that 
\begin{equation}
    \label{eq:quotient_bundle}
    V_\cE \simeq V / V^-.
\end{equation}
We write elements of $\cE$ as $[h,\bar{v}]$, where $\bar{v}$ is the image of $v \in V$ in $V/V^-$. For $v \in V$, consider the algebraic section $\sigma_v \in H^0(\cB,\cE)$ defined by
\begin{equation}
    \label{eq:section_defi}
    \sigma_v : hB \in \cB \mapsto [h,\overline{h^{-1}v}] \in \cE.
\end{equation}
We denote by $Z(\sigma_v) \subset \cB$ its vanishing scheme. Its set of complex points is
\begin{equation}
    \label{eq:zero_locus}
    Z(\sigma_v)=\{ hB \; | \; v \in h V^- \}.
\end{equation}
The sections $\sigma_v$ generate $\cE$, which allows us to relate $c_r(\cE)$ to their zero schemes.

\begin{lem}
    \label{lem:top_chern_compute}
    For $v$ in general position, $Z(\sigma_v)$ is smooth. Then exactly one of the two following assertions holds.
    \begin{itemize}
        \item $\sigma_v$ is nowhere vanishing and $c_r(\cE)=0$.
        \item $Z(\sigma_v)$ is of codimension $r$ and 
        \begin{equation*}
            [Z(\sigma_v)]=c_r(\cE) \neq 0.
        \end{equation*}
    \end{itemize}
\end{lem}

\begin{proof}
    $\cB$ is a smooth complex variety, and the sections $\sigma_v$ generate $\cE$. Therefore, for $v \in V$ in general position, $Z(\sigma_v)$ is smooth by generic smoothness (\cite[Chapter~III, Corollary~10.7]{Hartshorne}), and $Z(\sigma_v)$ is either empty or of codimension $r$ in $\cB$ by \cite[Lemma~5.2~(b)]{EH}. In the first case, $\sigma_v$ is nowhere vanishing and $c_r(\cE)=0$ by \cite[Theorem~5.3 (c)]{EH}. In the second case, Lemma~\ref{lem:codim_cycle} implies that $[Z(\sigma_v)]=c_r(\cE)$. Since $Z(\sigma_v)$ defines a non-zero effective cycle and $\cB$ is projective, $[Z(\sigma_v)] \neq 0$ by positivity of degree (see \cite[Proposition~1.21]{EH} and the discussion following it). This concludes that $c_r(\cE) \neq 0$.
\end{proof}

\begin{cor}
    \label{cor:non_vanishing}
    We have 
     \begin{equation*}
        c_r(\cE) \neq 0 \iff H . V^-=V.
    \end{equation*}
\end{cor}

\begin{proof}
    Since $V^-$ is $B$-stable, we prove as in Lemma~\ref{lem:closed} that $H . V^-$ is closed in $V$ for the Zariski topology. Corollary~\ref{cor:non_vanishing} now follows from Lemma~\ref{lem:top_chern_compute} since $Z(\sigma_v) \neq \emptyset \iff v \in H.V^-$. 
\end{proof}

\subsubsection{A geometric characterization of the exponents}
\label{subsubsec:translation}

We temporarily return to the notation of \S\ref{subsec:expo_poly}. Consider the flag variety 
\begin{equation*}
    \cB_s:=\check{G}_s/\check{B}_s^-,
\end{equation*}
and the homogeneous vector bundle of rank $r$ 
\begin{equation}
    \label{eq:hom_VB}
    \cE_s:=\check{G}_s \times^{\check{B}_s^-} (V_{X,s} / V_{X,s}^-) \longrightarrow \cB_s.
\end{equation}
which is well-defined as $V_{X,s}^-$ is stable under $\check{B}_s^-$ by Lemma~\ref{lem:stable_borel}. By \eqref{eq:coinvariant_algebra} and Proposition~\ref{prop:Chern_ring}, we obtain an isomorphism $\cH^{W_s^\circ}(\check{\fa}^*_{X,\cc}) \simeq A^\bullet(\cB_s)_\cc$. We still write $[P]$ for the image of a polynomial in $A^\bullet(\cB_s)_\cc$. Thanks to the discussion from \S\ref{subsubsec:harmo} to \S\ref{subsubsec:compute_chern}, we can now relate the vanishing of the polynomials $P_{s}$ from the polynomial-exponential expansion of $\Omega_{X}(s)$ in \eqref{eq:omega_poly_exp} to that of $c_r(\cE_s)$.

\begin{prop}
    \label{prop:polynomial_coho}
    Let $s \in \check{A}_X$. There exists an invertible element $[u] \in A^{\bullet}(\cB_s)_\cc$ such that 
    \begin{equation*}
        [P_s]=[u] \times c_r(\cE_s) \quad \text{in }  A^{\bullet}(\cB_s)_\cc.
    \end{equation*}
\end{prop}

\begin{cor}
    \label{cor:exp}
     Let $s \in \check{A}_X$. Then for $w \in W_X / W_s$ we have 
     \begin{equation}
        \label{eq:exp}
        ws \in \mathrm{Exp}_X(s) \iff  \check{G}_{ws}.V_{X,ws}^-=V_{X,ws}.
     \end{equation}
\end{cor}

\begin{proof}
    This is a direct consequence of Corollary~\ref{cor:non_vanishing} and Proposition~\ref{prop:polynomial_coho}.
\end{proof}

\begin{ex}[Casselman--Shalika]
    Consider the Whittaker model $(\bfX,\cL_\Psi)$ from Example~\ref{ex:Whittaker_model}. We saw that $V_X=\{0\}$, hence the Casselman--Shalika function $\Omega_X(s)$ is exactly (up to $\delta_B^{-1/2}$) the Weyl character $\mathrm{ch}_{\lambda}(s)$, as proved in \cite{CS}. Its expression at singular $s$ boils down to the Weyl character formula. Corollary~\ref{cor:exp} says that $\Exp_X(s)$ is the whole orbit $Ws$, as noted in \cite[Lemma~2.5]{Ree94}.
\end{ex}

\begin{ex}[Macdonald]
    \label{ex:McDo}
    Consider the group case $\bfX=\mathrm{diag}(\bfG) \backslash \bfG \times \bfG$ from Example~\ref{ex:group_case}. We have $V_X=\check{\fg}$ hence $V_{X,t}=\check{\fg}_t$. Moreover, by \cite[Example~5.4.1]{Sak13}, we have $V_X^-=\check{\fn}^-$. The singular formula \eqref{eq:omega_poly_exp} recovers \cite[\S4.6]{McD}. Since $\check{G}_{wt}.V_{X,wt}^-$ is closed in $V_{X,wt}$ (by the same argument as Lemma~\ref{lem:closed}), and the orbit $\check{\fg}_{wt}^\circ$ is open in $\check{\fg}_{wt}$, we see that the exponents of $\Omega_G(t)$ are
    \begin{equation}
        \label{eq:jac_mod_exp}
        wt \in \Exp_G(t) \iff \check{\fg}_{wt}^\circ \cap \check{\fn}^- \neq \emptyset.
    \end{equation}
    Since $\pi_t^K$ generates $\pi_t$, Casselman's theorem (\cite[\S VI.9.6]{Renard}) implies that $\Exp_G(t)$ is exactly the set of exponents of the Jacquet module $j_{B^-}(\pi_t)$. So \eqref{eq:jac_mod_exp} recovers \cite[Corollary~5.15]{Ree94}.
\end{ex}

\subsection{The ideal generated by the top Chern class}
\label{subsec:ideal_chern}

We resume with the general notation of \S\ref{subsec:Chern_class}, so that $H$ is a connected split complex reductive group with Borel pair $(A,B)$ and $\cB=H/B$. Let $\cE \to \cB$ be a homogeneous vector bundle of rank $r$. Our goal is to compute the ideal 
\begin{equation*}
    c_r(\cE) \cdot A^\bullet(\cB)_\cc \subset A^\bullet(\cB)_\cc.
\end{equation*}
We will do this under the assumptions that $V_\cE=V/V^-$ as in \eqref{eq:quotient_bundle}, and that $V$ is prehomogeneous, i.e., that $V$ has a Zariski open $H$-orbit $\cO$. We fix such a bundle $\cE$ for the rest of \S\ref{subsec:ideal_chern}.

To state our result, we first need to recall some functoriality properties of Chow groups. 

\begin{defi}
    Let $f : Y_1 \to Y_2$ be a proper morphism of varieties. Then by \cite[\S 1.4]{Fulton} we have a pushforward map 
    \begin{equation*}
        f_* : A_k(Y_1) \to A_k(Y_2), \quad k \geq 0.
    \end{equation*}
    It is functorial, i.e., $(g \circ f)_*=g_* \circ f_*$. More precisely, if $Z$ is a closed subvariety of $Y_1$, then $f(Z)$ is closed by properness. The definition is  
    \begin{equation}
        \label{eq:pushforward}
        f_*([Z]):=\left\{ \begin{array}{ll}
            [\cc(Z):\cc(f(Z))][f(Z)], & \text{if } \dim f(Z)=\dim Z; \\
            0, & \text{if } \dim f(Z)<\dim Z;
        \end{array} \right.
    \end{equation}
    where $\cc(Z)$ denotes the function field of $Z$. This descends to Chow groups by \cite[Theorem~1.4]{Fulton}.
\end{defi}

\begin{defi}
    Let $f : Y_1 \to Y_2$ be a flat morphism of varieties. Then by \cite[\S 1.7]{Fulton} we have a pullback map 
    \begin{equation*}
        f^* : A^k(Y_2) \to A^k(Y_1), \quad k \geq 0
    \end{equation*}
    defined for any closed subvariety $Z \subset Y_2$ by the class of the fiber product
    \begin{equation}
        \label{eq:pullback_defi}
        f^*([Z])=[Y_1 \times_{Y_2} Z].
    \end{equation}
    It is functorial, i.e., $(g \circ f)^*=f^* \circ g^*$.

    Moreover, if $Y_1$ and $Y_2$ are smooth, then $f^*$ is defined for every morphism without assuming flatness, and gives a morphism of graded rings $f^* : A^\bullet(Y_2) \to A^\bullet(Y_1)$ by \cite[\S 8.3]{Fulton}. In the flat case, the two constructions coincide.
\end{defi}

Recall that for every $v \in V$ we have the zero locus $Z(\sigma_v)$ of the section $\sigma_v \in H^0(\cB,\cE)$ from \eqref{eq:zero_locus}. We have a closed embedding (hence proper)
\begin{equation*}
    i_{Z(\sigma_v)} : Z(\sigma_v) \hookrightarrow \cB.
\end{equation*}
Note that $Z(\sigma_{hv})=h.Z(\sigma_v)$ for $h \in H$. Therefore, if $v \in \cO$ the open $H$-orbit in $V$, Lemma~\ref{lem:top_chern_compute} ensures that $Z(\sigma_v)$ is either empty or smooth of codimension $r$. It is projective hence separated. In particular $A^\bullet(Z(\sigma_v))$ is well-defined. We will prove the following theorem in \S\ref{subsubsec:proof_thm_ideal}.

\begin{theorem}
    \label{thm:ideal_computation}
    Let $\cE \to \cB$ be a rank $r$ homogeneous vector bundle with $V_\cE \simeq V/V^-$ as in \eqref{eq:quotient_bundle}. Assume that $V$ has a Zariski open $H$-orbit $\cO$. For every $v \in \cO$ we have 
    \begin{equation}
        \label{eq:ideal_computation}
        c_r(\cE) \cdot A^{\bullet}(\cB)_\cc =\mathrm{Im}\left((i_{Z(\sigma_v)})_* : A^\bullet(Z(\sigma_v))_\cc \to A^{\bullet +r}(\cB)_\cc \right).
    \end{equation}
\end{theorem}

We will apply Theorem~\ref{thm:ideal_computation} to the dual side of the group case from Example~\ref{ex:McDo}, where for $t \in \check{A}$ we have the open orbit $\check{\fg}_t^\circ \subset \check{\fg}_t$. As we will see in \S\ref{subsec:rel_modules}, relevance leads to a comparison between vanishing loci on the flag varieties associated to $X$ and $G$, and Theorem~\ref{thm:ideal_computation} will allow us to translate this into a relation between their top Chern classes.

\begin{rem}
    \label{rem:homo_Chow}
    In our application of Theorem~\ref{thm:ideal_computation} to the group case, \eqref{eq:ideal_computation} also holds for singular cohomology. More precisely, let $v \in \check{\fg}_t^\circ$ and consider the $t$-fixed point Springer fiber $\cB_v^t$. If we identify the flag variety $\cB_G:=\check{G}/\check{B}$ with the variety of Borel subalgebras $\fb$ in $\check{\fg}$, then 
    \begin{equation*}
        \cB_v^t:=\{\fb \in \cB_G \; | \; v \in \fb, \; \mathrm{Ad}(t)(\fb)=\fb\}.
    \end{equation*}
    Since our negative space $V_X^-$ is $\check{\fn}^-$, we can also describe it as 
    \begin{equation*}
        \cB_v^t \simeq \bigsqcup_{w \in W / W_t^\circ} Z(\sigma_{\mathrm{Ad}(w)v}),
    \end{equation*}
    where $Z(\sigma_{\mathrm{Ad}(w)v})$ is the zero locus for the corresponding section of $\cE_{wt}$. Since $\cB_v^t$ is smooth by Lemma~\ref{lem:top_chern_compute} and projective, \cite[Theorem~3.9]{DCLP} shows that the class map $A^\bullet(\cB_v^t) \to H^{2 \bullet}(\cB_v^t,\zz)$ from \eqref{eq:class_map} is an isomorphism. Because $Z(\sigma_{v})$ is an open and closed subvariety of $\cB_v^t$, this restricts to $A^\bullet(Z(\sigma_{v})) \simeq H^{2 \bullet}(Z(\sigma_{v}),\zz)$. Since this identification is compatible with pushforwards and Chern classes (see \cite[\S 19]{Fulton}), we conclude that Theorem~\ref{thm:ideal_computation} holds in this particular setting if we replace the Chow groups $A^\bullet(\cdot)_\cc$ by the singular cohomology groups $H^{2 \bullet}(\cdot,\cc)$.
\end{rem}

\subsubsection{Preliminaries}

Before diving in the proof of Theorem~\ref{thm:ideal_computation}, we recall some properties of pushforwards and pullbacks. The second one is actually the main reason why we work with Chow groups rather than in the singular cohomology $H^\bullet(\cB,\cc)$ as \cite{Ree94} does: algebraic cycles can be extended by taking closure. 

\begin{theorem}
    \label{thm:Fulton_properties}
    The following assertions hold.
    \begin{enumerate}
        \item Projection formula: Let $f : Y_1 \to Y_2$ be a proper morphism of smooth varieties. Then 
        \begin{equation*}
            f_* \left( f^*(a) \cdot b \right)=a \cdot f_*(b), \quad a \in A^\bullet(Y_2), \quad b \in A^\bullet(Y_1).
        \end{equation*}
        \item Localization sequence: Let $j : U \hookrightarrow Y$ be an open immersion. Then 
        \begin{equation*}
            j^* : A^k(Y) \twoheadrightarrow A^k(U), \quad k \geq 0.
        \end{equation*}
        \item Homotopy invariance: Let $p_\cF : \cF \to Y$ be a vector bundle. Then 
        \begin{equation*}
            p_\cF^* : A^k(Y) \simeq A^k(\cF), \quad k \geq 0.
        \end{equation*} 
        \item Flat base change formula: Consider a Cartesian square 
        \begin{equation*}
\begin{tikzcd}
X_2 \arrow[d, "f'"] \arrow[r, "g'"] & X_1 \arrow[d, "f"] \\
Y_2 \arrow[r, "g"]                  & Y_1              
\end{tikzcd}
        \end{equation*}
        where $f$ is proper and $g$ is flat of relative dimension $n$. Then as maps $A_k(X_1)\to A_{k+n}(Y_2)$ we have 
        \begin{equation*}
            g^* \circ f_* = f'_* \circ g'^*.
        \end{equation*}
    \end{enumerate}
\end{theorem}

\begin{proof}
    1. is \cite[Proposition~8.3.c]{Fulton}, 2. is \cite[Proposition~1.8]{Fulton}, 3. is \cite[Theorem~3.3.a]{Fulton} and 4. is \cite[Proposition~1.7]{Fulton}.
\end{proof}

We record two preliminary results concerning restriction to fibers.

\begin{lem}
    \label{lem:iso_pullback}
    Let $Y$ be a smooth variety, $V$ a finite-dimensional $\cc$-vector space and $U \subset V$ a non-empty Zariski open subset. For $u \in U$, consider the open and closed embeddings 
    \begin{equation*}
        j : Y \times U \hookrightarrow Y \times V, \quad i_u : x \in Y \mapsto (x,u) \in Y \times U.
    \end{equation*}
    Then both $j^*$ and $i_u^*$ are isomorphisms.
\end{lem}

\begin{proof}
     We first prove that $j^*$ is an isomorphism. The surjectivity follows from localization (Theorem~\ref{thm:Fulton_properties}.2). For injectivity, let $p : Y \times V \to Y$ be the projection. For every $u \in U$ we have 
    \begin{equation}
        \label{eq:id_facto}
        \mathrm{id}_{A^\bullet(Y)}=i_u^* \circ j^* \circ p^*.
    \end{equation}
    By homotopy invariance (Theorem~\ref{thm:Fulton_properties}.3), $p^*$ is an isomorphism and therefore $j^*$ is injective and hence an isomorphism. \eqref{eq:id_facto} also implies that $i_u^*$ is an isomorphism.
\end{proof} 

\begin{lem}
    \label{lem:fiber}
    Let $Y_1,Y_2$ and $Z$ be varieties. Let $f : Y_1 \to Y_2 \times Z$ be proper. Assume that $Y_2$ and $Z$ are smooth and that the composition $Y_1 \to Y_2 \times Z \to Z$ is flat. Let $z \in Z$ and define $i_z : Y_2 \to Y_2 \times Z$ by $y \mapsto (y,z)$. Consider the Cartesian square
    \begin{equation}
        \label{eq:Cartesian}
\begin{tikzcd}
(Y_1)_z \arrow[d, "f_z"'] \arrow[r] & Y_1 \arrow[d, "f"]     \\
Y_2 \arrow[r, "i_z"]         & Y_2 \times Z
\end{tikzcd}
    \end{equation}
    Then for $k=\dim(Y_2 \times Z)-\dim(Y_1)$ we have
    \begin{equation}
        \label{eq:fiber_compatible}
        i_z^* \circ f_* ([Y_1])=(f_{z})_*([(Y_1)_z]) \quad \text{in } A^k(Y_2).
    \end{equation}
\end{lem}

In words, $f_* ([Y_1])$ defines a family of cycles on $Y_2$ parametrized by $Z$. The lemma says that restricting this class to the fiber over $z$ gives the pushforward of the fundamental class of $(Y_1)_z$. 

\begin{proof}
    $f_{z}$ is proper as a base change of a proper map, so all the pullbacks and pushforwards in \eqref{eq:fiber_compatible} are well-defined. $i_z$ is a closed embedding of smooth varieties, hence a regular embedding by \cite[\S B.7.3]{Fulton}. Since $Y_1 \to Z$ is flat, $(Y_1)_z$ is either empty or of pure dimension $\dim(Y_1)-\dim(Z)$. For any Cartesian diagram like \eqref{eq:Cartesian}, \cite[\S 6.2]{Fulton} defines a \emph{refined Gysin morphism}
    \begin{equation*}
        i_{z,f}^! : A^k(Y_1) \to A^k((Y_1)_z), \quad k \geq 0.
    \end{equation*}
    Applying this construction to the product diagram, we also get 
    \begin{equation*}
        i_z^! : A^k(Y_2 \times Z) \to A^k(Y_2), \quad k \geq 0. 
    \end{equation*}
    \cite[Theorem~6.2.a]{Fulton} proves that 
    \begin{equation}
        \label{eq:Gysin_mess}
        i_z^! \circ f_*([Y_1])=(f_z)_* \circ i_{z,f}^!([Y_1]).
    \end{equation}
    To conclude, we have to translate this back to \eqref{eq:fiber_compatible}. First, because $Y_2$ and $Z$ are smooth, \cite[Example~8.3.1]{Fulton} identifies $i_z^!$ with $i_z^*$. Moreover, $\{z \} \hookrightarrow Z$ is a regular embedding. But $Y_1 \to Z$ is flat, and regularity is preserved by flat base change by \cite[\S B.7.4]{Fulton}. Therefore, the base change $i_{1,z} : (Y_1)_z \hookrightarrow Y_1$ is regular of codimension $\dim Z$. By \cite[Theorem~6.2.c and Remark~6.2.1]{Fulton},  
    \begin{equation*}
        i_{z,f}^!=i_{1,z}^! \quad \text{as maps } A^k(Y_1) \to A^k((Y_1)_z).
    \end{equation*}
    But because $i_{1,z}$ is a regular embedding, we have by \cite[Example~6.2.1]{Fulton}
    \begin{equation*}
        i_{1,z}^!([Y_1])=[(Y_1)_z].
    \end{equation*}
    It follows that the RHS of \eqref{eq:Gysin_mess} is $(f_{z})_*([(Y_1)_z])$.
\end{proof}

Finally, we recall that if $\cF \to Y_1$ is a vector bundle of rank $r$ and $f : Y_2 \to Y_1$ a morphism, we have the pullback vector bundle $f^* \cF:=Y_2 \times_{Y_1} \cF$ (see \cite[Appendix~B.3.3]{Fulton}). By definition, we have a canonical identification of fibers 
\begin{equation}
    \label{eq:fiber}
    (f^* \cF)_y \simeq \cF_{f(y)}, \quad y \in Y_2.
\end{equation}
If $Y_1$ and $Y_2$ are smooth, so that pullback is defined, by \cite[Example~8.1.6]{Fulton} we have 
\begin{equation}
    \label{eq:pull_back_VB}
    f^* (c_r(\cF))=c_r(f^* \cF), \quad \text{in } A^r(Y_2).
\end{equation}

\subsubsection{Proof of Theorem~\ref{thm:ideal_computation}}
\label{subsubsec:proof_thm_ideal}

We take the bundle $p_\cE : \cE \to \cB$ as in the statement of Theorem~\ref{thm:ideal_computation}. We fix $v \in \cO$. If $Z(\sigma_v)$ is empty there is nothing to prove by Lemma~\ref{lem:top_chern_compute}, so we assume that $Z(\sigma_v)$ is smooth of codimension $r$. We have the closed immersion $i_{Z(\sigma_v)} : Z(\sigma_v) \hookrightarrow \cB$ and we want to prove that
\begin{equation}
    \label{eq:ideal_to_prove}
    c_r(\cE) \cdot A^{\bullet}(\cB)_\cc =\mathrm{Im}\left((i_{Z(\sigma_v)})_* : A^\bullet(Z(\sigma_v))_\cc \to A^{\bullet +r}(\cB)_\cc \right).
\end{equation}
One inclusion is immediate, without the prehomogeneous assumption nor tensoring over $\cc$.

\begin{lem}
    \label{lem:easy_inclusion}
    We have 
    \begin{equation*}
    c_r(\cE) \cdot A^{\bullet}(\cB) \subset \mathrm{Im}\left((i_{Z(\sigma_v)})_* : A^\bullet(Z(\sigma_v)) \to A^{\bullet +r}(\cB) \right).
\end{equation*}
\end{lem}

\begin{proof}
    By Lemma~\ref{lem:top_chern_compute}, we have 
    \begin{equation}
    \label{eq:top_chern_compute}
    c_r(\cE)=(i_{Z(\sigma_v)})_*([Z(\sigma_v)]).
    \end{equation}
    For every $a \in A^k(\cB)$, the projection formula (Theorem~\ref{thm:Fulton_properties}.1) combined with \eqref{eq:top_chern_compute} gives 
\begin{equation}
    \label{eq:easy_inclusion}
    a \cdot c_r(\cE) = a \cdot (i_{Z(\sigma_v)})_*([Z(\sigma_v)])=(i_{Z(\sigma_v)})_*\left((i_{Z(\sigma_v)})^*(a) \cdot [Z(\sigma_v)]\right) \in \mathrm{Im}((i_{Z(\sigma_v)})_*).
\end{equation}
\end{proof}

Given \eqref{eq:easy_inclusion}, the reverse inclusion would hold if $i_{Z(\sigma_v)}^*$ were surjective. This is not the case in general, but nevertheless becomes true if we pullback the situation to $\cB \times V$. Consider the second vector bundle
\begin{equation*}
    p_{\cF} : \cF := H \times^B V^- \to \cB.
\end{equation*}
It sits in a short exact sequence 
\begin{equation*}
    0\longrightarrow \cF \xrightarrow{ i_{\cF} } \cB \times V \longrightarrow \mathcal E \longrightarrow 0,
\end{equation*}
where $i_\cF$ is the closed embedding coming from $V^- \subset V$. By construction, 
\begin{equation}
    \label{eq:F_descri}
    i_\cF(\cF)=\{(hB,w) \in \cB \times V \; | \; w \in hV^- \}=\{(y,w) \in \cB \times V \; | \; y \in Z(\sigma_w) \}.
\end{equation}
We have the trivial vector bundle 
\begin{equation*}
    p : \cB \times V \to \cB.
\end{equation*}
We can consider the pullback $p^* \cE$ which is $p_\cE \times \mathrm{id} : \cE \times V \to \cB \times V$. It has the section $\sigma \in H^0(\cB \times V,p^* \cE)$ defined by
\begin{equation*}
    \sigma : (y,w) \in \cB \times V \mapsto (\sigma_w(y),w) \in \cE \times V,
\end{equation*}
By \eqref{eq:F_descri} we have
\begin{equation*}
    Z(\sigma)=i_{\cF}(\cF).
\end{equation*}
Since $i_{\cF}$ is a closed immersion, the codimension of $Z(\sigma)$ in $\cB \times V$ is $\dim V - \mathrm{rank} \, \cF=r$, which is also the rank of $p^* \cE$. By Lemma~\ref{lem:codim_cycle} and \eqref{eq:pushforward} we see that 
\begin{equation}
    \label{eq:p_f}
    (i_\cF)_*([\cF])=[Z(\sigma)]=c_r(p^* \cE).
\end{equation}
In this situation, the ideal generated by $c_r(p^* \cE)$ is easy to compute.

\begin{lem}
    \label{lem:first_ideal}
    We have 
    \begin{equation*}
        c_r(p^* \cE) \cdot A^\bullet(\cB \times V)=\mathrm{Im}\left((i_\cF)_* : A^{\bullet}(\cF) \to A^{\bullet+r}(\cB \times V) \right).
    \end{equation*}
\end{lem}

\begin{proof}
    As observed after Lemma~\ref{lem:easy_inclusion}, it is enough to prove that $(i_\cF)^*$ is an isomorphism. But we have $p_\cF=p \circ i_\cF$ and both $p_\cF^*$ and $p^*$ are isomorphisms by homotopy invariance (Theorem~\ref{thm:Fulton_properties}.3).
\end{proof}

Now let $Z \subset Z(\sigma_v)$ be a closed subvariety of codimension $k$. To prove the reverse inclusion of \eqref{eq:ideal_to_prove}, we need to show that
\begin{equation}
    \label{eq:class_to_prove}
    (i_{Z(\sigma_v)})_*([Z]) \in c_r(\cE) \cdot A^k(\cB)_\cc.
\end{equation}
Applying the isomorphism $p^*$ and using the compatibility of Chern classes with pullback of vector bundles from \eqref{eq:pull_back_VB}, we see that \eqref{eq:class_to_prove} is equivalent to 
\begin{equation}
    \label{eq:class_to_prove_2}
    p^* \circ (i_{Z(\sigma_v)})_*([Z]) \in c_r(p^* \cE) \cdot A^k(\cB \times V)_\cc.
\end{equation}
But by combining \eqref{eq:pushforward} and \eqref{eq:pullback_defi} we have the explicit expression 
\begin{equation}
    \label{eq:explicit_class}
    p^* \circ (i_{Z(\sigma_v)})_*([Z])=[Z \times V] \in A^{k+r}(\cB \times V).
\end{equation}
Thanks to Lemma~\ref{lem:first_ideal} and \eqref{eq:explicit_class}, we are reduced to proving
\begin{equation}
    \label{eq:to_prove_im}
    [Z \times V] \in \mathrm{Im}\left((i_\cF)_*\right)_\cc.
\end{equation}
This reduces Theorem~\ref{thm:ideal_computation} to a statement about cycles, which no longer involves Chern classes.

We first observe that it is enough to localize this identity over a non-empty open set $U \subset V$. Consider the open immersion $j : \cB \times U \to \cB \times V$. Then we can form the Cartesian square 
\begin{equation*}
\begin{tikzcd}
\cF_U \arrow[d, "i_{\cF_U}"] \arrow[r, "j_U"] & \cF \arrow[d, "i_{\cF}"] \\
\cB \times U \arrow[r, "j"]               & \cB \times V              
\end{tikzcd}
\end{equation*}

\begin{lem}
    \label{lem:localization}
    We have
    \begin{equation*}
    [Z \times V] \in \mathrm{Im}\left((i_\cF)_*\right)_\cc \quad \text{in }A^{k+r}(\cB \times V)_\cc \iff [Z \times U] \in \mathrm{Im}\left((i_{\cF_U})_*\right)_\cc \quad \text{in }A^{k+r}(\cB \times U)_\cc.
\end{equation*}
\end{lem}

\begin{proof}
    By \eqref{eq:pullback_defi} we have $j^*([Z \times V])=[Z \times U]$. By Lemma~\ref{lem:iso_pullback}, $j^*$ is an isomorphism and it is enough to prove  
    \begin{equation}
        \label{eq:image_iso}
        \mathrm{Im}\left(j^* \circ (i_\cF)_*\right) = \mathrm{Im}\left((i_{\cF_U})_*\right).
    \end{equation}
    By the flat base change formula (Theorem~\ref{thm:Fulton_properties}.4) we have 
    \begin{equation*}
        j^* \circ (i_\cF)_*=(i_{\cF_U})_* \circ j^*_U.
    \end{equation*}
    But localization (Theorem~\ref{thm:Fulton_properties}.2) tells us that $j^*_U$ is surjective, hence \eqref{eq:image_iso} holds.
\end{proof}

$[Z \times V]$ is the class of the constant family of $Z$'s parametrized by $V$. We want to replace it by a different family which lies in $\cF_U$ for some open $U \subset V$, so that the corresponding cycle belongs to $\mathrm{Im}((i_{\cF_U})_*)$. The obvious choice would be to take $U=\cO$ and consider the map 
\begin{equation*}
    \widetilde{f} : (y,h) \in Z \times H \mapsto (hy,hv) \in \cB \times \cO.
\end{equation*}
Our starting hypothesis was $Z \subset Z(\sigma_v)$ which implies $h Z \subset Z(\sigma_{hv})$. By \eqref{eq:F_descri}, this gives $\widetilde{f}(Z \times H) \subset \cF_\cO$. The issue is that the orbit map $o_v$ is not finite in general and $\widetilde{f}$ need not be proper, so that $\widetilde{f}_*([Z \times H])$ is not defined. This problem can be solved by passing to a smaller open subset.

More precisely, the orbit map $o_v : h \in H \mapsto h\cdot v \in \cO$ is smooth and surjective. By \cite[Lemma~37.38.5]{stacks}, there exists a locally closed subvariety $Y \subset H$ such that $Y \to \cO$ is dominant and étale. After restricting the target to an open subvariety $U \subset \cO$ and shrinking $Y$, we can ensure by \cite[Lemma~37.45.2]{stacks} that $o_v : Y \to U$ is finite étale. Replacing $Y$ by a connected component, we may also assume that $Y$ is irreducible. We denote by $d$ the degree of $o_v : Y \to U$. Define
\begin{equation*}
    f : (z,h) \in Z \times Y \mapsto (hz,hv) \in \cB \times U.
\end{equation*} 
This is a finite map as it first factors through the closed immersion $(z,h) \mapsto (hz,h)$ and then through the finite orbit map $\mathrm{id}_{\cB} \times o_v$. Moreover, by construction and \eqref{eq:F_descri} we have $f(Z \times Y) \subset \cF_U$. Therefore
\begin{equation}
    \label{eq:image_inclusion}
    f_*([Z \times Y]) \in \mathrm{Im}\left((i_{\cF_U})_*\right).
\end{equation}
We will be able to conclude thanks to the following lemma.

\begin{lem}
    \label{lem:rational_equality}
    We have 
    \begin{equation*}
        f_*([Z \times Y])=d [Z \times U].
    \end{equation*}
\end{lem}

\begin{proof}
    Take $u \in U$ so that we have the closed embedding $i_u : \cB \to \cB \times U$. We are in the situation of Lemma~\ref{lem:fiber} with the Cartesian square 
    \begin{equation*}
\begin{tikzcd}
(Z \times Y)_u \arrow[r] \arrow[d, "f_u"] & Z \times Y \arrow[d, "f"] \\
\cB \arrow[r, "i_u"']                      & \cB \times U               
\end{tikzcd}
    \end{equation*}
    $f$ is proper, and $Z \times Y \to \cB \times U \to U$ is flat as it is the composition of the projection $Z  \times Y \to Y$ with the finite étale orbit map $o_v : Y \to U$. Applying Lemma~\ref{lem:fiber}, we get
    \begin{equation*}
        i_u^* \circ f_*([Z \times Y])=(f_{u})_* ([(Z \times Y)_u]).
    \end{equation*}

    Because $o_v : Y \to U$ is finite étale of degree $d$, we have $h_1, \hdots, h_d \in Y$ distinct such that 
    \begin{equation*}
        (Z \times Y)_u=\bigsqcup_{i=1}^d Z \times \{h_i \}.
    \end{equation*}
    On each component $Z \times \{h_i\}$, $f_u$ is given by $z \mapsto h_i z$. Therefore, computing the pushforward by \eqref{eq:pushforward} and by invariance of classes under the action of $H$ (Corollary~\ref{cor:connected}) we get 
    \begin{equation*}
        i_u^* \circ f_*([Z \times Y])=(f_{u})_* ([(Z \times Y)_u])=\sum_{i=1}^d [h_i Z] = d[Z]=i_u^*(d [Z \times U]) \quad \text{in } A^{k+r}(\cB).
    \end{equation*}
    Since $i_u^*$ is an isomorphism by Lemma~\ref{lem:iso_pullback}, this proves the lemma.
\end{proof}

By combining \eqref{eq:image_inclusion} and Lemma~\ref{lem:rational_equality} we see that 
\begin{equation*}
    [Z \times U]=\frac{1}{d} f_*([Z \times Y]) \in \mathrm{Im}((i_{\cF_U})_*)_\cc \quad \text{in } A^{k+r}(\cB \times U)_\cc.
\end{equation*}
By Lemma~\ref{lem:localization} and the string of reformulations before, this implies that 
\begin{equation}
    \label{eq:hard_inclusion}
        (i_{Z(\sigma_v)})_*([Z]) \in c_r(\cE) \cdot A^k(\cB)_\cc.
\end{equation}
Together with the opposite inclusion from Lemma~\ref{lem:easy_inclusion}, this concludes the proof of Theorem~\ref{thm:ideal_computation}.

\subsection{From Chow classes to harmonic polynomials}
\label{subsec:iso_explicit}

We keep the notation from \S\ref{subsec:ideal_chern}. Our goal is to describe explicitly the isomorphism from \eqref{eq:coinvariant_algebra} and Proposition~\ref{prop:Chern_ring}
\begin{equation}
    \label{eq:coho_iso}
    \Phi : A^\bullet(\cB)_\cc \xrightarrow{\sim} \cH^{W}(\fa_\cc^*).
\end{equation}
Recall that the map $\mu \in X^*(A) \to c_1(\cL_\mu) \in A^1(\cB)_\cc$ from \eqref{eq:Chern_map} induces a ring morphism $S \to A^\bullet(\cB)_\cc$. Then \eqref{eq:coho_iso} is an $S$-module isomorphism for this structure.

Let $d$ be the dimension of $\cB$. The group $A^d(\cB)=A_0(\cB)$ is generated by cycles of closed points. We have the degree map $\mathrm{deg}$ which sends a finite sum $\sum_{y \in \cB} n_y [y]$ to $\sum n_y \in \zz$. Since $\cB$ is proper, it descends to a non-zero group homomorphism $\mathrm{deg} : A^d(\cB) \to \zz$ (\cite[Definition~1.4]{Fulton}). We extend it by zero to $A^\bullet(\cB)$, and by linearity to $A^\bullet(\cB)_\cc$.

For $\alpha \in A^\bullet(\cB)_\cc$, we now describe the polynomial $\Phi(\alpha) \in \cc[\fa_\cc^*]$. Since $X^*(A)$ is a lattice in $\fa^*$, it is enough to compute it there.

\begin{lem}
    \label{lem:explicit}
    There exists $\kappa \in \cc^\times$ such that for every $\alpha \in A^k(\cB)_\cc$ and $\mu \in X^*(A)$ we have 
    \begin{equation}
        \label{eq:explicit_phi}
        \Phi(\alpha)(\mu)=\frac{\kappa}{(d-k)!} \mathrm{deg}\left(\alpha \cdot c_1(\cL_\mu)^{d-k} \right).
    \end{equation}
\end{lem}

\begin{proof}
    For every $0 \leq k \leq d$, $\Phi$ induces an isomorphism $A^k(\cB)_\cc \simeq \cH^{W}(\fa^*_\cc)_{d-k}$, where $\cH^{W}(\fa^*_\cc)_{d-k}$ is the subspace of homogeneous polynomials of degree $d-k$. Since $A^d(\cB)_\cc$ is one-dimensional, there exists $\kappa \in \cc^\times$ such that $\Phi(\alpha)=\kappa \times \mathrm{deg}(\alpha)$ for $\alpha \in A^d(\cB)_\cc$. Therefore, for $\alpha \in A^k(\cB)_\cc$ and $\mu \in X^*(A)$ we have by $S$-linearity
    \begin{equation*}
        (d-k)! \Phi(\alpha)(\mu)=\partial_\mu^{d-k} \Phi(\alpha)=\Phi(\alpha \cdot c_1(\cL_\mu)^{d-k})=\kappa \times \mathrm{deg}\left(\alpha \cdot c_1(\cL_\mu)^{d-k} \right).
    \end{equation*}
\end{proof}

Let $H_1$ and $H_2$ be two connected complex reductive groups with respective Borel pairs $(A_1,B_1)$ and $(A_2,B_2)$. Let $\cB_1$ and $\cB_2$ be the corresponding flag varieties, of respective dimensions $d_1$ and $d_2$. Let $\iota : H_1 \hookrightarrow H_2$ be an injective morphism of algebraic groups such that 
\begin{equation*}
    \iota(A_1) \subset A_2, \quad \iota(B_1) \subset B_2.
\end{equation*}
Therefore, $\iota$ induces a closed immersion $\cB_1 \hookrightarrow \cB_2$ which we still denote by $\iota$. It gives rise to $\iota_* : A^{\bullet}(\cB_1) \to A^{\bullet+d_2-d_1}(\cB_2)$. By pulling back through the derivative of $\iota : A_1 \to A_2$, we also have 
\begin{equation}
    \label{eq:d_iota}
    p : \fa_{2,\cc}^* \twoheadrightarrow \fa_{1,\cc}^*, \quad p^* : \cc[\fa_{1,\cc}^*] \hookrightarrow \cc[\fa_{2,\cc}^*],
\end{equation}
i.e. $p^* P := P \circ p$. $p^*$ intertwines the actions of $\mathrm{Sym}(\fa_{1,\cc}^*)$ and $\mathrm{Sym}(\fa_{2,\cc}^*)$, i.e. $\partial_\mu (p^* P)=p^*(\partial_{p(\mu)} P)$. We have the isomorphisms $\Phi_1$ and $\Phi_2$ from \eqref{eq:coho_iso}, i.e., $\Phi_i : A^\bullet(\cB_i)_\cc \xrightarrow{\sim} \cH^{W_i}(\fa^*_{i,\cc})$.

\begin{cor}
    \label{cor:iota_explicit}
    There exists $c \in \cc^\times$ such that 
    \begin{equation}
        \label{eq:explicit_iota}
        \Phi_2 \circ \iota_*=c \times p^* \circ \Phi_1.
    \end{equation}
\end{cor}

\begin{proof}
    By definition of pushforward in \eqref{eq:pushforward}, we see that $\deg_{\cB_2}\left(\iota_*(\beta)\right)=\deg_{\cB_1}(\beta)$ for $\beta \in A_0(\cB_1)$. Let $\alpha \in A^k(\cB_1)_\cc$ with $0 \leq k \leq d_1$, and $\mu \in X^*(A_2)$. Note that $\iota_*(\alpha) \in A^{d_2-(d_1-k)}(\cB_2)_\cc$ with $d_2-(d_1-k) \geq 0$. The projection formula (Theorem~\ref{thm:Fulton_properties}.1) and Lemma~\ref{lem:explicit} imply that
    \begin{equation*}
        \Phi_2\left(\iota_*(\alpha)\right)(\mu)=\frac{\kappa_2}{(d_1-k)!}\deg_{\cB_1}\left(\alpha \cdot (\iota^*(c_1( \cL_\mu)))^{d_1-k}\right).
    \end{equation*}
    By \eqref{eq:pull_back_VB} we have $\iota^*(c_1(\cL_\mu))=c_1( \iota^* \cL_\mu)$. Since the $B_2$-character $\mu$ pulls back to $B_1$ as $p(\mu)$, we see that $\iota^* \cL_\mu \simeq \cL_{p(\mu)}$. We now conclude by Lemma~\ref{lem:explicit} again that \eqref{eq:explicit_iota} holds with $c=\kappa_2/\kappa_1$.
\end{proof}

\section{Spherical functions and relevant Arthur parameters}
\label{sec:supp}

In this section, we take $(\textbf{X},\cL_\Psi)$ as in \S\ref{sec:preliminaries}. We will always assume that it satisfies the unramified Assumption~\ref{ass:unram} and that $V_X'$ satisfies Assumption~\ref{ass:V_X}. In \S\ref{subsec:rel_modules}, we use the results of \S\ref{sec:VB} to show that relevance of an Arthur parameter $\psi$ implies that $p^*(\Omega_X(s))$ lies in the $\cc[\Lambda]$-module generated by $\Omega_G(t_\psi)$. In \S\ref{subsec:inc_exp} we prove the converse if $\mathrm{Cone}(\check{\Phi}_X^+)=\cC_X$, and in \S\ref{subsec:inclusion_exp} if $\psi$ is regular.

\subsection{Relevance implies inclusion of modules}
\label{subsec:rel_modules}

In \S\ref{subsec:rel_modules}, we fix $\psi$ a relevant Arthur parameter. By Proposition~\ref{prop:unram_rel}, there exists $t \in \mathrm{Sat}_X^{-1}(t_\psi)$ with $t=\delta_{(X)}^{1/2} s$ such that $\mu(V_{X,s}) \cap \check{\fg}_t^\circ \neq \emptyset$. Up to conjugating $\psi$, we can and will assume that $t=t_\psi$. 

\subsubsection{Comparison of Chern classes}

Write $\check{G}_{X,s}$ and $\check{G}_t$ for the identity components of the centralizers of $s$ and $t$ in $\check{G}_X$ and $\check{G}$ respectively. We use the same notation as in \S\ref{sec:VB} for their Borel subgroups, flag varieties, vector bundles and so on with a subscript $X$ for objects associated with $\check{G}_{X,s}$. We warn the reader that $\check{\fg}_t$ is not the Lie algebra of $\check{G}_t$, but the Vogan variety from Definition~\ref{def:vogan}. Since $\delta_{(X)}^{1/2}$ centralizes $\check{G}_X$, the embedding $\iota : \check{G}_X \hookrightarrow \check{G}$ restricts to $\iota : \check{G}_{X,s} \hookrightarrow \check{G}_t$. Moreover, by definition $\iota$ sends $\check{A}_X$ into $\check{A}$ and by Corollary~\ref{cor:Borel_inclusion} it also sends $\check{B}_{X,s}^-$ into $\check{B}_t^-$. We therefore obtain a closed immersion 
\begin{equation*}
    \iota : \cB_{X,s} \hookrightarrow \cB_t.
\end{equation*}
On the $X$-side, we have the homogeneous vector bundle $\cE_{X,s}=\check{G}_{X,s} \times ^{\check{B}_{X,s}^-} (V_{X,s}/V_{X,s}^-) \to \cB_{X,s}$ from \eqref{eq:hom_VB}. Set $\check{\fg}_t^-:=\check{\fg}_t \cap \check{\fn}^-$. Consider the bundle 
\begin{equation*}
    \cE_t:= \check{G}_t \times^{\check{B}_t^-} (\check{\fg}_t / \check{\fg}_t^-) \longrightarrow \cB_t.
\end{equation*}
By Example~\ref{ex:McDo}, this is exactly the vector bundle recording the $t$ exponent of the Macdonald function associated to the group variety $\bfG \backslash \bfG \times \bfG$. We write $c_{\mathrm{top}}(\cE_{X,s}) \in A^\bullet(\cB_{X,s})_\cc$ and $c_{\mathrm{top}}(\cE_{t}) \in A^\bullet(\cB_{t})_\cc$ for their top Chern classes.

For both bundles, we introduced certain global sections $\sigma_v$ in $H^0(\cB_{X,s},\cE_{X,s})$ and $H^0(\cB_t,\cE_t)$, respectively for $v \in V_{X,s}$ and $v \in \check{\fg}_t$. Their zero loci were denoted by $Z(\sigma_v)$. By Lemma~\ref{lem:fixed_points_linear} we have $\mu(V_{X,s}) \subset \check{\fg}_t$. 

\begin{lem}
    \label{lem:zero_inclusion}
    For every $v \in V_{X,s}$, we have 
    \begin{equation*}
        \iota(Z(\sigma_v)) \subset Z(\sigma_{\mu(v)}).
    \end{equation*}
\end{lem}

\begin{proof}
    Let $g \check{B}_{X,s}^- \in Z(\sigma_v)$. By \eqref{eq:zero_locus}, we have $g^{-1} v \in V_{X,s}^-$. By equivariance of $\mu$ (Lemma~\ref{lem:moment_map}) and because $\mu(V_X^-) \subset \check{\fn}^-$ (Lemma~\ref{lem:stable_borel}), we see that $\mathrm{Ad}(\iota(g)^{-1})\mu(v)=\mu(g^{-1} v) \in \check{\fg}_t^-$. By \eqref{eq:zero_locus} again this means that $\iota(g) \check{B}_{t}^- \in Z(\sigma_{\mu(v)})$.
\end{proof}

We now make use of our relevance assumption on $\psi$. By Proposition~\ref{prop:unram_rel}, we know that $\mu(V_{X,s}) \cap \check{\fg}_t^\circ \neq \emptyset$. This allows us to choose $v \in V_{X,s}$ in general position with $\mu(v) \in \check{\fg}_t^\circ$. We then know by Lemma~\ref{lem:top_chern_compute} that the classes of their zero loci compute the top Chern classes of $\cE_{X,s}$ and $\cE_t$. Moreover, $\check{\fg}_t$ has an open orbit $\check{\fg}_t^\circ$ which lets us input the machinery of \S\ref{subsec:ideal_chern} and compare $\iota_* c_{\mathrm{top}}(\cE_{X,s})$ and $c_{\mathrm{top}}(\cE_t)$ in $A^\bullet(\cB_t)_\cc$. We record the final outcome in the following proposition.

\begin{prop}
    \label{prop:chern_compare}
    We have 
    \begin{equation*}
        \iota_*(c_{\mathrm{top}}(\cE_{X,s})) \in c_{\mathrm{top}}(\cE_t) \cdot A^\bullet(\cB_t)_\cc.
    \end{equation*}
\end{prop}

\begin{proof}
    By Proposition~\ref{prop:unram_rel}, the Zariski open subset $\mu^{-1}(\check{\fg}_t^\circ)$ of $V_{X,s}$ is non-empty. Take $v$ in general position inside. By Lemma~\ref{lem:top_chern_compute}, we have $[Z(\sigma_v)]= c_{\mathrm{top}}(\cE_{X,s})$. By Lemma~\ref{lem:zero_inclusion}, we see that 
    \begin{equation*}
        \iota_*(c_{\mathrm{top}}(\cE_{X,s})) \in \mathrm{Im}\left((i_{Z(\sigma_{\mu(v)})})_* : A^\bullet(Z(\sigma_{\mu(v)}))_\cc \to A^{\bullet +r}(\cB_t)_\cc \right),
    \end{equation*}
    where $r$ is the rank of $\cE_t$. By Theorem~\ref{thm:ideal_computation}, since $\mu(v) \in \check{\fg}_t^\circ$ the open $\check{G}_t$-orbit in $\check{\fg}_t$, we know that this image is equal to $c_{\mathrm{top}}(\cE_t) \cdot A^\bullet(\cB_t)_\cc$, which proves the proposition.
\end{proof}

\subsubsection{Comparison of unramified functions}

We now draw consequences from Proposition~\ref{prop:chern_compare} for the unramified functions $\Omega_X(s)$ and $\Omega_G(t)$, the latter being the Macdonald function associated to the group case. We regard them as functions on $\Lambda_X^-$ and $\Lambda^-$. In \S\ref{subsubsec:sing_param}, we observed that they were restrictions of polynomial-exponential functions on $\Lambda_X$ and $\Lambda$, which we still denote by $\Omega_X(s)$ and $\Omega_G(t)$ respectively as their restriction to $\Lambda_X^-$ and $\Lambda^-$ determine them. Moreover, for each $w \in W_X$ (resp. $w \in W$) we denote by $P_{X,ws} \in \cc[\fa_{X,\cc}]$ the polynomial from \eqref{eq:omega_poly_exp} for $\Omega_X(s)$ (resp. $P_{G,wt} \in \cc[\fa_\cc]$ for $\Omega_G(t)$). 

The map $\iota$ gives rise to $p: \fa_\cc \to \fa_{X,\cc}$ and to its pullback $p^* : \cc[\fa_{X,\cc}] \to \cc[\fa_\cc]$. We have an action of $\cc[\Lambda]$ by translations on the space of functions on $\Lambda$. Finally, recall that we have the morphism $n : W_X \to W$ from Proposition~\ref{prop:W_existence}. We have the direct reformulation of Proposition~\ref{prop:chern_compare} for the polynomials $P_{X,ws}$ and $P_{G,wt}$.

\begin{lem}
    \label{lem:poly_module}
    For every $w \in W_X$ we have 
    \begin{equation}
        \label{eq:poly_module}
        p^*(P_{X,ws}) \in \cc[\Lambda] \cdot P_{G,n(w)t}.
    \end{equation}
\end{lem}

\begin{proof}
    Since $n(w)t=\delta_{(X)}^{1/2} ws$ by Proposition~\ref{prop:W_existence} and $\mu$ is equivariant by Lemma~\ref{lem:moment_map}, it is enough to prove \eqref{eq:poly_module} for $w=1$. We can translate the inclusion of Proposition~\ref{prop:chern_compare} to the space of harmonic polynomials thanks to Corollary~\ref{cor:iota_explicit}. Moreover, we know that the Chern classes $c_{\mathrm{top}}(\cE_{X,s})$ and $c_{\mathrm{top}}(\cE_t)$ become respectively $P_{X,s}$ and $P_{G,t}$, up to invertible elements. Since $p^*$ intertwines the action of the symmetric algebras, Proposition~\ref{prop:chern_compare} translates to
    \begin{equation*}
        p^*(P_{X,s}) \in \mathrm{Sym}(\fa_\cc) \cdot P_{G,t}.
    \end{equation*}
    By Lemma~\ref{lem:symmetric_action}, $\mathrm{Sym}(\fa_\cc)$ and $\cc[\Lambda]$ generate the same cyclic modules, which proves \eqref{eq:poly_module}.
\end{proof}

To upgrade the comparison between the polynomials $P_{X,ws}$ and $P_{G,n(w)t}$ to one between $\Omega_{X}(s)$ and $\Omega_{G}(t)$, we use a variation of the Chinese remainder theorem.

\begin{lem}
    \label{lem:chinese}
    Let $F$ be a polynomial exponential function on $\Lambda$ of the form $F=\sum_{i=1}^n \chi_i Q_i$, where the $\chi_i$ are distinct characters of $\Lambda$ and the $Q_i$ are polynomials. Then 
    \begin{equation*}
        \cc[\Lambda] \cdot F = \bigoplus_{i=1}^n \chi_i \times (\cc[\Lambda] \cdot Q_i).
    \end{equation*}
\end{lem}

\begin{proof}
    For each $i$, let $\fm_i$ be the maximal ideal of $\cc[\Lambda]$ corresponding to $\chi_i$. If we let $\lambda_1, \hdots, \lambda_k$ be a basis of $\Lambda$, $\fm_i$ is generated by the $T_{\lambda_j}-\chi_i(\lambda_j)$. In particular, there exists $N>0$ such that $\fm_i^N \cdot \chi_i Q_i=0$. The ideals $\fm_i^N$ are pairwise comaximal, so by the Chinese remainder theorem for each $i$ there exists $e_i \in \cc[\Lambda]$ which acts by $1$ on $\chi_i Q_i$ and $0$ on each $\chi_j Q_j$ for $j \neq i$. This concludes the proof as $\cc[\Lambda] \cdot \chi_i Q_i=\chi_i \times \cc[\Lambda] \cdot Q_i$.
\end{proof}

We still write $p^*$ for the pullback of a function on $\Lambda_X$ to $\Lambda$ via $p$.

\begin{theorem}
    \label{thm:module_compare}
    Let $\psi$ be an unramified Arthur parameter for $G$. If $\psi$ is relevant, then there exists $t=\delta_{(X)}^{1/2} s \in \mathrm{Sat}^{-1}_X(t_\psi)$ such that 
    \begin{equation*}
        p^*\left(\Omega_X(s)\right) \in \cc[\Lambda] \cdot \Omega_G(t).
    \end{equation*}
\end{theorem}

\begin{proof}
    We have $\delta_{(X)}=\delta_B \delta_{P(X)}^{-1}$ by \eqref{eq:delta_(X)}. The theorem is now a direct consequence of the expressions for $\Omega_{X}(s)$ and $\Omega_G(t)$ in \eqref{eq:omega_poly_exp}, together with Lemmas~\ref{lem:poly_module} and \ref{lem:chinese}.
\end{proof}

\subsection{Inclusion of exponents implies relevance: comparison of cones}
\label{subsec:inc_exp}

Our goal is now to prove that the converse of Theorem~\ref{thm:module_compare} holds under certain conditions, either on $\bfX$ in \S\ref{subsec:inc_exp} or on $\psi$ in \S\ref{subsec:inclusion_exp}. The starting point is the following observation. Let $\psi$ be an unramified Arthur parameter, and take $t \in \mathrm{Sat}_X^{-1}(t_\psi)$ written as $t=\delta_{(X)}^{1/2} s$ with $s \in \check{A}_X$. Then, if $p^*\left(\Omega_X(s)\right) \in \cc[\Lambda] \cdot \Omega_G(t)$, we have $\Exp_X(t) \subset \Exp_G(t)$. Our objective is to prove that this implies relevance of $\psi$. The strategy is to compare the weights of $V_X^-$ with those of $\check{\fn}^-$ which, as explained in Example~\ref{ex:McDo}, is the negative space in the group case. They are respectively controlled by the cones $\cC_X$ and $\mathrm{Cone}(p(\check{\Phi}^+))$, so this comparison is exactly what the assumption $\mathrm{Cone}(\check{\Phi}_X^+) =\mathrm{Cone}(p(\check{\Phi}^+))= \cC_X$ will supply. We can then use our reformulation of the relevance condition in terms of one-parameter subgroups from \S\ref{subsec:rel_orbits}.

\begin{theorem}
    \label{thm:exp_rel_cone}
    Assume that $\mathrm{Cone}(\check{\Phi}_X^+) = \cC_X$. Let $\psi$ be an unramified Arthur parameter. If there exists $t \in \mathrm{Sat}_X^{-1}(t_\psi)$ such that $\Exp_X(t) \subset \Exp_G(t)$, then $\psi$ is relevant.
\end{theorem}

\begin{proof}
    We prove the contraposite. Assume that $\psi$ is not relevant and take $t=\delta_{(X)}^{1/2} s \in \mathrm{Sat}_X^{-1}(t_\psi)$. Then by Proposition~\ref{prop:half_rel} there exists $\lambda \in \check{\fa}_X$ such that $\check{G}_{X,s} \cdot V_{X,s}[\lambda>0] =V_{X,s}$ and $\check{\fg}_t^\circ \cap \check{\fg}_t[\lambda \geq 0] = \emptyset$. Since $W_X$ acts transitively on the Weyl chambers, take $w \in W_X$ such that $w \lambda$ is antidominant with respect to $\check{\Phi}_X^+$. By conjugating, and since $w \delta_{(X)}^{1/2}=\delta_{(X)}^{1/2}$, we obtain
    \begin{equation}
        \label{eq:two_eqs}
        \check{G}_{X,ws} \cdot V_{X,ws}[w\lambda>0] =V_{X,ws}, \quad \text{and} \quad \check{\fg}_{wt}^\circ \cap \check{\fg}_{wt}[w\lambda \geq 0] = \emptyset.
    \end{equation}
    By Lemma~\ref{lem:cone_inclusion}, our assumption gives $\mathrm{Cone}(\check{\Phi}_X^+) = \mathrm{Cone}(p(\check{\Phi}^+))=\cC_X$. So we have 
    \begin{equation*}
        -\cC_X \subset \{w \lambda \geq 0\}, \quad \text{and} \quad -\mathrm{Cone}(p(\check{\Phi}^+))\subset \{w \lambda \geq 0\}.
    \end{equation*}
    By \eqref{eq:Theta-}, all the weights of $V_X$ belong to $\cC_X \cup (-\cC_X)$. By \eqref{eq:negative_cone}, we obtain 
     \begin{equation*}
        V_X[w \lambda > 0] \subset V_X^-, \quad \text{and} \quad \check{\fn}^- \subset \check{\fg}[w \lambda \geq 0].
    \end{equation*}
    Therefore, \eqref{eq:two_eqs} implies that 
    \begin{equation*}
        \check{G}_{X,ws} \cdot V_{X,ws}^-=V_{X,ws}, \quad \check{\fg}_{wt}^\circ \cap \check{\fn}^-=\emptyset.
    \end{equation*}
    By Corollary~\ref{cor:exp} and Example~\ref{ex:McDo}, we conclude that $wt \in \Exp_X(t) \setminus \Exp_G(t)$, as claimed.
\end{proof}

\subsection{Inclusion of exponents implies relevance: regular parameters}
\label{subsec:inclusion_exp}

We now prove that the converse of Theorem~\ref{thm:module_compare} also holds without the $\mathrm{Cone}(\check{\Phi}_X^+) = \mathrm{Cone}(p(\check{\Phi}^+)) = \cC_X$ assumption, but if we restrict ourselves to regular parameters. Our goal is again to show $\Exp_X(t) \subset \Exp_G(t)$ implies that $\psi$ is relevant.

\subsubsection{A necessary condition for nonrelevance}
\label{subsubsec:rel_cri_reg}

Throughout \S\ref{subsubsec:rel_cri_reg}, we fix a regular $\psi$. Our goal is to exhibit an explicit consequence of the non-relevance of $\psi$ for the action of $\check{\fg}_X$ on $V_X$ using the reformulations from \S\ref{subsec:linear_relevance}. We assume that $t=t_\psi$ can be written as $t=\delta_{(X)}^{1/2} s$ with $s \in \check{A}_X$. We study the implications of the assumption $\mu(V_{X,s}) \cap \check{\fg}_t^\circ = \emptyset$ under the regularity hypothesis.

For every root $\check{\beta} \in \check{\Phi}$, we write $\mu_{\check{\beta}}$ for $\mathrm{pr}_{\check{\beta}} \circ \mu$. After choosing an identification $\check{\fg}_{\check{\beta}}$ with $\cc$, $\mu_{\check{\beta}}$ becomes a polynomial on $V_{X,s}$. The next lemma crucially uses the regularity assumption.

\begin{lem}
    \label{lem:beta_given}
    Assume that $\mu(V_{X,s}) \cap \check{\fg}_t^\circ = \emptyset$. Then there exists $\check{\beta} \in \check{\Phi}$ such that $e^{\check{\beta}}(t)=q$ and $\mu_{\check{\beta}}=0$ on $V_{X,s}$.
\end{lem}

\begin{proof}
    Write $\check{\fg}_t=\oplus_{e^{\check{\beta}}(t)=q} \check{\fg}_{\check{\beta}}$. Since $Z_{\check{G}}(t)^\circ=\check{A}$, the open orbit is
    \begin{equation}
        \label{eq:open_orbit}
        \check{\fg}^\circ_t=\left\{ Y \in \check{\fg}_t, \; \big| \; \mathrm{pr}_{\check{\beta}}(Y) \neq 0, \quad \text{for all } e^{\check{\beta}}(t)=q \right\},
    \end{equation}
    Therefore,
    \begin{equation*}
        \mu(V_{X,s}) \cap \check{\fg}_t^\circ=\emptyset \iff \prod_{e^{\check{\beta}}(t)=q} \mu_{\check{\beta}} = 0 \text{ on } V_{X,s}.
    \end{equation*}
    Because $\cc[V_{X,s}]$ is an integral domain, $\mu(V_{X,s}) \cap \check{\fg}_t^\circ = \emptyset$ gives us a $\check{\beta}$ such that $\mu_{\check{\beta}}=0$.
\end{proof}

This has the following representation-theoretic consequence. 

\begin{lem}
    \label{lem:gimme_gamma}
    Assume that $\mu(V_{X,s}) \cap \check{\fg}_t^\circ = \emptyset$. Then there exists $\gamma \in \Phi_X$ such that $e^{\check{\gamma}}(s)=q$, $\gamma^\wedge=\{\check{\beta}\}$ for some $\check{\beta} \in \check{\Phi}$ and 
    \begin{equation}
        \label{eq:root_action}
            (\check{\fg}_{X})_{-\check{\gamma}} . V_{X,s}=0.    
    \end{equation}
\end{lem}

\begin{proof}
    Take $\check{\beta}$ given by Lemma~\ref{lem:beta_given}. Recall that we defined the map $F : (g,v)\in Z_{\check{G}}(t) \times V_{X,s} \mapsto \mathrm{Ad}(g)\mu(v) \in \check{\fg}_t$ in \eqref{eq:F_defi}. For $a \in \check{A}$ and $v \in V_{X,s}$, we have by Lemma~\ref{lem:beta_given} 
    \begin{equation*}
        \mathrm{pr}_{\check{\beta}}(F(a,v))=e^{\check{\beta}}(a) \mu_{\check{\beta}}(v)=0.
    \end{equation*}
    Since $t$ is regular, $Z_{\check{G}}(t)^\circ=\check{A}$. By differentiating at $(1,v)$, we conclude that 
    \begin{equation*}
        \mathrm{pr}_{\check{\beta}} \circ d_{(1,v)} F=0.
    \end{equation*}

    Since $\check{\fg}_{-\check{\beta}}$ pairs non-trivially only with $\check{\fg}_{\check{\beta}}$, this implies that $\check{\fg}_{-\check{\beta}} \subset \mathrm{im}(d_{(1,v)} F)^\perp$, where the orthogonal complement is taken in $\check{\fg}[t=q^{-1}]$ (which contains $\check{\fg}_{-\check{\beta}}$ since $e^{\check{\beta}}(t)=q$). By Lemma~\ref{lem:ortho_compute}, we deduce that 
    \begin{equation*}
        \check{\fg}_{-\check{\beta}} \subset Z_{\check{\fg}_X}(v)[s=q^{-1}], \quad v \in V_{X,s}.
    \end{equation*}
    This immediately gives $\check{\fg}_{-\check{\beta}} \subset \check{\fg}_X$ and $\check{\fg}_{-\check{\beta}} \cdot V_{X,s}=\{0\}$. By Lemma~\ref{lem:d_image}, the first condition implies that there exists $\gamma \in \Phi_X$ such that $\gamma^\wedge=\{\check{\beta}\}$, and in particular $\check{\fg}_{-\check{\beta}}=(\check{\fg}_X)_{-\check{\gamma}}$. Finally, Lemma~\ref{lem:d_image} tells us that $e^{\check{\gamma}}(s)=e^{\check{\beta}}(t)=q$, which concludes the proof of the lemma.
\end{proof}

\subsubsection{Proof of the converse}

We can now prove the converse of Theorem~\ref{thm:module_compare} under the regularity assumption. We start with an elementary lemma on representations of reductive groups.

\begin{lem}
    \label{lem:reflection}
    Let $s \in \check{A}_X$ such that $V_{X,s} \subset V_{X}^-$ and let $\check{\gamma} \in \check{\Phi}_X^-$. Then 
    \begin{equation*}
         (\check{\fg}_X)_{-\check{\gamma}}.V_{X,s}=0 \implies s_{\gamma}.V_{X,s} \subset V_X^-.
    \end{equation*} 
\end{lem}

\begin{proof}
    Let $\dot{s}_\gamma$ be a representative of $s_\gamma$ in the rank-one subgroup of $\check{G}_X$ associated with $\check{\gamma}$. Since $V_{X,s}$ is $\check{A}_X$-stable, it suffices to show that if $v \in V_{X,s}$ is a nonzero weight vector of weight $\lambda \in \Lambda_X$, then $\dot{s}_{\gamma} \cdot v \in V_X^-$. Let $X_{\check{\gamma}}$ be a non-zero element in the one-dimensional space $(\check{\fg}_X)_{\check{\gamma}}$. We now consider the $\mathfrak{sl}_2$-subalgebra of $\check{\fg}_X$ generated by $(\check{\fg}_X)_{\pm \check{\gamma}}$, and the $\mathfrak{sl}_2$-submodule of $V_X$ generated by $v$. Since $(\check{\fg}_X)_{- \check{\gamma}} v=0$, it is an irreducible $\mathfrak{sl}_2$-module of highest weight $k:=-\langle \lambda,\gamma \rangle$ (see \cite[\S 7.2]{Hum}). Its highest-weight line is generated by $v$, and its lowest by $X_{\check{\gamma}}^k .v$. Since $\dot{s}_\gamma$ exchanges them, we conclude that $\dot{s}_{\gamma}.v=c X_{\check{\gamma}}^k .v$ for some $c \neq 0$. But $V_X^-$ is stable under $X_{\check{\gamma}} \in \check{\fn}_X^-$ by Lemma~\ref{lem:stable_borel}, hence $\dot{s}_{\gamma}.v \in V_X^-$. 
\end{proof}

\begin{theorem}
    \label{thm:psi_reg_conv}
    Let $\psi$ be a regular unramified Arthur parameter. Assume that there exists $t \in \mathrm{Sat}_X^{-1}(t_\psi)$ such that $\Exp_X(t) \subset \Exp_G(t)$. Then $\psi$ is relevant.
\end{theorem}

\begin{proof}
    Note that $\Exp_X(t)$ is not empty as $\Omega_X(s,x_0)=1$. By conjugating, we may assume that $t=t_\psi \in \Exp_X(t) \cap \Exp_G(t)$. Write $t=\delta_{(X)}^{1/2}s$. Since $\delta_{(X)}^{1/2}$ commutes with $\check{G}_X$ we have $\iota(\check{G}_{X,s}) \subset \check{G}_t=\check{A}$. So $\check{G}_{X,s}$ is a torus containing the maximal torus $\check{A}_X$, and therefore $\check{G}_{X,s}=\check{A}_X$. The description of the exponents from Corollary~\ref{cor:exp} simplifies to 
    \begin{equation*}
        V_{X,s} \subset V_X^-, \quad \text{and} \quad \check{\fg}_t \subset \check{\fn}^-,
    \end{equation*}
    where we use Example~\ref{ex:McDo} for the group case. 

    Assume for contradiction that $\psi$ is not relevant. Then by Proposition~\ref{prop:unram_rel} we have $\mu(V_{X,s}) \cap \check{\fg}_t^\circ = \emptyset$, and by Lemma~\ref{lem:gimme_gamma} there exists $\gamma \in \Phi_X$ with $e^{\check{\gamma}}(s)=q$ and $(\check{\fg}_X)_{-\check{\gamma}} \cdot V_{X,s}=0$. Moreover, writing $\gamma^\wedge=\{\check{\beta}\}$, since $e^{\check{\gamma}}(s)=e^{\check{\beta}}(t)=q$ we have $\check{\fg}_{\check{\beta}} \subset \check{\fg}_t \subset \check{\fn}^-$ and therefore $\gamma \in \Phi_X^-$ by Corollary~\ref{cor:wedge}. Therefore, by Lemma~\ref{lem:reflection} we obtain 
    \begin{equation*}
        V_{X,s_\gamma s}=s_{\gamma} \cdot V_{X,s} \subset V_X^-,
    \end{equation*}
    i.e. $n(s_\gamma) t \in  \Exp_X(t)$ by Corollary~\ref{cor:exp}. But since $n(s_\gamma) \check{\beta} \in (s_\gamma \gamma)^\wedge=(- \gamma)^\wedge$ by Lemma~\ref{lem:gamma^wedge}, we have $n(s_\gamma) \check{\beta} \in \check{\Phi}^+$ by Corollary~\ref{cor:wedge} and therefore
    \begin{equation*}
        \check{\fg}_{n(s_\gamma) \check{\beta}} \subset \check{\fg}_{n(s_\gamma) t} \cap \check{\fn}.
    \end{equation*} 
    In particular, $\check{\fg}_{n(s_\gamma) t} \not\subset \check{\fn}^-$ and therefore $n(s_\gamma) t \notin \Exp_G(t)$ by Corollary~\ref{cor:exp}. This contradicts the assumption that $\Exp_X(t) \subset \Exp_G(t)$, and hence $\psi$ must be relevant.
\end{proof}

\section{Distinction and relevance}
\label{sec:applications}

We fix $(\textbf{X},\cL_{\Psi})$ as in \S\ref{sec:preliminaries}. We assume throughout \S\ref{sec:applications} that it satisfies the unramified Assumption~\ref{ass:unram}. The goal of this section is to use our previous results to study distinguished representations. 
\begin{defi}
    Let $\pi$ be a smooth representation of $G$. We say that $\pi$ is distinguished if the space $\Hom_G(\pi,C^\infty(X,\cL_\Psi))$ is non-zero. Since $X \simeq H \backslash G$ by Remark~\ref{rem:one_orbit}, this is equivalent by Frobenius reciprocity to $\Hom_H(\pi,\Psi)\neq 0$.
\end{defi}

In \S\ref{subsec:harmonic}, we introduce asymptotic maps and in particular the deepest one $e_\emptyset^*$. In \S\ref{subsec:harmo}, we recall some results of \cite{DHS} on the spectrum of $C^\infty(X,\cL_\Psi)$ under certain hypotheses on $(\bfX,\cL_\Psi)$, which we record in Assumption~\ref{ass:DHS}. In \S\ref{subsec:relevance_distinction_symmetric}, we prove that relevance implies distinction after applying the deepest asymptotics, and that this can be lifted to actual distinction under Assumption~\ref{ass:DHS}. In \S\ref{subsec:dist_implies_rel}, we prove that the converse holds for arbitrary $(\bfX,\cL_\Psi)$ provided that $\mathrm{Cone}(\check{\Phi}_X^+) = \cC_X$ or that $\psi$ is regular.

\subsection{Harmonic analysis on spherical varieties}
\label{subsec:harmonic}

We first recall some constructions related to harmonic analysis on spherical varieties. The constructions recalled here are not specific to the unramified setting, but we retain our standing assumptions for convenience. We first deal with the case where $\bfX$ is a variety, and explain the modifications needed for the Whittaker case in \S\ref{subsubsec:harmo_whittaker}.

\subsubsection{Asymptotic maps}
\label{subsubsec:asymptotic_maps}

We sketch the definition of the asymptotic maps $e_\Theta^*$ from \cite{SV}. We will only need the precise construction for the deepest asymptotics $\Theta=\emptyset$, which will be the content of \S\ref{subsubsec:deepest_asympto}. For the details in the general case, we refer the reader to \cite[\S 3.7.3]{BP25}.

To each $\Theta \subset \Delta_X$, \cite[\S 2.4]{SV} associates a \emph{boundary degeneration} $\textbf{X}_\Theta$ which is again a $\textbf{G}$-spherical variety. By \cite[Lemma~2.7.1]{SV}, $\textbf{X}_\Theta$ is parabolically induced along a negative parabolic $\bfP_\Theta^-$ from a spherical variety $\textbf{X}_\Theta^L$ of its standard Levi subgroup $\textbf{L}_\Theta$. 

For every $\Theta \subset \Delta_X$, a notion of \emph{smooth asymptotic map} is introduced by \cite[Theorem~5.1.1]{SV}. This is a $G$-equivariant map 
\begin{equation*}
     e_\Theta : C_c^\infty(X_\Theta) \to C_c^\infty(X).
\end{equation*}
It is characterized by the requirement that $f$ and $e_\Theta(f)$ must coincide under a suitable identification of neighbourhoods of $\Theta$-infinity in $X_\Theta$ and $X$ by an exponential map $\exp_\Theta$, whenever $f$ is supported sufficiently close to $\Theta$-infinity (see \cite[\S 3.7]{BP25}). Although their characterization always makes sense, these maps are not known to exist in general. However, they exist if $\bfX$ is wavefront and if $Z(\bfG)^\circ \to \mathrm{Aut}_\bfG(\bfX)^\circ$ is surjective by \cite[Theorem~5.1.1]{SV}. We will also show in Lemma~\ref{lem:empty_asympto} below that $e_\emptyset$ exists without the wavefront assumption.

If $\Theta \supset \Omega$, we can apply the construction to $\textbf{X}_\Theta$, provided that the corresponding asymptotic maps exist. We denote by $e_\Omega^\Theta : C_c^\infty(X_\Omega) \to C_c^\infty(X_\Theta)$ the $\Omega$-map for $\textbf{X}_\Theta$. 

If we assume that $X$ admits a $G$-eigenmeasure (which is part of the unramified Assumption~\ref{ass:unram}), then so do all the $X_\Theta$ by \cite[Proposition~4.2.1]{SV} with the same eigencharacter of $G$. Integration gives a non-degenerate pairing between $C_c^\infty(X_\Theta)$ and $C^\infty(X_\Theta)$. If $e_\Theta$ exists, we have the $G$-equivariant adjoint map
\begin{equation*}
    e^*_\Theta : C^\infty(X) \to C^\infty(X_\Theta).
\end{equation*}

\subsubsection{Deepest asymptotics}
\label{subsubsec:deepest_asympto}

We now focus on the $\Theta=\emptyset$ case. We start by describing the boundary degeneration $\Theta=\emptyset$.

\begin{lem}
    \label{lem:empty_boundary}
    We have $\bfP_\emptyset=\bfP(X)$, and 
    \begin{equation}
    \label{eq:empty_descri}
        \textbf{X}_\emptyset^L \simeq \textbf{A}_X, \quad \textbf{X}_\emptyset \simeq \textbf{A}_X \times^{\textbf{P}(X)^-} \textbf{G},
    \end{equation}
    where the action of $\textbf{L}(X)$ is via $\textbf{A}_X \simeq \textbf{L}(X) / (\textbf{L}(X) \cap \textbf{H})$. Denote by $x_\emptyset$ the image of $(1,1)$ in $\bfX_\emptyset$. At the level of $F$-points, this gives 
    \begin{equation}
    \label{eq:empty_points}
        X_\emptyset \simeq A_X \times^{P(X)^-} G, \quad X_\emptyset=x_\emptyset \cdot G.
    \end{equation}
\end{lem}

\begin{proof}
    The equality $\bfP_\emptyset=\bfP(X)$ follows from \cite[Lemma~2.7.1]{SV}. According to the discussion after \cite[Lemma~2.7.1]{SV}, $\textbf{X}_{\emptyset}^L \simeq \textbf{X}_\emptyset^\circ / \textbf{U}(X)$. Moreover, by \cite[(2.5)]{SV} we have a $\textbf{B}$-equivariant isomorphism $\textbf{X}_\emptyset^\circ \simeq \textbf{X}^\circ$ and therefore $\textbf{X}_{\emptyset}^L \simeq \textbf{X}^\circ / \textbf{U}(X)$. By \cite[Theorem~2.3.4]{SV} restricted to the open orbit we have $\textbf{X}^\circ \simeq \textbf{A}_X \times \textbf{U}(X)$. This proves \eqref{eq:empty_descri}.

    To pass to $F$-points, consider the projection $p : \textbf{X}_\emptyset \to \textbf{P}(X)^- \backslash \textbf{G}$. Since $\textbf{P}(X)^-$ is a parabolic subgroup, we have $(\textbf{P}(X)^- \backslash \textbf{G})(F)=P(X)^- \backslash G$ by \cite[Theorem~25.9]{Milne17}. In particular, every $F$-point of $\bfP(X)^- \backslash \bfG$ admits a representative in $G$, and the fiber of $p$ over it is isomorphic over $F$ to $\textbf{A}_X$.  This proves that $X_\emptyset \simeq A_X \times^{P(X)^-} G$. Finally, since $A \to A_X$ is surjective by Lemma~\ref{lem:torus_inclusion}, $P(X)^-$ acts transitively on $A_X$ and hence $X_\emptyset=x_\emptyset \cdot G$.
\end{proof}

For the deepest boundary degenerations, the asymptotic maps are always well-defined.

\begin{lem}
    \label{lem:empty_asympto}
    $e_\emptyset$ and $e_\emptyset^*$ always exist.
\end{lem}

\begin{proof}
    By \cite[Lemma~3.26]{BP25} and \cite[Theorem~3.30]{BP25}  $e_\emptyset$ is defined if $\bfX_\emptyset$ is parabolically induced from a central spherical variety (see \cite[\S 3.6.2]{BP25}). By \eqref{eq:empty_descri} this amounts to checking that the natural map $\bfL(X) \to \bfL(X)/(\bfL(X) \cap \bfH) \simeq \bfA_X$ restricts to a surjective map of tori $Z(\bfL(X))^\circ \twoheadrightarrow \mathrm{Aut}_{\bfL(X)}(\bfA_X)^\circ \simeq \bfA_X$. But this is true as $\bfL(X)=Z(\bfL(X))^\circ [\bfL(X),\bfL(X)]$ and $[\bfL(X),\bfL(X)] \subset \bfH$. 
\end{proof}

We precisely describe the condition characterizing $e_\emptyset^*$. To do this, we exhibit an exponential map in the sense of \cite[\S 3.7.3]{BP25}. For $\lambda \in \Lambda_X$, set $x_{\emptyset,\lambda}:=x_\emptyset \cdot \varpi^\lambda \in X_\emptyset$. For $C \leq 0$, consider 
\begin{equation*}
    N_C=\bigsqcup_{\lambda \in \Lambda_X[\leq C]} x_\lambda \cdot K, \quad N_{\emptyset,C}=\bigsqcup_{\lambda \in \Lambda_X[\leq C]} x_{\emptyset,\lambda} \cdot K.
\end{equation*}
Combining the construction in the proof of \cite[Theorem~4.3]{Sak18} with \cite[\S 4.3]{SV}, we see that for every compact open subgroup $J \subset K$, there exists $C_J \leq 0$ and a well-defined bijection 
\begin{equation*}
    \exp_{\emptyset,J} : N_{\emptyset,C_J}/ J \xrightarrow{\sim} N_{C_J} /J,
\end{equation*}
which sends $x_{\emptyset,\lambda}kJ$ to $x_{\lambda}kJ$ for every $k \in K$. This provides our exponential map. By \cite[Theorem~5.1.2]{SV}, $e_\emptyset^*$ is therefore the unique $G$-equivariant map $C^\infty(X) \to C^\infty(X_\emptyset)$ satisfying for every compact open subgroup $J \subset K$ and $f \in C^\infty(X)^J$, and after possibly decreasing $C_J$, 
\begin{equation}
    \label{eq:deepest_characterization}
    f(x_\lambda k)=e_\emptyset^*(f)(x_{\emptyset,\lambda} k), \quad \lambda \in \Lambda_X[\leq C_J], \quad k \in K.
\end{equation}

We will apply this characterization to compute asymptotics of matrix coefficients.

\begin{defi}
    \label{defi:l_empty}
    Let $\pi$ be a smooth representation of $G$ and let $L \in \Hom_G(\pi,C^\infty(X))$. We define the linear form $\ell_\emptyset : \pi \to \cc$ by 
    \begin{equation*}
        \ell_\emptyset(v)=\left(e_\emptyset^* \circ L\right)(v)(x_\emptyset).
    \end{equation*}
\end{defi}

In the following proposition, if $\lambda \in \Lambda_X$ we still write $\varpi^\lambda$ for any $\varpi^\mu \in A$ such that $\mu$ is sent to $\lambda$ under $\Lambda \to \Lambda_X$. 

\begin{prop}
    \label{prop:asympto_Jacquet}
    Let $\pi$ be a smooth representation of $G$ and let $L \in \Hom_G(\pi,C^\infty(X))$. Then $\ell_\emptyset$ factors through the unnormalized Jacquet module $J_{B^-}(\pi)$ and for every compact open subgroup $J \subset K$ there exists $C_J \leq 0$ such that 
    \begin{equation}
        \label{eq:facto_Jacquet}
        L(v)(x_\lambda \cdot k) = \ell_\emptyset\left(J_{B^-}(\pi)( \varpi^{\lambda})\pi(k)v\right), \quad v \in \pi^J, \quad \lambda \in \Lambda_X[\leq C_J], \quad k \in K.
    \end{equation}
\end{prop}

As in \eqref{eq:facto_Jacquet}, we will still denote the induced linear form on $J_{B^-}(\pi)$ by $\ell_\emptyset$.

\begin{proof}
    This is exactly the characterization of \eqref{eq:deepest_characterization}, provided we prove that $\ell_\emptyset$ factors through $J_{B^-}(\pi)$. Since $N^- \cap L(X) \subset [L(X),L(X)]$ and the derived group acts trivially on $A_X \simeq X_\emptyset^L$, \eqref{eq:empty_points} implies that $N^-$ stabilizes $x_\emptyset$. This proves the claim.
\end{proof}

\begin{rem}
    \eqref{eq:facto_Jacquet} was proved without referring to asymptotic maps in \cite{Del10}. This could also be used as a starting point to prove the existence of $e_\emptyset$ and $e_\emptyset^*$, following the "quick and dirty" proof of \cite[\S 5.3]{SV}. Because \cite[Theorem~3.30]{BP25} is now available, we preferred to use this route.
\end{rem}

\subsubsection{The Whittaker case}
\label{subsubsec:harmo_whittaker}
In the Whittaker case, the boundary degenerations $(\textbf{X}_\Theta,\cL_{\Psi_\Theta})$ are defined in \cite[\S 2.6]{SV}. The asymptotic maps $e_\Theta$ and $e_\Theta^*$ satisfy the same properties as in \S\ref{subsubsec:asymptotic_maps}. Moreover, $\Psi_\emptyset$ is trivial so $e_\emptyset^*$ really lands in $C^\infty(X_\emptyset)$. The proofs of the lemmas and propositions are the same. Note that $C_c^\infty(X,\cL_\Psi)$ pairs with $C^\infty(X,\cL_{\Psi^{-1}})$.

\subsection{Harmonic analysis on symmetric varieties}
\label{subsec:harmo}

If $X$ is symmetric, we have access to more information on the space $C_c^\infty(X,\cL_{\Psi})$. In fact, the symmetric hypothesis is a little bit restrictive. We record the general assumption as follows.

\begin{ass}
    \label{ass:DHS}
    The pair $(\textbf{X},\cL_\Psi)$ satisfies the assumptions of \cite[\S 2.1]{DHS} in the variety case and \cite[\S 2.2]{DHS} for the Whittaker case.
\end{ass}

We refer to \cite[\S 2.1]{DHS} for a discussion of this assumption, and \cite[Appendix~A]{DHS} for examples. We note that Assumption~\ref{ass:DHS} contains the fact that $\bfX$ is wavefront, so that all asymptotic maps exist. Moreover, all symmetric varieties satisfy Assumption~\ref{ass:DHS} by \cite[\S 2.1]{DHS}. For the rest of \S\ref{subsec:harmo}, we assume that $(\textbf{X},\cL_\Psi)$ satisfies Assumption~\ref{ass:DHS}.

\subsubsection{Coarse spectral decomposition of the Schwartz space}

We recall the notion of cuspidal subspace of $C_c^\infty(X_\Theta,\cL_{\Psi_\Theta})$. The original definition given in \cite[\S 6.1]{DHS} is spectral, but given our exposition we prefer to use the characterization of \cite[Proposition~7.1]{DHS} as our definition.

\begin{defi}
    Let $\Theta \subset \Delta_X$. The cuspidal subspace of $C_c^\infty(X_\Theta,\cL_{\Psi_\Theta})$ is 
    \begin{equation*}
        C_c^\infty(X_\Theta,\cL_{\Psi_\Theta})_{\mathrm{cusp}}:=\bigcap_{\Omega \subsetneq \Theta} \ker e_{\Omega}^{\Theta,*},
    \end{equation*}
    where we take the kernels in $C_c^\infty(X_\Theta,\cL_{\Psi_\Theta})$.
\end{defi}
A consequence of the theory of scattering maps developed in \cite{DHS} is a formula for the "constant term of the Eisenstein series" $e_\Omega^* \circ e_\Theta$ on $C_c^\infty(X_\Theta,\cL_{\Psi_\Theta})_{\mathrm{cusp}}$. We record an important application for us.

\begin{theorem}[{\cite[Theorem~9.2]{DHS}}]
    \label{thm:constant_term}
    If $\Theta \subset \Delta_X$ is not empty, then 
    \begin{equation*}
        e_{\emptyset}^* \circ e_\Theta(f)=0, \quad f \in C_c^\infty(X_\Theta,\cL_{\Psi_\Theta})_{\mathrm{cusp}}.
    \end{equation*}
\end{theorem}

The other input that we will use from \cite{DHS} is the following coarse spectral decomposition. 

\begin{theorem}[{\cite[Theorem~14.1]{DHS}}]
    \label{thm:DHS}
    We have 
    \begin{equation*}
        C_c^\infty(X,\cL_\Psi)=\sum_{\Theta \subset \Delta_X} e_\Theta \left(C_c^\infty(X_\Theta,\cL_{\Psi_\Theta})_{\mathrm{cusp}}\right).
    \end{equation*}
\end{theorem}

\subsubsection{Injectivity of deepest asymptotics}

We will need Assumption~\ref{ass:DHS} to ensure that the asymptotic map $e_\emptyset^*$ is injective on the $G$-module $G.C^\infty(X,\cL_\Psi)^K$ generated by spherical sections. In general, $e_\emptyset^*$ is at least injective on $C^\infty(X,\cL_\Psi)^K$.

\begin{lem}
    \label{lem:spherical_injective}
    The map $e_\emptyset^* : C^\infty(X,\cL_\Psi)^K \to C^\infty(X_\emptyset)^K$ is injective.
\end{lem}

\begin{proof}
    \cite[Corollary~5.5]{Sak18} tells us that for every $f \in C^\infty(X,\cL_\Psi)^K$ we have 
    \begin{equation}
        \label{eq:spheri_asympto}
        f(x_{\lambda})=e_\emptyset^*(f)(x_{\emptyset,\lambda}), \quad \lambda \in \Lambda_X^-.
    \end{equation}
    More precisely, \cite{Sak18} works under the assumption that $\bfX$ is wavefront, but as for \eqref{eq:deepest_characterization} this is not necessary here. The strong Cartan decomposition of \eqref{eq:Cartan} concludes the proof.
\end{proof}

We obtain the relative version of the fact that $G$ can only have unramified supercuspidal representations if it is a torus.

\begin{cor}
    \label{cor:vanishing_spherical}
    For every $\Theta \subset \Delta_X$ non-empty we have $e_\Theta(C_c^\infty(X_\Theta,\cL_{\Psi_\Theta})_{\mathrm{cusp}})^K=0$.
\end{cor}

\begin{proof}
    This is a direct combination of Theorem~\ref{thm:constant_term} and Lemma~\ref{lem:spherical_injective}.
\end{proof}

We can now prove the injectivity of $e_\emptyset^*$ on $G \cdot C^\infty(X,\cL_\Psi)^K$.

\begin{cor}
    \label{cor:inj_deepest_asympto}
    The map $e_\emptyset^* : C^\infty(X,\cL_\Psi) \to C^\infty(X_\emptyset)$ is injective on $G \cdot C^\infty(X,\cL_\Psi)^K$.
\end{cor}

\begin{proof}
    If $f \in G \cdot C^\infty(X,\cL_\Psi)^K$, then by Corollary~\ref{cor:vanishing_spherical} it must pair trivially with all the $G$-modules $e_\Theta(C_c^\infty(X_\Theta,\cL_{\Psi^{-1}_\Theta})_{\mathrm{cusp}})$ with $\Theta \neq \emptyset$. If moreover $e_\emptyset^*(f)=0$, then it pairs trivially with $e_\emptyset(C_c^\infty(X_\emptyset)_{\mathrm{cusp}})$. By Theorem~\ref{thm:DHS} this implies that $f=0$.
\end{proof}

\begin{rem}
    Although Lemma~\ref{lem:spherical_injective} only requires $(\bfX,\cL_\Psi)$ to satisfy the unramified Assumption~\ref{ass:unram}, Corollary~\ref{cor:inj_deepest_asympto} does not hold in general if Assumption~\ref{ass:DHS} is not met. This is already the case for Gan--Gross--Prasad periods. We explain this in Remark~\ref{rem:GGP} below.
\end{rem}

\subsection{From relevance to distinction}
\label{subsec:relevance_distinction_symmetric}

In \S\ref{subsec:relevance_distinction_symmetric}, we keep the hypothesis that $(\textbf{X},\cL_\Psi)$ satisfies the unramified Assumption~\ref{ass:unram}. We moreover assume that $V_X'$ satisfies Assumption~\ref{ass:V_X}, but we do not require $(\textbf{X},\cL_\Psi)$ to satisfy Assumption~\ref{ass:DHS} until \S\ref{subsubsec:sym_rel}. 

\subsubsection{Asymptotics of unramified functions}

We fix an unramified Arthur parameter $\psi$. For every $t=\delta_{(X)}^{1/2} s \in \mathrm{Sat}_X^{-1}(t_\psi)$, by Theorem~\ref{thm:Hecke_structure} the unramified function $\Omega_X(s) \in C^\infty(X,\cL_\Psi)^K$ is a $S_t$-eigenfunction under the action of $\cH(G,K)$. After conjugating $\psi$ so that $t_\psi=t$, by \eqref{eq:universal_module} we obtain a non-zero map on the unramified module $M_t$ (see \eqref{eq:M_t_defi})
\begin{equation*}
    L_{X,s} : M_t \longrightarrow C^\infty(X,\cL_\Psi),
\end{equation*}
which sends the unramified vector $v_t^\circ \in M_t^K$ to $\Omega_X(s)$. Write $\ell_{X,s,\emptyset}$ for the linear form $\ell_\emptyset$ attached to $L_{X,s}$ in Definition~\ref{defi:l_empty}. Consider  
\begin{equation*}
    \Omega_{X,\emptyset}(s,x):=\left(e_\emptyset^* \circ L_{X,s}\right)(v_t^\circ)(x), \quad x \in X_\emptyset.
\end{equation*}
This is a function in $C^\infty(X_\emptyset)^K$. It can be described explicitly. First, we record a lemma on the Jacquet module of $M_t$.

\begin{lem}
    \label{lem:Jacquet_span}
    The Jacquet module $J_{B^-}(M_{t})$ is a finite-dimensional representation of $A$.
\end{lem}

\begin{proof}
    We denote by $\mathfrak{Z}(G)$ the Bernstein center of $G$ (see \cite[Chapitre VI]{Renard}). Its action on $M_t$ preserves the line $M_t^K=\cc v_t^\circ$ which generates $M_t$, and therefore acts on $M_t$ by a character. Hence $M_t$ is $\mathfrak{Z}(G)$-finite in the sense of \cite[\S VI.10.8]{Renard}. Since $M_t$ is also finitely generated, \cite[Théorème~VI.10.8]{Renard} implies that it is of finite length. By \cite[\S VI.6.4]{Renard}, the Jacquet module $J_{B^-}(M_{t})$ is therefore a representation of $A$ of finite length, and hence is finite-dimensional since $A$ is commutative.
\end{proof}

Combining Proposition~\ref{prop:asympto_Jacquet} and Lemma~\ref{lem:Jacquet_span}, we can identify $\Omega_{X,\emptyset}(s)$ with the polynomial-exponential extension of $\Omega_X(s)$ from $\Lambda_X^-$ to $\Lambda_X$. To avoid any ambiguity, in the next corollary we write $\Omega_{X}(s,\lambda)$ for this extension evaluated at $\lambda \in \Lambda_X$.

\begin{cor}
    \label{cor:empty_Omega}
    We have 
    \begin{equation}
        \label{eq:poly_exp}
        \Omega_{X,\emptyset}(s,x_{\emptyset,\lambda})=\Omega_X(s,\lambda), \quad \lambda \in \Lambda_X.
    \end{equation}
\end{cor}

\begin{proof}
    By Proposition~\ref{prop:asympto_Jacquet}, for all $\lambda \in \Lambda_X$ we have 
    \begin{equation*}
        \Omega_{X,\emptyset}(s,x_{\emptyset,\lambda})=\ell_{X,s,\emptyset}\left(J_{B^-}(M_t)(\varpi^\lambda)v_t^\circ \right).
    \end{equation*}
    By Lemma~\ref{lem:Jacquet_span}, this implies that $\lambda \mapsto \Omega_{X,\emptyset}(s,x_{\emptyset,\lambda})$ is a polynomial-exponential function on $\Lambda_X$. Since \eqref{eq:poly_exp} holds in $\Lambda_X^-$ by \eqref{eq:spheri_asympto}, this concludes that it holds in $\Lambda_X$.
\end{proof}

\subsubsection{Asymptotic factorization through the irreducible quotient}
\label{subsubsec:facto_deepest}

We convert the inclusion $p^* \Omega_X(s) \in \cc[\Lambda] \cdot \Omega_G(t)$ from Theorem~\ref{thm:module_compare} into the factorization of $e_\emptyset^* \circ L_{X,s}$ through $\pi_t$. The point is that the Macdonald function $\Omega_G$ is the normalized spherical matrix coefficient of $\pi_t$, hence the associated morphism from $M_t$ factors through the quotient map $q : M_t \twoheadrightarrow \pi_t$. More precisely, if we denote by $v_t^\vee$ the unique element in $(\pi_t^\vee)^K$ such that $\langle q(v_t^\circ),v_t^\vee \rangle=1$, we can consider the map $L_{G,t} \in \Hom_G(M_t,C^\infty(G))$ given by
\begin{equation*}
    L_{G,t}(v)(g)=\langle \pi_t(g) q(v),v_{t}^\vee \rangle, \quad v \in M_t, \quad g \in G.
\end{equation*}
Since $L_{G,t}(v_t^\circ)$ is bi-$K$-invariant and a $S_t$-eigenfunction for $\cH(G,K)$, we have $\Omega_G(t,g)=L_{G,t}(v_t^\circ)(g)$.

\begin{theorem}
    \label{thm:deepest_facto}
    Assume that $\psi$ is relevant. Then there exists $t \in \mathrm{Sat}_X^{-1}(t_\psi)$ such that $e_\emptyset^* \circ L_{X,s}$ is non-zero and factors through $\pi_{t}$.
\end{theorem}

\begin{proof}
    By Theorem~\ref{thm:module_compare}, there exists $t=\delta_{(X)}^{1/2} s \in \mathrm{Sat}_X^{-1}(t_\psi)$ such that $p^* \Omega_X(s) \in \cc[\Lambda] \cdot \Omega_G(t)$. Let $v \in \ker(q)$. Since $v_t^\circ$ generates $M_t$, by the Iwasawa decomposition we obtain $c_1,\hdots,c_r \in \cc$, $\lambda_1,\hdots,\lambda_r \in \Lambda$ and $n_1,\hdots,n_r \in N^-$ such that 
    \begin{equation*}
        v=\sum_{i=1}^r c_i M_t(n_i \varpi^{\lambda_i}) v_t^\circ.
    \end{equation*}
    Set $P=\sum_{i=1}^r c_i T_{\lambda_i} \in \cc[\Lambda]$, where we recall that $T_{\lambda_i}$ is the translation by $\lambda_i$. Since $L_{G,t}$ factors through $q$, and since for every $n \in N^-$ we have $\varpi^{\lambda} n \varpi^{-\lambda} \in K$ for $\lambda$ sufficiently antidominant, we conclude that there exists $C \leq 0$ such that 
    \begin{equation*}
        \left(P \cdot \Omega_{G}(t)\right)(\lambda)=0, \quad \lambda \in \Lambda[\leq C].
    \end{equation*}
    Since $\Omega_G$ is a polynomial-exponential, we deduce that $P \cdot \Omega_G(t)=0$.

    We therefore have $P \cdot p^* \Omega_X(s)=0$. Since $\ell_{X,s,\emptyset}$ is $N^-$-invariant by Proposition~\ref{prop:asympto_Jacquet}, Corollary~\ref{cor:empty_Omega} now implies that 
    \begin{equation*}
        \ell_{X,s,\emptyset}(v)=\sum_{i=1}^r c_i \Omega_{X,\emptyset}(s,x_{\emptyset,p(\lambda_i)})=\left(P \cdot p^* \Omega_X(s)\right)(0)=0.
    \end{equation*}
    Because $\ker q$ is $G$-stable and $X_\emptyset=x_\emptyset \cdot G$ by Lemma~\ref{lem:empty_boundary}, this proves that $e_\emptyset^* \circ L_{X,s}(v)=0$. Finally, $e_\emptyset^* \circ L_{X,s}$ is nonzero by Corollary~\ref{cor:empty_Omega}.
\end{proof}

\subsubsection{From asymptotic factorization to distinction}
\label{subsubsec:sym_rel}

If the results of \cite{DHS} apply to $(\bfX,\cL_\Psi)$, we can deduce from the factorization of $e_\emptyset^* \circ L_{X,s}$ that of $L_{X,s}$, and hence prove that $\pi_t$ is distinguished.

\begin{theorem}
    \label{thm:rel_implies_dist}
    Assume that $(\textbf{X},\cL_\Psi)$ satisfies Assumption~\ref{ass:DHS}. Then any irreducible unramified representation of $G$ with relevant Arthur parameter is distinguished.
\end{theorem}

\begin{proof}
    Since $M_t$ is generated by $M_t^K$, this follows from Corollary~\ref{cor:inj_deepest_asympto} and Theorem~\ref{thm:deepest_facto}.
\end{proof}

\begin{rem}
    \label{rem:GGP}
    The key place where Assumption~\ref{ass:DHS} was used was to ensure that $e_{\emptyset}^*$ was injective on $G \cdot C^\infty(X)^K$. This already fails for the Gan--Gross--Prasad pair $\bfH=\SO(2) \subset \bfG=\SO(2) \times \SO(3)$. The spherical variety is $\bfX \simeq \PGL_2$. Its unique proper boundary degeneration is $\bfX_\emptyset$.
    
    If we write $1_2$ for the trivial representation of $\SO(2)$, and $\mathrm{St}_3$ for the Steinberg representation of $\SO(3)$, then $\pi:=1_2 \boxtimes \mathrm{St}_3$ is distinguished. Moreover, by \cite[Remark~14.2]{DHS}, its image in $C^\infty(X)$ is cuspidal, i.e. is killed by $e_\emptyset^*$. Let $I_3$ be the standard module of $\SO(3)$ which has $\St_3$ as a subrepresentation, and set $M_2:=\mathrm{ind}_{K_2}^{\SO(2)} 1$ where $K_2$ is the maximal compact subgroup of $\SO(2)$, so that we have a quotient map $q_2 : M_2 \twoheadrightarrow 1_2$. By Frobenius reciprocity and exactness of $K_2$-coinvariants, we have
    \begin{equation*}
        \Hom_{\SO(2)}(M_2 \boxtimes I_3,\cc) \simeq \Hom_{\SO(2)}(I_3,M_2^\vee) \simeq \Hom_{K_2}(I_3,\cc) \twoheadrightarrow \Hom_{K_2}(\mathrm{St}_3,\cc),
    \end{equation*}
    Thus, for a non-zero $\ell_3 \in \Hom_{\SO(2)}(\St_3,\cc)$ with cuspidal image, $q_2 \otimes \ell_3$ extends to an $\SO(2)$-invariant linear form on $M_2 \boxtimes I_3$. The image of the associated morphism $M_2 \boxtimes I_3 \to C^\infty(X)$ therefore contains a relatively cuspidal subrepresentation isomorphic to $\pi$. Since $M_2 \boxtimes I_3$ is generated by its unramified vectors, $e_\emptyset^*$ is not injective on $G \cdot C^\infty(X)^K$.

    In this example, Theorem~\ref{thm:DHS} fails and in fact 
    \begin{equation*}
        C^\infty_c(X)_{\mathrm{cusp}} + e_\emptyset(C_c^\infty(X_\emptyset)) \subsetneq C_c^\infty(X).
    \end{equation*}
    Indeed, $\pi \subset C^\infty(X)$ is orthogonal to the first summand by Corollary~\ref{cor:vanishing_spherical} (which still holds since Theorem~\ref{thm:constant_term} is the definition of cuspidality in this rank-one example), and to the second since $e_\emptyset^*$ kills $\pi$.
\end{rem}

\subsection{From distinction to relevance}
\label{subsec:dist_implies_rel}

In \S\ref{subsec:dist_implies_rel}, we assume that $(\bfX,\cL_\Psi)$ satisfies the unramified Assumption~\ref{ass:unram}, and that $V_X'$ satisfies Assumption~\ref{ass:V_X}. We do not require Assumption~\ref{ass:DHS}. Our goal is to prove the converse of Theorem~\ref{thm:rel_implies_dist}, i.e., that distinction implies relevance, either if $\mathrm{Cone}(\check{\Phi}_X^+) = \cC_X$ or if $\psi$ is regular.

\subsubsection{Distinction implies inclusion of modules}

We fix $t \in \check{A}/W$ and assume that $\pi_t$ is distinguished. By considering the image of a non-zero unramified vector, we obtain a non-zero unramified section 
\begin{equation*}
    \Omega_{\pi_t} \in C^\infty(X,\cL_\Psi)^K.
\end{equation*}
By Proposition~\ref{prop:asympto_Jacquet} and Lemma~\ref{lem:Jacquet_span}, we know that $\lambda \mapsto \Omega_{\pi_t}(x_\lambda)$ coincides in some cone $\Lambda_X[\leq C]$ with a polynomial-exponential function on $\Lambda_X$ which we still denote by $\Omega_{\pi_t}$. Alternatively, the proof of Corollary~\ref{cor:empty_Omega} shows that it is $\lambda \mapsto (e_\emptyset^* \Omega_{\pi_t})(x_{\emptyset,\lambda})$.

Our goal is to extract from $\Omega_{\pi_t}$ one of the spherical functions $\Omega_X(s)$ with $\delta_{(X)}^{1/2} s \in \mathrm{Sat}_X^{-1}(t)$. Since this fiber need not be reduced at singular parameters, $\Omega_{\pi_t}$ might not be a linear combination of the $\Omega_X(s)$. However, we will show that one of the $\Omega_X(s)$ is always a linear combination of translates of $\Omega_{\pi_t}$. To prove this, we need to do some algebra. Consider the actions of the rings $\cc[\delta_{(X)}^{1/2} \check{A}_X]^{W_X}$ and $\cc[\Lambda_X]$ on $\Omega_X$, the first acting by multiplication in the first variable, and the second by translation in the second (where we consider $\Omega_X(s,\lambda)$ as a polynomial-exponential function of $\lambda \in \Lambda_X$). We record a compatibility between these two constructions. As usual, we will consider elements in $\cc[\delta_{(X)}^{1/2} \check{A}_X]^{W_X}$ as $W_X$-invariant regular functions on $\check{A}_X$.

\begin{lem}
    \label{lem:two_actions}
    There exists an embedding of algebras $T : \cc[\delta_{(X)}^{1/2} \check{A}_X]^{W_X} \hookrightarrow \cc[\Lambda_X]$ such that for every $f \in \cc[\delta_{(X)}^{1/2} \check{A}_X]^{W_X}$ we have 
    \begin{equation*}
        f(s)\Omega_X(s,\lambda)=(T(f) \cdot \Omega_X(s))(\lambda), \quad s \in \check{A}_X, \quad \lambda \in \Lambda_X.
    \end{equation*}
\end{lem}

\begin{proof}
    Write $f(s)=\sum_{\theta \in \Lambda_X} a_\theta e^{\theta}(s)$. Set 
    \begin{equation*}
        T(f)=\sum_{\theta \in \Lambda_X} a_\theta \delta_{P(X)}^{1/2}(\varpi^\theta) T_\theta \in \cc[\Lambda_X],
    \end{equation*}
    where $T_\theta$ is translation by $\theta$. For generic $s$, we can write 
    \begin{equation*}
        \Omega_X(s,\lambda)=\delta_{P(X)}^{-1/2}(\varpi^\lambda) \sum_{w \in W_X} c_w(s)e^{\lambda}(ws),
    \end{equation*}
    where $c_w(s) \in \cc$. Consequently,
    \begin{equation*}
        T_\theta \Omega_X(s,\lambda)=\delta_{P(X)}^{-1/2}(\varpi^\lambda) \sum_{w \in W_X} c_w(s)e^{\lambda}(ws) \delta_{P(X)}^{-1/2}(\varpi^\theta) e^{\theta}(ws).
    \end{equation*}
    Since $f$ is $W_X$-invariant, this implies that 
    \begin{equation*}
        (T(f) \cdot \Omega_X(s))(\lambda)=\delta_{P(X)}^{-1/2}(\varpi^\lambda) \sum_{w \in W_X} c_w(s)e^{\lambda}(ws)f(ws)=f(s)\Omega_X(s,\lambda).
    \end{equation*}
    By regularity, this holds for all $s \in \check{A}_X$.
\end{proof}

We will also need the following elementary algebraic result.

\begin{lem}
    \label{lem:algebra}
    Let $R$ be a finite dimensional commutative $\cc$-algebra. Let $D : R \to \cc$ be a non-zero linear form. Then there exists a maximal ideal $\fm \subset R$ and $a \in R$ such that 
    \begin{equation*}
        D(ab)=\left(b \text{ mod } \fm\right) \in R/\fm \simeq \cc, \quad b \in R.
    \end{equation*}
\end{lem}

\begin{proof}
    Consider $R^\vee:=\Hom_\cc(R,\cc)$ as a $R$-module with $a.D'(b)=D'(ab)$. The non-zero finite dimensional module $R.D$ contains a simple submodule. Let $a.D$ be a generator whose annihilator $\fm$ is therefore maximal. For every $b \in \fm$ we get $D(ab)=(b.(a.D))(1)=0$. This shows that $a.D$ factors through $R/\fm$ so that it is a scalar multiple of $b \mapsto \left(b \text{ mod } \fm\right) \in R/\fm \simeq \cc$. It remains to rescale $a$ to conclude.
\end{proof}

\begin{prop}
    \label{prop:omega_inclusion}
    If $\pi_t$ is distinguished, then there exists $\delta_{(X)}^{1/2} s \in \mathrm{Sat}_X^{-1}(t)$ such that
    \begin{equation}
        \label{eq:omegas}
        \Omega_X(s) \in \cc[\Lambda_X] \cdot \Omega_{\pi_t}.
    \end{equation}
\end{prop}

\begin{proof}
    By the Cartan decomposition of \eqref{eq:Cartan} and Theorem~\ref{thm:Hecke_structure}, we know that $(\Omega_X(\cdot,x_{\lambda}))_{\lambda \in \Lambda_X^-}$ form a basis of $\cc[\delta_{(X)}^{1/2} \check{A}_X]^{W_X}$. We define a non-zero linear form $D$ on this vector space by 
    \begin{equation}
        \label{eq:D_defi}
        D\left(\Omega_X(\cdot,x_{\lambda})\right)=\Omega_{\pi_t}(x_{\lambda}), \quad \lambda \in \Lambda_X^-.
    \end{equation}
    Under the isomorphism $\cc[\delta_{(X)}^{1/2} \check{A}_X]^{W_X} \simeq C_c^\infty(X,\cL_{\Psi^{-1}})^K$, this is simply pairing against $\Omega_{\pi_t}$. Recall that $S_t$ denotes the $t$-character $\cH(G,K) \to \cc$. Then $D : \cc[\delta_{(X)}^{1/2} \check{A}_X]^{W_X} \to S_t$ is a morphism of $\cH(G,K)$-modules. 

    Denote by $\fm_t$ the maximal ideal defined by $S_t$ in $\cc[\check{A}]^W$, and by $\langle \mathrm{Sat}_X^*(\fm_t) \rangle$ the ideal generated by its pullback in $\cc[\delta_{(X)}^{1/2} \check{A}_X]^{W_X}$. The morphism $\mathrm{Sat}_X$ is finite, hence $\cc[\delta_{(X)}^{1/2} \check{A}_X]^{W_X}/\langle \mathrm{Sat}_X^*(\fm_t) \rangle$ is a finite dimensional commutative $\cc$-algebra. Its maximal ideals correspond to evaluations at points $\delta_{(X)}^{1/2} s$ in $\mathrm{Sat}_X^{-1}(t)$. Moreover, $D$ factors through this quotient. By Lemma~\ref{lem:algebra}, we obtain $\delta_{(X)}^{1/2}s \in \mathrm{Sat}_X^{-1}(t)$ and $f \in \cc[\delta_{(X)}^{1/2} \check{A}_X]^{W_X}$ such that 
    \begin{equation*}
        D(f \cdot \Omega_X(\cdot,x_\lambda))=\Omega_X(s,x_\lambda), \quad \lambda \in \Lambda_X^-.
    \end{equation*}
    On the other hand, write $T(f)=\sum_\theta a_\theta T_\theta$. By Lemma~\ref{lem:two_actions} and \eqref{eq:D_defi} we have for sufficiently antidominant $\lambda$
    \begin{equation*}
         D(f \cdot \Omega_X(\cdot,x_\lambda))=\sum_\theta a_\theta D(\Omega_X(\cdot,x_{\lambda+\theta}))=\sum_{\theta} a_\theta \Omega_{\pi_t}(\lambda+\theta)=(T(f) \Omega_{\pi_t})(\lambda).
    \end{equation*}
    Since both $\Omega_X$ and $T(f) \cdot \Omega_{\pi_t}$ extend uniquely as polynomial-exponential functions on $\Lambda_X$, this proves \eqref{eq:omegas}.
\end{proof}

This shows that distinction, like relevance in Theorem~\ref{thm:module_compare}, implies that $p^* \Omega_X(s)$ lies in the $\cc[\Lambda]$-module generated by $\Omega_G(t)$.

\begin{cor}
    \label{cor:inc_exp}
    If $\pi_t$ is distinguished, then there exists $t'=\delta_{(X)}^{1/2} s \in \mathrm{Sat}_X^{-1}(t)$ such that
    \begin{equation}
                \label{eq:exp_compare}
        p^*(\Omega_X(s)) \in \cc[\Lambda] \cdot \Omega_G(t).
    \end{equation}
    In particular, $\Exp_X(t') \subset \Exp_G(t)$.
\end{cor}

\begin{proof}
    Take $t'=\delta_{(X)}^{1/2} s \in \mathrm{Sat}_X^{-1}(t)$ given by Proposition~\ref{prop:omega_inclusion}. By Proposition~\ref{prop:asympto_Jacquet}, we have two linear forms $\ell_{X,\emptyset},\ell_{G,\emptyset} \in J_{B^-}(\pi_t)^\vee$ such that 
    \begin{equation*}
        (p^* \Omega_{\pi_t})(\lambda)=\ell_{X,\emptyset}(J_{B^-}(\varpi^\lambda)v_t^\circ), \quad \Omega_G(t)(\lambda)=\ell_{G,\emptyset}(J_{B^-}(\varpi^\lambda)v_t^\circ), \quad \lambda \in \Lambda,
    \end{equation*}
    these relations being a priori valid for $\lambda$ sufficiently antidominant, but holding in $\Lambda$ since all functions are polynomial-exponential by Lemma~\ref{lem:Jacquet_span}. By Example~\ref{ex:McDo}, we know that $\Omega_G(t,g)$ is the matrix coefficient $\langle \pi_t(g)v_t^\circ,(v_t^\circ)^\vee \rangle$ where $(v_t^\circ)^\vee \in (\pi_t^\vee)^K$ is normalized so that $\langle v_t^\circ,(v_t^\circ)^\vee \rangle=1$. Under Casselman's canonical pairing (\cite[\S VI.9.6]{Renard}), $\ell_{G,\emptyset}$ corresponds to the image of $(v_t^\circ)^\vee$ in $J_B(\pi_t^\vee) \simeq J_{B^-}(\pi_t)^\vee$ and by the Iwasawa decomposition it generates $J_{B^-}(\pi_t)^\vee$ as a $\cc[\Lambda]$-module. Therefore, $\ell_{X,\emptyset} \in \cc[\Lambda] \cdot \ell_{G,\emptyset}$ from which we deduce that $(p^* \Omega_{\pi_t}) \in \cc[\Lambda] \cdot \Omega_G(t)$. Proposition~\ref{prop:omega_inclusion} now implies that $p^* \Omega_X(s) \in \cc[\Lambda] \cdot \Omega_G(t)$. By comparing the normalizations, since we have $\delta_{(X)}=\delta_B \delta_{P(X)}^{-1}$ by \eqref{eq:delta_(X)}, we obtain $\Exp_X(t') \subset \Exp_G(t)$.
\end{proof}

\subsubsection{Proof of the converse}

We can now prove the converse of Theorem~\ref{thm:rel_implies_dist} under some hypotheses.

\begin{theorem}
    \label{thm:disc_implies_rel}
    Let $\psi$ be an unramified Arthur parameter for $G$. Assume either that $\mathrm{Cone}(\check{\Phi}_X^+) = \cC_X$ or that $\psi$ is regular. If $\pi_\psi$ is distinguished, then $\psi$ is relevant.
\end{theorem}

\begin{proof}
    With Corollary~\ref{cor:inc_exp} at hand, this follows from Theorem~\ref{thm:exp_rel_cone} if $\mathrm{Cone}(\check{\Phi}_X^+) = \cC_X$ and Theorem~\ref{thm:psi_reg_conv} if $\psi$ is regular.
\end{proof}

This proves Conjecture~\ref{conj:unram} for symmetric varieties satisfying our assumptions.

\begin{theorem}
    Assume that $\bfX$ is symmetric. Let $\psi$ be an unramified Arthur parameter. Then 
    \begin{equation*}
        \pi_\psi \text{ is distinguished} \quad \iff \quad \check{M}_{\mathrm{slice}}^{\psi_E} \neq \emptyset.
    \end{equation*}
\end{theorem}

\begin{proof}
    Since $\bfX$ is symmetric, we have $\mathrm{Cone}(\check{\Phi}_X^+) = \cC_X$ by Lemma~\ref{lem:symmetric_cone}. The equivalence now follows from Theorems \ref{thm:rel_implies_dist} and \ref{thm:disc_implies_rel}.
\end{proof}

\printbibliography

@article{AP12,
 author = {Adler, J. D. and Prasad, D.},
 title = {Extensions of representations of {{\(p\)}}-adic groups},
 fjournal = {Nagoya Mathematical Journal},
 journal = {Nagoya Math. J.},
 issn = {0027-7630},
 volume = {208},
 pages = {171--199},
 year = {2012},
}

@misc{BGG,
 author = {Bernstein, I. N. and Gel'fand, I. M. and Gel'fand, S. I.},
 title = {Schubert cells and cohomology of the spaces {G}/{P}},
 year = {1982},
 howpublished = {Representation theory, {Sel}. {Pap}., {Lond}. {Math}. {Soc}. {Lect}. {Note} {Ser}. 69, 115-140},
}

@misc{BP25,
 label={BP},
 author = {Beuzart-Plessis, R.},
 title = {Introduction to the relative {Langlands} program},
 year = {2025},
 eprint     = {2509.18062},
eprinttype = {arxiv},
}

@incollection{Br05,
 author = {Brion, M.},
 title = {Lectures on the geometry of flag varieties},
 booktitle = {Topics in cohomological studies of algebraic varieties. Impanga lecture notes},
 isbn = {3-7643-7214-1},
 pages = {33--85},
 year = {2005},
 publisher = {Basel: Birkh{\"a}user},
}

@unpublished{BM,
      title={Counting cusp forms by analytic conductor}, 
      author={Brumley, F. and Milićević, D.},
      year={2023},
      eprint={1805.00633},
      archivePrefix={arXiv},
}

@misc{BZSV,
label={BZSV},
 author = {Ben-Zvi, D. and Sakellaridis, Y. and Venkatesh, A.},
 title = {Relative {Langlands} {Duality}},
 year = {2024},
eprint     = {2409.04677},
eprinttype = {arxiv},
}

@article{Ch,
 author = {Chaudouard, P.-H.},
 title = {A spectral expansion for the symmetric space {{\(\mathrm{GL}_n(E)/\mathrm{GL}_n(F)\)}}},
 fjournal = {Selecta Mathematica. New Series},
 journal = {Sel. Math., New Ser.},
 volume = {31},
 number = {4},
 pages = {108},
 note = {Id/No 71},
 year = {2025},
 doi = {10.1007/s00029-025-01066-1},
 zbMATH = {8074110}
}

@misc{CCW,
 author = {Chen, R. and Chong, J. Q. and Wang, C.},
 title = {Non-tempered {GGP} conjecture for classical groups: the {Bessel} case},
 year = {2026},
 eprint     = {2611.20494},
eprinttype = {arxiv},
}

@misc{CDMN,
 author = {Chen, T.H., and Devalapurkar, S.K. and Macerato, M. and Nadler, D.},
 title = {Relative {Langlands} duality for linear periods},
 year = {2026},
 eprint     = {2610.31771},
eprinttype = {arxiv},
}

@article{CS,
 author = {Casselman, W. and Shalika, J.},
 title = {The unramified principal series of p-adic groups. {II}: {The} {Whittaker} function},
 fjournal = {Compositio Mathematica},
 journal = {Compos. Math.},
 issn = {0010-437X},
 volume = {41},
 pages = {207--231},
 year = {1980},
}

@article{Deligne71,
 author = {Deligne, P.},
 title = {Th{\'e}orie de {Hodge}. {II}. ({Hodge} theory. {II})},
 fjournal = {Publications Math{\'e}matiques},
 journal = {Publ. Math., Inst. Hautes {\'E}tud. Sci.},
 issn = {0073-8301},
 volume = {40},
 pages = {5--57},
 year = {1971},
}

@article{Del10,
 author = {Delorme, P.},
 title = {Constant term of smooth {{\(H_\psi \)}}-spherical functions on a reductive {{\(p\)}}-adic group},
 fjournal = {Transactions of the American Mathematical Society},
 journal = {Trans. Am. Math. Soc.},
 issn = {0002-9947},
 volume = {362},
 number = {2},
 pages = {933--955},
 year = {2010},
}

@book{DHS,
 author = {Delorme, P. and Harinck, P. and Sakellaridis, Y.},
 title = {Paley-{Wiener} theorems for a {{\(p\)}}-adic spherical variety},
 fseries = {Memoirs of the American Mathematical Society},
 series = {Mem. Am. Math. Soc.},
 issn = {0065-9266},
 volume = {269},
 isbn = {978-1-4704-4402-0; 978-1-4704-6462-2},
 year = {2021},
 publisher = {Providence, RI: American Mathematical Society (AMS)},
}

@article{DCLP,
 author = {De Concini, C. and Lusztig, G. and Procesi, C.},
 title = {Homology of the zero-set of a nilpotent vector field on a flag manifold},
 fjournal = {Journal of the American Mathematical Society},
 journal = {J. Am. Math. Soc.},
 issn = {0894-0347},
 volume = {1},
 number = {1},
 pages = {15--34},
 year = {1988},
}

@book{EH,
 author = {Eisenbud, D. and Harris, J.},
 title = {3264 and all that. {A} second course in algebraic geometry},
 isbn = {978-1-107-60272-4; 978-1-107-01708-5; 978-1-139-06204-6},
 year = {2016},
 publisher = {Cambridge: Cambridge University Press},
}

@book{Fulton,
 author = {Fulton, W.},
 title = {Intersection theory.},
 edition = {2nd ed.},
 fseries = {Ergebnisse der Mathematik und ihrer Grenzgebiete. 3. Folge},
 series = {Ergeb. Math. Grenzgeb., 3. Folge},
 issn = {0071-1136},
 volume = {2},
 isbn = {3-540-62046-X},
 year = {1998},
 publisher = {Berlin: Springer},
}

@incollection{Gross,
 author = {Gross, B. H.},
 title = {On the {Satake} isomorphism},
 booktitle = {Galois representations in arithmetic algebraic geometry. Proceedings of the symposium, Durham, UK, July 9--18, 1996},
 isbn = {0-521-64419-4},
 pages = {223--237},
 year = {1998},
 publisher = {Cambridge: Cambridge University Press},
}

@article{GGP2,
 author = {Gan, W. T. and Gross, B. H. and Prasad, D.},
 title = {Branching laws for classical groups: the non-tempered case},
 fjournal = {Compositio Mathematica},
 journal = {Compos. Math.},
 issn = {0010-437X},
 volume = {156},
 number = {11},
 pages = {2298--2367},
 year = {2020},
}

@article{GN,
 author = {Gaitsgory, D. and Nadler, D.},
 title = {Spherical varieties and {Langlands} duality},
 fjournal = {Moscow Mathematical Journal},
 journal = {Mosc. Math. J.},
 issn = {1609-3321},
 volume = {10},
 number = {1},
 pages = {65--137},
 year = {2010},
}

@book{Hartshorne,
 author = {Hartshorne, R.},
 title = {Algebraic geometry},
 fseries = {Graduate Texts in Mathematics},
 series = {Grad. Texts Math.},
 issn = {0072-5285},
 volume = {52},
 year = {1977},
 publisher = {Springer New York},
}

@book{Hum,
 author = {Humphreys, J. E.},
 title = {Introduction to {Lie} algebras and representation theory. 3rd printing, rev},
 fseries = {Graduate Texts in Mathematics},
 series = {Grad. Texts Math.},
 issn = {0072-5285},
 volume = {9},
 year = {1980},
 publisher = {Springer-Verlag, New York},
}

@article{KL87,
 author = {Kazhdan, D. and Lusztig, G.},
 title = {Proof of the {Deligne}-{Langlands} conjecture for {Hecke} algebras},
 fjournal = {Inventiones Mathematicae},
 journal = {Invent. Math.},
 issn = {0020-9910},
 volume = {87},
 pages = {153--215},
 year = {1987},
}

@incollection{Kn91,
 author = {Knop, F.},
 title = {The {Luna}-{Vust} theory of spherical embeddings},
 booktitle = {Proceedings of the Hyderabad conference on algebraic groups held at the School of Mathematics and Computer/Information Sciences of the University of Hyderabad, India, December 1989},
 isbn = {81-231-0090-6},
 pages = {225--249},
 year = {1991},
 publisher = {Madras: Manoj Prakashan},
}

@article{Kn94,
 author = {Knop, F.},
 title = {The asymptotic behavior of invariant collective motion},
 fjournal = {Inventiones Mathematicae},
 journal = {Invent. Math.},
 issn = {0020-9910},
 volume = {116},
 number = {1-3},
 pages = {309--328},
 year = {1994},
}

@article{Kn14,
 author = {Knop, F.},
 title = {Localization of spherical varieties},
 fjournal = {Algebra \& Number Theory},
 journal = {Algebra Number Theory},
 issn = {1937-0652},
 volume = {8},
 number = {3},
 pages = {703--728},
 year = {2014},
}

@article{KS17,
 author = {Knop, F. and Schalke, B.},
 title = {The dual group of a spherical variety},
 fjournal = {Transactions of the Moscow Mathematical Society},
 journal = {Trans. Mosc. Math. Soc.},
 issn = {0077-1554},
 volume = {78},
 pages = {187--216},
 year = {2017},
}

@misc{Les24,
 author = {Leslie, S.},
 title = {Symmetric varieties for endoscopic groups},
 year = {2024},
 eprint     = {2401.09156},
eprinttype = {arxiv},
}

@book{McD,
 author = {Macdonald, I. G. and Aubert, A.-M.},
 title = {Spherical functions on a group of {{\(p\)}}-adic type},
 edition = {2nd edition},
 fseries = {Lecture Notes in Mathematics},
 series = {Lect. Notes Math.},
 issn = {0075-8434},
 volume = {2392},
 isbn = {978-3-032-15670-9; 978-3-032-15671-6},
 year = {2026},
 publisher = {Cham: Springer},
}

@article{Mat142,
 author = {Matringe, N.},
 title = {Unitary representations of {{\(\mathrm{GL}(n,K)\)}} distinguished by a {Galois} involution for a {{\(p\)}}-adic field {{\(K\)}}},
 fjournal = {Pacific Journal of Mathematics},
 journal = {Pac. J. Math.},
 issn = {1945-5844},
 volume = {271},
 number = {2},
 pages = {445--460},
 year = {2014},
}

@article{Moss21,
 author = {Moss, G.},
 title = {The universal unramified module for {{\(\mathrm{GL}(n)\)}} and the {Ihara} conjecture},
 fjournal = {Algebra \& Number Theory},
 journal = {Algebra Number Theory},
 issn = {1937-0652},
 volume = {15},
 number = {5},
 pages = {1181--1212},
 year = {2021},
}

@book{Milne17,
 author = {Milne, J. S.},
 title = {Algebraic groups. {The} theory of group schemes of finite type over a field},
 fseries = {Cambridge Studies in Advanced Mathematics},
 series = {Camb. Stud. Adv. Math.},
 volume = {170},
 year = {2017},
 publisher = {Cambridge: Cambridge University Press},
}

@article{OS08,
 author = {Offen, O. and Sayag, E.},
 title = {Uniqueness and disjointness of {Klyachko} models},
 fjournal = {Journal of Functional Analysis},
 journal = {J. Funct. Anal.},
 issn = {0022-1236},
 volume = {254},
 number = {11},
 pages = {2846--2865},
 year = {2008},
}

@article{Ree93,
 author = {Reeder, M.},
 title = {{{\(p\)}}-adic {Whittaker} functions and vector bundles on flag manifolds},
 fjournal = {Compositio Mathematica},
 journal = {Compos. Math.},
 issn = {0010-437X},
 volume = {85},
 number = {1},
 pages = {9--36},
 year = {1993},
}

@article{Ree94,
 author = {Reeder, M.},
 title = {Whittaker functions, prehomogeneous vector spaces and standard representations of {{\(p\)}}-adic groups},
 fjournal = {Journal f{\"u}r die Reine und Angewandte Mathematik},
 journal = {J. Reine Angew. Math.},
 issn = {0075-4102},
 volume = {450},
 pages = {83--121},
 year = {1994},
}

@article{Ree02,
 author = {Reeder, M.},
 title = {Isogenies of {Hecke} algebras and a {Langlands} correspondence for ramified principal series representations},
 fjournal = {Representation Theory},
 journal = {Represent. Theory},
 issn = {1088-4165},
 volume = {6},
 pages = {101--126},
 year = {2002},
}

@book{Renard,
 author = {Renard, D.},
 title = {Repr{\'e}sentations des groupes r{\'e}ductifs {{\(p\)}}-adiques},
 fseries = {Cours Sp{\'e}cialis{\'e}s (Paris)},
 series = {Cours Sp{\'e}c. (Paris)},
 issn = {1284-6090},
 volume = {17},
 isbn = {978-2-85629-278-5},
 year = {2010},
 publisher = {Paris: Soci{\'e}t{\'e} Math{\'e}matique de France},
 zbMATH = {5665785},
 Zbl = {1186.22020}
}

@article{Sak08,
 author = {Sakellaridis, Y.},
 title = {On the unramified spectrum of spherical varieties over {{\(p\)}}-adic fields},
 fjournal = {Compositio Mathematica},
 journal = {Compos. Math.},
 issn = {0010-437X},
 volume = {144},
 number = {4},
 pages = {978--1016},
 year = {2008},
}

@article{Sak13,
 author = {Sakellaridis, Y.},
 title = {Spherical functions on spherical varieties},
 fjournal = {American Journal of Mathematics},
 journal = {Am. J. Math.},
 issn = {0002-9327},
 volume = {135},
 number = {5},
 pages = {1291--1381},
 year = {2013},
}

@incollection{Sak18,
 author = {Sakellaridis, Y.},
 title = {Inverse {Satake} transforms},
 booktitle = {Geometric aspects of the trace formula. Proceedings of the Simons symposium},
 isbn = {978-3-319-94832-4; 978-3-319-94833-1},
 pages = {321--349},
 year = {2018},
 publisher = {Cham: Springer},
}

@book{Serre92,
 author = {Serre, J.-P.},
 title = {Lie algebras and {Lie} groups. 1964 lectures, given at {Harvard} {University}.},
 edition = {2nd ed.},
 fseries = {Lecture Notes in Mathematics},
 series = {Lect. Notes Math.},
 issn = {0075-8434},
 volume = {1500},
 isbn = {3-540-55008-9},
 year = {1992},
 publisher = {Springer-Verlag},
}

@book{SV,
 Author = {Sakellaridis, Y. and Venkatesh, A.},
 Title = {Periods and harmonic analysis on spherical varieties},
 FSeries = {Ast{\'e}risque},
 Series = {Ast{\'e}risque},
 ISSN = {0303-1179},
 Volume = {396},
 ISBN = {978-2-85629-871-8},
 Year = {2017},
 Publisher = {Paris: Soci{\'e}t{\'e} Math{\'e}matique de France (SMF)},
}

@article{Sol25,
 author = {Solleveld, M.},
 title = {On principal series representations of quasi-split reductive {{\(p\)}}-adic groups},
 fjournal = {Pacific Journal of Mathematics},
 journal = {Pac. J. Math.},
 issn = {1945-5844},
 volume = {334},
 number = {2},
 pages = {269--327},
 year = {2025},
}

@misc{stacks,
    shorthand    = {Stacks},
    author       = {The {Stacks Project Authors}},
    title        = {\textit{Stacks Project}},
    howpublished = {\url{https://stacks.math.columbia.edu}},
    year         = {2018},
}

@article{St64,
 author = {Steinberg, R.},
 title = {Differential equations invariant under finite reflection groups},
 fjournal = {Transactions of the American Mathematical Society},
 journal = {Trans. Am. Math. Soc.},
 issn = {0002-9947},
 volume = {112},
 pages = {392--400},
 year = {1964},
}

@incollection{Vo93,
 author = {Vogan, D. A. Jr.},
 title = {The local {Langlands} conjecture},
 booktitle = {Representation theory of groups and algebras},
 isbn = {0-8218-5168-3},
 pages = {305--379},
 year = {1993},
 publisher = {Providence, RI: American Mathematical Society},
}

@article{Vust,
 author = {Vust, T.},
 title = {Plongements d'espaces sym{\'e}triques alg{\'e}briques: {Une} classification. },
 fjournal = {Annali della Scuola Normale Superiore di Pisa. Classe di Scienze. Serie IV},
 journal = {Ann. Sc. Norm. Super. Pisa, Cl. Sci., IV. Ser.},
 issn = {0391-173X},
 volume = {17},
 number = {2},
 pages = {165--195},
 year = {1990},
}

@article{Yang22,
 author = {Yang, C.},
 title = {Linear periods for unitary representations},
 fjournal = {Mathematische Zeitschrift},
 journal = {Math. Z.},
 issn = {0025-5874},
 volume = {302},
 number = {4},
 pages = {2253--2284},
 year = {2022},
}

\end{document}